\documentclass[11pt]{article}
\ifdefined\pdftexversion
  \usepackage[utf8]{inputenc}
\fi
\usepackage[T1]{fontenc}
\usepackage{lmodern}
\usepackage{amsmath,amssymb,amsfonts,amsthm,amscd}
\usepackage{graphicx,mathrsfs}
\usepackage{tikz-cd}
\usetikzlibrary{arrows.meta}
\usepackage[hidelinks]{hyperref}
\newcommand{\id}{\operatorname{id}}
\newcommand{\Nat}{\operatorname{Nat}}
\newcommand{\AlgK}{\mathbf{Alg}^{*,\mathrm{gr}}_K}
\newcommand{\Ho}{\operatorname{Ho}}
\newcommand{\Iso}{\operatorname{Iso}}
\newcommand{\Mor}{\operatorname{Mor}}
\newcommand{\sSet}{\mathbf{sSet}}

\theoremstyle{definition}
\newtheorem{definition}{Definition}[section]
\newtheorem{remark}[definition]{Remark}

\theoremstyle{plain}
\newtheorem{theorem}[definition]{Theorem}
\newtheorem{proposition}[definition]{Proposition}
\newtheorem{corollary}[definition]{Corollary}
\newtheorem{lemma}[definition]{Lemma}

\newcommand{\tripod}{%
  \mathrel{%
    \tikz[baseline=-0.6ex,scale=0.25,
          every path/.style={line width=1.0pt}]{
      \draw (0,0)--(0:1);
      \draw (0,0)--(120:1);
      \draw (0,0)--(240:1);
    }%
  }%
}
\makeatletter
\newcommand{\doublewidetilde}[1]{\stacked@tildes{2}{#1}}
\newcommand{\triplewidetilde}[1]{\stacked@tildes{3}{#1}}
\newcommand{\stacked@tildes}[2]{%
  \mathord{\mathpalette\stacked@style{{#1}{#2}}}}
\newcommand{\stacked@style}[2]{\stacked@build{#1}#2}
\newdimen\stacked@width
\newdimen\stacked@pitch
\newsavebox{\stacked@base}
\newcommand{\stacked@wave}{%
  \pgfpathmoveto{\pgfpointxy{0}{.53}}%
  \pgfpathcurveto{\pgfpointxy{.11}{.80}}{\pgfpointxy{.22}{1}}{\pgfpointxy{.33}{1}}%
  \pgfpathcurveto{\pgfpointxy{.46}{1}}{\pgfpointxy{.57}{.66}}{\pgfpointxy{.70}{.66}}%
  \pgfpathcurveto{\pgfpointxy{.79}{.66}}{\pgfpointxy{.89}{.81}}{\pgfpointxy{.975}{1}}%
  \pgfpathlineto{\pgfpointxy{1}{.91}}%
  \pgfpathcurveto{\pgfpointxy{.89}{.64}}{\pgfpointxy{.78}{.44}}{\pgfpointxy{.67}{.44}}%
  \pgfpathcurveto{\pgfpointxy{.54}{.44}}{\pgfpointxy{.43}{.78}}{\pgfpointxy{.30}{.78}}%
  \pgfpathcurveto{\pgfpointxy{.21}{.78}}{\pgfpointxy{.11}{.63}}{\pgfpointxy{.025}{.44}}%
  \pgfpathclose}
\newcommand{\stacked@accent}[1]{%
  \begin{pgfpicture}
    \pgftransformreset
    \pgfsetbaseline{0pt}%
    \pgfsetxvec{\pgfpoint{\stacked@width}{0pt}}%
    \pgfsetyvec{\pgfpoint{0pt}{\stacked@pitch}}%
    \stacked@wave
    \pgftransformyshift{\stacked@pitch}\stacked@wave
    \ifnum#1=3 \pgftransformyshift{\stacked@pitch}\stacked@wave\fi
    \pgfusepath{fill}%
  \end{pgfpicture}}
\newcommand{\stacked@build}[3]{%
  \begingroup
  \sbox{\stacked@base}{$\m@th#1#3$}%
  \setbox\z@=\hbox{$\m@th#1x$}%
  \stacked@pitch=.43\ht\z@
  \ifdim\stacked@pitch<1.6pt \stacked@pitch=1.6pt\fi
  \ifx#1\scriptstyle \stacked@pitch=1.76pt\fi
  \stacked@width=2.75\stacked@pitch
  \ifdim\wd\stacked@base>1.8\stacked@width
    \stacked@width=.78\wd\stacked@base
  \fi
  \vbox{\offinterlineskip
    \hbox to\wd\stacked@base{\hss\stacked@accent{#2}\hss}%
    \box\stacked@base}%
  \endgroup}
\makeatother

\newcommand{\Pro}{\operatorname{P}}

\title{Homotopy theory of quivers\\
and Leavitt Path Algebras}
\author{Tomasz Maszczyk}
\date{}

\begin{document}
\maketitle
\begin{abstract}
We characterize Bates--Pask out-splits by target-Cartesian, source-split
covers that induce a bijection on sinks. Properness amounts to finite
fibers and a bijection on infinite emitters. We take the proper
target-Cartesian, source-split covers preserving sinks as the
moves of the ambient convolution hypercategory of quivers.
The proper Bates--Pask out-splits form a convolution
sub-hypercategory. In the associated category, finite composites
of their images contain all isomorphisms, satisfy $2$-out-of-$3$
and are stable under retracts in the arrow category.
For the fiber sums over a nonzero ring, this ambient
hypercategory is the largest one containing the proper
Bates--Pask out-splits when we require proper surjective
vertical maps, all decompositions of split source squares and
arbitrary retracts of the target and source squares separately.
Under more restrictive rules for decomposition and retraction,
we can replace preservation of sinks by regularity of all
vertices lying over regular vertices. We determine the largest domain with a chosen
source-lift, both uniformly in the coefficient ring and for each
fixed nonzero ring. In positive characteristic the number of
lifts of an edge with a prescribed target can exceed one at
infinite emitters. We do not require surjectivity in these
larger domains. Recomposition uses vertical pasting on the
target side and the transpose of vertical decomposition on the
source side. For a nonzero coefficient ring the single moves
inducing isomorphisms are precisely the proper Bates--Pask
out-splits.
We localize the associated convolution category at the images
of the proper Bates--Pask out-splits and compare this localization
with the full subcategory of the localized homotopy category
on the images of the representables.
\end{abstract}
\tableofcontents
\newpage
\section{Introduction} The class of proper Bates--Pask out-split moves between quivers inducing isomorphisms of Leavitt path algebras and hence preserving their invariants like K-theory, is an analog of moves between diagrams of links inducing isotopy of links and hence preserving their invariants like Khovanov homology. We seek the largest convolution
hypercategory of quivers on which the fiber sums defining the
Leavitt path algebra isomorphisms for proper Bates--Pask out-splits
still give a functor. In particular, we want to distinguish
the morphisms of its domain from the moves inverted by this
functor. We also ask when a sequence of moves represents a single
move.  The result is striking: Combinatorics start looking like Homotopy Theory. On the other hand, this phenomenon, kind of noncommutative Hauptvermutung, should be very welcome in noncommutative topology where quantum-deformed classical spaces happen to have combinatorial C*-algebraic models with classical K-theory groups. The possibility of a deeper homotopy-theoretic explanation is intriguing, since we know that under noncommutative deformation the commutative combinatorial model based on simplices undergoes a kind of a phase transition to a noncommutative one based on quivers.

  First of all we show that a combinatorial recipe to define the Bates--Pask (proper) out-split is equivalent to a morphism of quivers satisfying some distinguished categorical properties.
A Bates--Pask out-split move from $Q$ to $\widetilde Q$ is
represented by a cover $\widetilde Q\to Q$. The Cartesian squares
for the target maps are composed by vertical pasting. For the
source maps, the outer square must admit a diagonal filler
inducing the two given fillers. This gives an associative and
unital relation of recomposition.

In Section~\ref{ambient-section} we take the proper
target-Cartesian, source-split covers preserving sinks as the
moves of the ambient convolution hypercategory of quivers.
We prove that the proper
Bates--Pask out-splits form a convolution
sub-hypercategory on the same objects. Write $\mathcal C$ for
the associated category of the ambient hypercategory and $\iota$
for the universal functor. In $\mathcal C$ we distinguish
\[
 W_0=\{\,\iota(m)\mid m\text{ is a proper Bates--Pask out-split}\,\}
\]
from the class $W$ of morphisms in the image of the associated
category of the sub-hypercategory. The latter consists of the
classes of all finite paths of proper Bates--Pask out-splits,
including paths that have no recomposition to a single move.
We prove in Theorem~\ref{imageofproper} that $W$ contains all
isomorphisms, satisfies $2$-out-of-$3$ and is closed under
retracts in the arrow category. Inverting $W_0$ inverts all of
$W$.

In Section~\ref{lpa-section} we show that the fiber sums
\eqref{isolp} define a functor on the ambient convolution
hypercategory of quivers.
Theorem~\ref{mainappl} establishes the maximality of the ambient
hypercategory for the fiber sums over a nonzero ring under the
conventions of Section~\ref{ambient-section}. Theorem~\ref{largest}
determines the largest domain with a source-lift that works
over every coefficient ring. It allows sinks over infinite
emitters and does not require the vertical maps to be surjective.
Theorem~\ref{fixedring} gives the exact answer for a fixed
nonzero ring $K$. With a chosen source-lift, every proper
morphism of quivers for which the fiber sums respect the
defining relations can be admitted simultaneously. In these
maximality statements the map on generators is prescribed by
\eqref{isolp}, with an empty sum interpreted as zero. We compare
domains by inclusion of their morphisms and recompositions, with
the same objects and the same rule \eqref{reldef}.
Since the Leavitt path algebra functor inverts each
proper Bates--Pask out-split, it factors through
$\mathcal C[W_0^{-1}]$.

Section~\ref{formal-weak-section} gives the proofs of the lemmas
on squares used in Sections~\ref{ambient-section} and~\ref{lpa-section}.
In Sections~\ref{model-section} and~\ref{homotopization-section}
we compare the ordinary localization with the homotopy category
of the localized universal model category. A path in the ambient
hypercategory represents an isomorphism in
$\mathcal C[W_0^{-1}]$ precisely when each move is a proper
Bates--Pask out-split
(Proposition~\ref{pathsinverted}).
We hope also that such a categorical reformulation will allow one to transport these notions to categories other than sets, e.g. for Katsura's topological quivers, and many more categories of interest.

\section{Quivers and Leavitt path algebras}\label{quivers-section}

For a map $f:X\to Y$, we write $f^{-1}(B)$ for the inverse
image of $B\subseteq Y$ and $f^{-1}(y)$ for the fiber
$f^{-1}(\{y\})$. For a bijection, $f^{-1}$ by itself denotes the
inverse map. We write $\id_X$ or $1_X$ for the identity on $X$,
omitting the subscript when clear. We write $gf=g\circ f$ for
composition, with $f$ applied first, and $f|_A$ for the
restriction of $f$ to $A\subseteq X$.
\begin{definition}[Quiver]
A quiver $Q = (V,E,s,t)$ consists of a set of vertices $V$, a set of edges $E$, and the \emph{source} and \emph{target} maps $s$ and $t$
\begin{align}\label{quiver}
V \xleftarrow{\ \ \ \ t\ \ \ \ } E \xrightarrow{\ \ \ \  s\ \ \ \  } V.
\end{align}
\end{definition}

\begin{definition}[Regular vertices, sinks and infinite emitters]
A vertex $v$ of a quiver is \emph{regular} if $s^{-1}(v)$ is finite and nonempty. An emitter is a vertex with at least one outgoing edge. A vertex is called a \emph{sink} if $s^{-1}(v)$ is empty, and an \emph{infinite emitter} if $s^{-1}(v)$ is infinite.
\end{definition}

\begin{definition}[Leavitt path algebras]\label{ckrelations}
Fix a commutative unital ring $K$ with involution
$k\mapsto\bar k$. A $*$-$K$-algebra is an associative $K$-algebra
$A$ with an additive map $a\mapsto a^*$ satisfying
$(ka)^*=\bar k a^*$, $(ab)^*=b^*a^*$ and $(a^*)^*=a$.
A projection is an element $p=p^*=p^2$. We allow algebras without
a unit. Morphisms are multiplicative $K$-linear maps preserving
the involution, with no unit condition. For any quiver $Q$, the Leavitt path
algebra $L_K(Q)$ is the universal $*$-$K$-algebra generated by
\begin{itemize}
\item vertices $v \in V$ (as pairwise orthogonal self-adjoint idempotents),
\item edges $e \in E$,
\item the adjoints $e^*$ of the edges (ghost edges),
\end{itemize}
subject to the following Cuntz--Krieger relations.
We distinguish vertex, edge and ghost edge symbols even if
the underlying sets of labels overlap. Here $e,f\in E$ and
$\delta_{a,b}$ is the Kronecker delta, equal to $1$ if $a=b$
and to $0$ otherwise.
\begin{enumerate}
\item[(CK0)] \(s(e)e = e = et(e), \quad
t(e)e^* = e^* = e^* s(e)\),
\item[(CK1)] \(e^* f = \delta_{e,f} t(e)\),
\item[(CK2)] \(v = \sum_{s(e)=v} ee^* \quad \text{for every regular vertex. }\)
\end{enumerate}

In a $\mathbb Z$-graded algebra $A=\bigoplus_{n\in\mathbb Z}A_n$,
$A_n$ is the homogeneous component of degree $n$ and
$A_mA_n\subseteq A_{m+n}$. We write $(A_n)^*=\{a^*:a\in A_n\}$.
Graded maps preserve each degree.
The relations above are homogeneous for the grading with
coefficients in degree zero and the following degrees assigned
to the formal generators.
\begin{align}
\deg{(v)}=0, \quad\deg{(e)}=1,\quad \deg{(e^*)}=-1.
\end{align}
Explicitly, start with the free nonunital $K$-algebra on the
vertex, edge and ghost symbols. Extend the involution of $K$ by
fixing vertices, interchanging edges and ghosts, and reversing
words. The defining relations generate a homogeneous $*$-ideal,
so the quotient has the indicated grading, with
$(L_K(Q)_n)^*=L_K(Q)_{-n}$ for each $n\in\mathbb Z$.
In particular, given orthogonal projections and elements of
a $*$-$K$-algebra satisfying \textup{(CK0)}--\textup{(CK2)}
in place of the vertices and edges, send each ghost edge to
the adjoint of the corresponding element. The map on the free
algebra then respects the involution and kills the defining ideal.
It descends to a unique $*$-$K$-homomorphism from $L_K(Q)$,
graded if the assigned generators are homogeneous of the
prescribed degrees.
\end{definition}
\section{The Bates--Pask out-split}
We use the out-splitting construction of Bates and Pask
\cite[Section~3]{bp04}, allowing arbitrary sets of edges and arbitrary
index sets for the blocks. A sink has one copy, indexed by $0$.
We write $\coprod$ for disjoint union. In a partition we identify
this union with the partitioned set by the inclusions of the blocks.
\begin{definition}
A \emph{Bates--Pask out-split} of  a quiver \[
Q=(V,E,s,t)
\] is a datum consisting of
\begin{itemize}
       \item for each vertex \(v\in V\), an index set
\begin{equation}\label{ind}
I_v =
\begin{cases}
\{ 0\}  & \text{if $v$ is a sink},\\
\text{a nonempty set} & \text{if $v$ is an emitter},
\end{cases}
\end{equation}
and blocks $E_v^i\subseteq s^{-1}(v)$, indexed by
$i\in I_v$, giving the decomposition
\begin{align}\label{part0}
    s^{-1}(v)=\coprod_{i\in I_v} E_v^i,
\end{align}
such that for each $v\in V$ and $i\in I_v$
\begin{equation}
\begin{cases}
E_v^i=\emptyset & \text{if $v$ is a sink},\\
E_v^i\neq\emptyset & \text{if $v$ is an emitter}.
\end{cases}
\end{equation}
      \item the out-split quiver \(\widetilde Q\) defined by new sets of vertices and edges
  \begin{align}\label{newQ}
    \widetilde V=\coprod_{v\in V}I_v\times \{v\},
    \qquad
    \widetilde E
    =
   \coprod_{e\in E}I_{t(e)}\times \{e\},
\end{align}
with the following target and source maps. For $e\in E$ let
$i(e)\in I_{s(e)}$ be the unique index such that
$e\in E_{s(e)}^{i(e)}$. For every $j\in I_{t(e)}$ put
\begin{align}
 \widetilde t(j,e)&=(j,t(e)),\label{newt}\\
 \widetilde s(j,e)&=(i(e),s(e)).\label{news}
\end{align}
The target index $j$ varies independently of $i(e)$, even for a loop.
\end{itemize}
\end{definition}
\subsection{Properness}
\begin{definition}\cite{bp04}
The Bates--Pask out-split is called \emph{proper} if for every infinite emitter $v$ the index set $I_v$ is finite and exactly one block is infinite.
\end{definition}

For countable graphs, Bates and Pask proved the corresponding
$C^*$-algebra isomorphism \cite[Sections~2--3, Theorem~3.2]{bp04}.
The following algebraic proof allows arbitrary quivers.
\begin{theorem}\label{bp}
A proper Bates--Pask out-split of $Q$ induces a unique graded
$*$-$K$-algebra isomorphism $\Phi:L_K(Q)\to L_K(\widetilde Q)$
with the following values on the generators.
\begin{align}\label{bpisolp}
\Phi(v)=\sum_{i\in I_v}(i,v),\qquad
       \Phi(e)=\sum_{j\in I_{t(e)}}(j,e).
\end{align}
\end{theorem}
\begin{proof}
Write $v_i=(i,v)$ for $i\in I_v$ and $e_j=(j,e)$ for
$j\in I_{t(e)}$. In particular $t(e)_j=(j,t(e))$. Put
$P_v=\sum_{i\in I_v}v_i$ and $T_e=\sum_{j\in I_{t(e)}}e_j$.
Each $I_v$ is finite by the sink convention, the nonemptiness of
the blocks at regular vertices, and properness at infinite emitters.
The $P_v$ are orthogonal self-adjoint idempotents. The endpoint
formulas give (CK0), and summing (CK1) over the copies gives
$T_e^*T_f=\delta_{e,f}P_{t(e)}$. For $j\ne k$ the targets of $e_j$
and $e_k$ are distinct, so $e_j e_k^*=e_j\,\widetilde t(e_j)\widetilde t(e_k)\,e_k^*=0$.
Thus for a regular vertex $v$, all its copies are regular and
\[
 \sum_{s(e)=v}T_eT_e^*
   =\sum_{i\in I_v}\sum_{e\in E_v^i}\sum_{j\in I_{t(e)}} e_je_j^*
   =\sum_{i\in I_v} v_i=P_v
\]
by (CK2) at the copies. This defines the graded $*$-homomorphism
$\Phi$ in \eqref{bpisolp}.

For its inverse define projections in $L_K(Q)$ by
\[
 q_{v,i}=
 \begin{cases}
 v &\text{if $v$ is a sink},\\[2pt]
 \displaystyle\sum_{e\in E_v^i}ee^*
     &\text{if $0<|E_v^i|<\infty$},\\[4pt]
 \displaystyle v-\sum_{k\in I_v\setminus\{i\}}q_{v,k}
     &\text{if $E_v^i$ is infinite}.
 \end{cases}
\]
By (CK0) and (CK1), the $ee^*$ are mutually orthogonal
self-adjoint idempotents supported at $s(e)$, and
$(ee^*)f=\delta_{e,f}e$. For an infinite block, the sum $p$ of
the projections for the other blocks has finitely many terms and satisfies
$vp=pv=p$. Thus $v-p$ is a self-adjoint idempotent orthogonal
to those projections. For $s(e)=v$, the product $pe$ is zero
on the infinite block and equals $e$ on each of the other blocks.
For $s(e)\ne v$ both $ve$ and $pe$ vanish by orthogonality of
vertices. It follows in all cases that the $q_{v,i}$ are mutually
orthogonal projections of degree zero and
\[
 \sum_{i\in I_v} q_{v,i}=v,\qquad
 q_{v,i}e=
 \begin{cases} e& e\in E_v^i,\\ 0& e\notin E_v^i. \end{cases}
\]
For regular $v$ the sum identity uses (CK2).
Set
\[
 \Psi(v_i)=q_{v,i},\qquad \Psi(e_j)=e\,q_{t(e),j}.
\]
For $e\in E_v^i$ we have
$q_{v,i}\Psi(e_j)=\Psi(e_j)=\Psi(e_j)q_{t(e),j}$. Taking adjoints
gives the other endpoint relations. Moreover,
\[
 (e\,q_{t(e),j})^*(f\,q_{t(f),k})
 =\delta_{e,f}\delta_{j,k}\,q_{t(e),j}.
\]
A copy $v_i$ is regular precisely when its block is finite and
nonempty, since each $e$ has finitely many, but at least one, copies.
At such a copy (CK2) follows from
\[
 \sum_{e\in E_v^i}\ \sum_{j\in I_{t(e)}} e\,q_{t(e),j}e^*
 =\sum_{e\in E_v^i}ee^*=q_{v,i}.
\]
Thus the indicated images, with $\Psi(e_j^*)=q_{t(e),j}e^*$,
define a graded $*$-$K$-homomorphism
$\Psi:L_K(\widetilde Q)\to L_K(Q)$ by Definition~\ref{ckrelations}. We have
$\Psi\Phi(v)=\sum_i q_{v,i}=v$ and
$\Psi\Phi(e)=e\sum_j q_{t(e),j}=e$. Conversely, for a finite
nonempty block,
\[
 \Phi(q_{v,i})=\sum_{e\in E_v^i} T_e T_e^*
   =\sum_{e\in E_v^i}\ \sum_{j\in I_{t(e)}}e_j e_j^*=v_i
\]
by (CK2) at $v_i$.
At a sink, $\Phi(q_{v,0})=\Phi(v)=v_0$. For the unique
infinite block at an infinite emitter $v$, properness makes all
the other blocks finite and nonempty. Hence
\[
 \Phi(q_{v,i})=\Phi(v)-\sum_{k\in I_v\setminus\{i\}}\Phi(q_{v,k})
 =\sum_{k\in I_v}v_k-\sum_{k\in I_v\setminus\{i\}}v_k=v_i.
\]
Thus $\Phi\Psi(v_i)=v_i$ in all cases and
$\Phi\Psi(e_j)=T_e\,t(e)_j=e_j$, since only $e_j$ has target
$t(e)_j$ among the copies of $e$.
Both composites fix ghost edges by preservation of the involution.
Uniqueness follows since \eqref{bpisolp} also determines the
images of all ghost edges by taking adjoints.
\end{proof}

\section{The Bates--Pask out-splits as morphisms}\label{out-splits-morphisms}
\subsection{Quiver morphisms}\label{quiver-morphisms}

\begin{definition}
Let $Q=(V,E,s,t)$ and
$\widetilde Q=(\widetilde V,\widetilde E,\widetilde s,\widetilde t)$
be arbitrary quivers. A morphism of quivers
$\pi:\widetilde Q\to Q$ is a pair of maps $(\pi_V,\pi_E)$ making the diagram
\begin{equation}\label{pi}
\begin{tikzcd}[column sep=large, row sep=large]
\widetilde{V} \arrow[d, "\pi_V"']
& \widetilde{E} \arrow[l, "\widetilde{t}"'] \arrow[r, "\widetilde{s}"] \arrow[d, "\pi_E"]
& \widetilde{V} \arrow[d, "\pi_V"] \\
V
& E \arrow[l, "t"'] \arrow[r, "s"]
& V
\end{tikzcd}
\end{equation}
commute, i.e.
\begin{align}\label{comm1}
s\circ \pi_E=\pi_V\circ \widetilde s, \qquad
t\circ \pi_E=\pi_V\circ \widetilde t.
\end{align}
\end{definition}
For any quiver morphism $h$, the subscripts in $h_V$ and $h_E$
denote its vertex and edge maps. It is an isomorphism if both
maps are bijective, and a \emph{cover} if both are surjective.
A map of sets is \emph{proper} if all its fibers are finite.
A morphism of quivers is proper if both components are proper.

A morphism is \emph{sink-preserving} if its vertex map takes sinks
to sinks. Equivalently, it is \emph{emitter-reflecting}, meaning
that every vertex over an emitter is an emitter. Bijectivity on
sinks means that the vertex map restricts to a bijection from the
sinks of the domain onto those of the codomain. We use the same
convention for bijectivity on infinite emitters.

\subsection{Target-Cartesian and Source-split squares}\label{split}

For maps $a:X\to Z$ and $b:Y\to Z$ their pullback is
$X\times_Z Y=\{(x,y)\in X\times Y\mid a(x)=b(y)\}$, with the
two coordinate projections. A commutative square is
\emph{Cartesian} if the map from the remaining corner to this
pullback induced by the two adjacent arrows is bijective.
We call $\pi$ in \eqref{pi} \emph{target-Cartesian} if the left
square is Cartesian and \emph{source-split} if the right square
admits a diagonal filler (or \emph{source-lift}) $\lambda:E\to\widetilde V$ satisfying
$\lambda\pi_E=\widetilde s$ and $\pi_V\lambda=s$.
In \eqref{target-source}, $\Box$ marks the Cartesian square
and the dashed arrow in the right square denotes the chosen
filler $\lambda$.

\begin{equation}\label{target-source}
\begin{tikzcd}[column sep=large, row sep=large]
\widetilde{V} \arrow[d, "\pi_V"']
& \widetilde{E} \arrow[l, "\widetilde{t}"'] \arrow[r, "\widetilde{s}"] \arrow[d, "\pi_E"]
& \widetilde{V} \arrow[d, "\pi_V"] \\
V
& E \arrow[l, "t"'] \arrow[r, "s"]
& V.
\arrow[from=2-2, to=1-1, phantom, "\Box"]
\arrow[from=2-2, to=1-3, dashed, "{\lambda}"]
\end{tikzcd}
\end{equation}

A relabeling of two out-splits of $Q$ is a family of bijections
$\sigma_v:I_v\to I'_v$ with $E_v^i=(E'_v)^{\sigma_v(i)}$ for
all $v$ and $i\in I_v$. An isomorphism \emph{over $Q$} from
$\pi:\widetilde Q\to Q$ to $\pi':\widetilde Q'\to Q$ is a quiver
isomorphism $h:\widetilde Q\to\widetilde Q'$ satisfying $\pi'h=\pi$.
Primes distinguish the data of the second out-split or cover.
The first main result of the present paper is the following theorem.
\begin{theorem}\label{main}
For a fixed quiver $Q$, Bates--Pask out-splits up to relabeling
the blocks at each vertex are in bijection with isomorphism classes
over $Q$ of target-Cartesian, source-split covers $\pi:\widetilde Q\to Q$
that are bijective on sinks.

The out-split is proper if and only if the cover is proper and
bijective on infinite emitters.

\end{theorem}
\begin{proof}
In the proof we will use the following lemma.
\begin{lemma}\label{part12}
Let $\pi: \widetilde{Q}\rightarrow Q$ be a sink-preserving
source-split morphism of quivers. A diagonal filler
$\lambda:E\to\widetilde V$ determines a partition into nonempty blocks
\begin{align}\label{part1}
s^{-1}(v)=\coprod_{\widetilde{v}\in \pi_V^{-1}(v)}\lambda^{-1}(\widetilde{v})
\end{align}
for every emitter $v\in V$. Conversely, an indexed partition
$s^{-1}(v)=\coprod_{\widetilde v\in\pi_V^{-1}(v)}B_{\widetilde v}$
for each emitter defines a filler exactly when
$\pi_E(\widetilde e)\in B_{\widetilde s(\widetilde e)}$
for all $\widetilde e\in\widetilde E$.
\end{lemma}
\begin{proof}
Let $v$ be an emitter in $Q$. Since the morphism $\pi$ preserves sinks, any $\widetilde{v}\in \pi_V ^{-1}(v)$ is an emitter as well and hence there exists an edge $\widetilde{e}$ such that $\widetilde{v}=\widetilde{s}(\widetilde{e})$. By commutativity of the right square we have
\[
s(\pi_E(\widetilde{e}))= \pi_V(\widetilde{s}(\widetilde{e}))=\pi_V(\widetilde{v})=v,
\]
hence $e:=\pi_E(\widetilde{e})\in s^{-1}(v)$. On the other hand, since $s=\pi_V\circ \lambda$, for every $e\in \lambda^{-1}(\widetilde{v})$ we have
\[
s(e)=\pi_V(\lambda(e))=\pi_V(\widetilde{v})=v,
\]
hence $\lambda^{-1}(\widetilde{v})\subseteq s^{-1}(v)$.
But by the definition of the diagonal filler, $\widetilde{s}=\lambda \circ\pi_E$, hence we have
\[
\widetilde{v} = \widetilde{s}(\widetilde{e})=\lambda(\pi_E(\widetilde{e}))=\lambda(e)
\]
where $e\in s^{-1}(v)$.
This proves that the map
\begin{align}\label{sur}
s^{-1}(v)\longrightarrow \pi_V^{-1}(v),\qquad e\longmapsto\lambda(e)
\end{align}
induced by the source-lift $\lambda$ is surjective, and hence equivalent to a partition \eqref{part1}.
The compatibility condition follows from
$\lambda\pi_E=\widetilde s$. Conversely, send each $e$ to the index
$\widetilde v$ of its block. The indexing gives $\pi_V\lambda=s$,
and compatibility gives $\lambda\pi_E=\widetilde s$. In particular,
if $\pi_E$ is surjective, the filler is unique.
\end{proof}
Now we continue the proof of the theorem.
Assume first  that $\pi: \widetilde{Q} \to Q$ is a  target-Cartesian and source-split cover bijective on sinks.

Let
\[
\lambda:E\to \widetilde V
\]
be the diagonal filler as in \eqref{target-source}. By commutativity of both triangles in the right square complemented by $\lambda$ ,
\begin{align}\label{triang}
\pi_V\circ \lambda=s,
\qquad
\lambda\circ \pi_E=\widetilde s.
\end{align}
Every vertex over a sink is a sink by commutativity. Hence the
fiber over a sink is a singleton, and we take $I_v=\{0\}$ there.
For an emitter take $I_v=\pi_V^{-1}(v)$, or any set in bijection with
this fiber. Write the chosen identifications as
\begin{equation}\label{I}
 \theta_v:I_v\xrightarrow{\ \cong\ }\pi_V^{-1}(v).
\end{equation}
We use $(i,v)$ for the vertex corresponding to $\theta_v(i)$.
Set $E_v^i=\lambda^{-1}(\theta_v(i))$. This is empty at a sink,
and Lemma~\ref{part12} gives \eqref{part0} with nonempty blocks
at every emitter.

The identifications \eqref{I} assemble to a bijection over $V$,
\begin{equation}\label{fib}
 \coprod_{v\in V} I_v\times\{v\}
   \xrightarrow{\ \cong\ } \widetilde V,\qquad
 (i,v)\longmapsto\theta_v(i).
\end{equation}

The property of the left square in \eqref{target-source} being Cartesian, is equivalent to the bijectivity of the canonical map
\begin{align}\label{bij}
\beta:\widetilde E\longrightarrow \widetilde V\times_V E,
\qquad
\beta(\widetilde e)=\bigl(\widetilde t(\widetilde e), \pi_E(\widetilde e)\bigr)
\end{align}
where
\[
\widetilde V\times_V E
=
\{(\widetilde v, e)\in \widetilde V\times E\mid \pi_V(\widetilde v) =t(e)\}.
\]

Under $\beta$, the maps $\widetilde t$ and $\pi_E$ become
the projections $p_1$ and $p_2$, respectively, and $\widetilde s$
becomes $\lambda\circ p_2$ by \eqref{triang}. In the coordinates
of \eqref{fib} we have
\begin{equation}\label{lambda}
 \lambda(e)=(i(e),s(e)),\qquad
 i(e)\in I_{s(e)},\quad e\in E_{s(e)}^{i(e)}.
\end{equation}
With these identifications in mind, we obtain the following sequence of canonical bijections.

The maps to $V$ in the next pullbacks are $(i,v)\mapsto v$
and $e\mapsto t(e)$, restricted to the indicated sets.
First, for each fixed $e\in E$, since
\begin{align}\label{pull}
\Big( I_{v}\times \{v\}\Big)\times_{V}\{e\}
\cong
\begin{cases}
\emptyset & \text{if $v\neq t(e)$}, \\
I_{t(e)}\times \{e\}  & \text{if $v=t(e)$},
\end{cases}
\end{align}
we obtain
\begin{equation}\label{edge}
\begin{aligned}
\widetilde E &\cong \widetilde V\times_V E\\
 &\cong\coprod_{v\in V}\bigl((I_v\times\{v\})\times_V E\bigr)
 \cong \coprod_{e\in E} I_{t(e)}\times\{e\},
\end{aligned}
\end{equation}
and hence we get the identification of $\widetilde E$ with the new set of edges as in \eqref{newQ} of the Bates--Pask out-split.

Second, under these bijections $(j,e)$ corresponds to
$((j,t(e)),e)$ in $\widetilde V\times_V E$. Consequently,
\[
 \widetilde t(j,e)=(j,t(e)),\qquad
 \widetilde s(j,e)=\lambda(e)=(i(e),s(e)).
\]
The source block determines $i(e)$ by \eqref{lambda}, and for
each $i\in I_v$ we have
\begin{equation}\label{block}
 E_v^i=\lambda^{-1}((i,v)).
\end{equation}
These are exactly \eqref{newt} and \eqref{news}.

Conversely, for a Bates--Pask out-split, define the
projections for $i\in I_v$ and $j\in I_{t(e)}$ by
\begin{align}\label{projections}
\pi_V(i,v)=v,\qquad \pi_E(j,e)=e.
\end{align}
By the very definitions \eqref{newt}-\eqref{news} of $\widetilde t$ and $\widetilde s$ the equalities \eqref{comm1} hold which means that \eqref{projections}  form a morphism $\pi :\widetilde Q\rightarrow Q$ of quivers. It is clear from \eqref{projections} that $\pi_V$ and $\pi_E$ are  surjective, hence $\pi$ is a cover.

For every emitter $v$ and each $(i,v)$ over it, choose
$e\in E_v^i$ and $j\in I_{t(e)}$. The edge $(j,e)$ has source
$(i,v)$ by \eqref{news}. Every vertex over an emitter is therefore
an emitter. Each sink $v$ has just one copy $(0,v)$, itself a sink,
so $\pi$ is bijective on sinks.

For the projection \eqref{projections}, the canonical map
\eqref{bij} and its inverse are
\begin{equation}\label{revedge}
 (j,e)\longmapsto ((j,t(e)),e),\qquad
 ((j,v),e)\longmapsto(j,e).
\end{equation}
The pullback condition gives $v=t(e)$, so both assignments are
well defined and $\pi$ is target-Cartesian.

To prove that $\pi$ is source-split, we define the map $\lambda$ as in \eqref{lambda}. Again, the fact that such $\lambda$ satisfies \eqref{triang} is an immediate consequence of \eqref{projections}, \eqref{lambda}, and \eqref{news}.
The recovered blocks agree with the original ones by \eqref{block}.
Conversely, \eqref{fib} and \eqref{bij} identify the reconstructed
cover with the original cover over $Q$. For an isomorphism $h$
over $Q$ from $\pi$ to $\pi'$, let $\lambda'$ be the source-lift
of $\pi'$ and write $\widetilde s'$ for the source map of
$\widetilde Q'$. Then
\[
 \lambda'\pi_E=\lambda'\pi'_E h_E=\widetilde s' h_E
 =h_V\widetilde s=h_V\lambda\pi_E .
\]
Thus $\lambda'=h_V\lambda$ by surjectivity of $\pi_E$.
Since $\pi'_Vh_V=\pi_V$, the map $h_V$ restricts to a bijection
of the fibers over each $v$. With the identifications
\eqref{I} for the two covers, let $\sigma_v$ be the unique
bijection such that $\theta'_v\sigma_v=h_V\theta_v$. Then
\[
  (E'_v)^{\sigma_v(i)}
  =(\lambda')^{-1}\bigl(h_V\theta_v(i)\bigr)
  =\lambda^{-1}\bigl(\theta_v(i)\bigr)=E_v^i,
\]
where the middle equality uses injectivity of $h_V$. Conversely,
a relabeling $\sigma_v:I_v\to I'_v$ preserving blocks gives an
isomorphism over $Q$ by $(i,v)\mapsto(\sigma_v(i),v)$ and
$(j,e)\mapsto(\sigma_{t(e)}(j),e)$. Indeed, these bijections
preserve the target by \eqref{newt}, and block preservation gives
$i'(e)=\sigma_{s(e)}(i(e))$, as required by \eqref{news}.

Suppose first that the Bates--Pask out-split is proper. The
fiber over a sink is a singleton. Over a regular vertex $v$
it is finite by the surjection \eqref{sur}, and over an
infinite emitter it is finite by properness of the out-split.
Thus $\pi_V$ is proper. By \eqref{bij}, for each $e\in E$
the map $\widetilde t$ identifies $\pi_E^{-1}(e)$ with
$\pi_V^{-1}(t(e))$, so $\pi_E$ is proper as well.

Whenever $\pi_E$ is proper and surjective, a subset $B$ of $E$
is finite if and only if $\pi_E^{-1}(B)$ is finite. One
implication uses finite fibers, the other the equality
$\pi_E(\pi_E^{-1}(B))=B$. Applying this to \eqref{block} and
using \eqref{triang} for $\widetilde v=(i,v)$, we obtain
\[
 \widetilde s^{-1}(\widetilde v)
 =\pi_E^{-1}\bigl(\lambda^{-1}(\widetilde v)\bigr)
 =\pi_E^{-1}(E_v^i),
\]
and hence
\begin{equation}\label{infblock}
 E_v^i\ \text{is infinite}
 \quad\Longleftrightarrow\quad
 \widetilde s^{-1}(\widetilde v)\ \text{is infinite}.
\end{equation}
Thus exactly one copy of each infinite emitter is an infinite
emitter. Conversely, an infinite emitter $\widetilde v$ can
lie only over an infinite emitter. Indeed, the first equality
in \eqref{comm1} gives
\begin{align}\label{infin}
\widetilde s^{-1}(\pi_V^{-1}(\pi_V(\widetilde v)))=\pi_E^{-1}(s^{-1}(\pi_V(\widetilde v)))
\end{align}
The left side contains the infinite set
$\widetilde s^{-1}(\widetilde v)$, so properness of $\pi_E$
forces $s^{-1}(\pi_V(\widetilde v))$ to be infinite. This proves
bijectivity on infinite emitters.

Conversely, suppose the cover is proper and bijective on infinite
emitters. Each $I_v$ is finite by \eqref{I}. The argument for
\eqref{infblock} uses only properness and surjectivity of
$\pi_E$. Each infinite emitter has exactly one infinite emitter
above it, hence exactly one infinite block. This proves
properness of the out-split.
\end{proof}

An immediate consequence of the explicit form of the isomorphism of Leavitt path algebras in the Bates--Pask out-split Theorem \ref{bp} and our Theorem \ref{main} is the following corollary.
\begin{corollary}\label{diagriso}
Let $\pi:\widetilde Q\to Q$ be a proper target-Cartesian,
source-split cover bijective on sinks and on infinite emitters.
It induces a graded $*$-$K$-algebra isomorphism
\[
\pi^*: L_K(Q)\rightarrow L_K(\widetilde Q),
\]
uniquely determined on standard generators as follows
\begin{align}\label{isolp}
v\mapsto \sum_{\widetilde v\in \pi_V^{-1}(v)}\widetilde v,\qquad e\mapsto \sum_{\widetilde e\in \pi_E^{-1}(e)}\widetilde e.
\end{align}
\end{corollary}
\begin{proof}
By Theorem~\ref{main} choose a proper out-split projection
$p:Q'\to Q$ and an isomorphism $h:Q'\to\widetilde Q$ with
$\pi h=p$. Relabeling vertices and edges by $h_V,h_E$ and taking
adjoints on the ghosts preserves orthogonality and the relations
\textup{(CK0)} and \textup{(CK1)} by bijectivity and preservation
of endpoints. The bijection on outgoing edges at each vertex
preserves regularity and carries each \textup{(CK2)} sum onto
the corresponding sum. This defines a graded $*$-$K$-isomorphism
whose inverse is given by $h^{-1}$. Composing it with the
isomorphism of Theorem~\ref{bp} gives \eqref{isolp}, since $h$
maps each fiber of $p$ bijectively onto the corresponding fiber
of $\pi$. These sums determine the map independently of the
chosen presentation, including its values on ghost edges.
\end{proof}
For a cover $\pi$ as in Corollary~\ref{diagriso}, the superscript
in $\pi^*$ denotes the map defined by the fiber sums in
\eqref{isolp}. For the projection \eqref{projections}, this gives
$\pi^*=\Phi$ of \eqref{bpisolp}. On an algebra element $a$, the superscript in $a^*$
denotes the involution. In Section~\ref{lpa-section} we promote the fiber sums to a
functor, using the notions of hypercategory and recomposition
system defined in Subsections~\ref{hypsec} and~\ref{recomp-section},
respectively.

\par\ifdim\dimexpr\pagegoal-\pagetotal\relax<11\baselineskip\newpage\fi
\section{The convolution hypercategory of quivers}\label{ambient-section}
\subsection{Hypercategories}\label{hypsec}
We regard a hypercategory as a category enriched in the monoidal
category of sets and relations, with Cartesian product as tensor
product. We require that at each object $X$ the unit relation
from the one-point set to the set of morphisms from $X$ to $X$
select exactly one element, denoted by $1_X$.
We take the quivers and $K$ in a fixed universe. We form
the categories of quivers, their path categories and their
ordinary localizations in a larger universe, in which the sets
of objects and morphisms of these categories are small.
For the general path constructions below we likewise choose
the universe so that the given hypercategory is small.

\begin{definition}
A \emph{hypercategory} has a class $M$ of \emph{morphisms} and
a distinguished subclass $I\subseteq M$ of \emph{identities}.
We identify each object $X$ with its identity $1_X$. Every
morphism $f:X\to Y$ has a unique \emph{domain} $X$ and
\emph{codomain} $Y$. The morphisms with given domain and
codomain form a set.

Write $\frac{M}{M}$ for the class of concatenable pairs
$\tfrac{g}{f}$, where $f:X\to Y$ and $g:Y\to Z$. A path is
a finite sequence of successively concatenable morphisms, read
from bottom to top. We include the empty path at each object.
Stacking paths with matching endpoints gives the
\emph{associative concatenation} of paths. The unique identities
concatenable immediately above and below $f$ are $1_Y$ and $1_X$,
respectively.

The \emph{relation of composition}
\begin{equation}\label{additom}
 \tripod\ \subseteq \left(\frac{M}{M}\right)\times M
\end{equation}
relates $\tfrac{g}{f}$ only to morphisms $h:X\to Z$.
We write $\tfrac{g}{f}\tripod h$ and call $h$ a composite of
$g$ and $f$. A concatenable pair may have no composite or
more than one. The relation is \emph{associative} if for all
$f:X\to Y$, $g:Y\to Z$, $k:Z\to T$ and $m:X\to T$,
\begin{equation}\label{assoc}
\begin{aligned}
 &\exists\,u:X\to Z\quad
 \bigl(\tfrac{g}{f}\tripod u\ \text{and}\ \tfrac{k}{u}\tripod m\bigr)\\
 \Longleftrightarrow\quad
 &\exists\,v:Y\to T\quad
 \bigl(\tfrac{k}{g}\tripod v\ \text{and}\ \tfrac{v}{f}\tripod m\bigr).
\end{aligned}
\end{equation}
It is \emph{unital} with respect to $I$ if for all $f,h:X\to Y$,
\begin{equation}\label{identS}
 \frac{1_Y}{f}\tripod h
 \quad\Longleftrightarrow\quad h=f\quad\Longleftrightarrow\quad
 \frac{f}{1_X}\tripod h.
\end{equation}
We require both properties.

A \emph{sub-hypercategory} has a subclass of the objects and
a subclass of the morphisms between them, including the identities
of its objects. The restricted relation of composition must itself
be associative and unital. In particular, closure under every
ambient composite of retained morphisms suffices, since both
intermediate composites in \eqref{assoc}, whenever they occur,
are then retained.

A \emph{functor} $F$ from a hypercategory to an ordinary category
assigns objects to objects and morphisms to morphisms, preserves
domains, codomains and identities, and satisfies
\[
  \tfrac{g}{f}\tripod h\quad\Longrightarrow\quad F(h)=F(g)F(f).
\]
An ordinary category is a hypercategory in which each concatenable
pair has exactly one composite. In this case the above condition
is the usual functor law.
\end{definition}

\begin{definition}\label{univ}
The \emph{associated category} of a hypercategory is the quotient
of the free category on its underlying quiver by the following
congruence. The objects are unchanged. The morphisms of the free
category are paths, composed by concatenation. Write $[m]$ for
the path of length one determined by $m$ and $\varepsilon_X$ for
the empty path at $X$. Take the smallest equivalence relation
on parallel paths compatible with concatenation on either side
and generated by
\begin{equation}
 [m_2]\circ[m_1]\equiv[m]\quad\text{whenever}\quad
 \tfrac{m_2}{m_1}\tripod m,
\end{equation}
together with $[1_X]\equiv\varepsilon_X$ for every $X$.

Write $\mathcal C$ for the associated category and $\overline p$
for the class of a path $p$. Thus
\[
 1_X=\overline{\varepsilon_X}=\overline{[1_X]},\qquad
 \overline q\circ\overline p=\overline{q\circ p}
\]
for composable paths $p,q$. The \emph{universal functor} $\iota$
fixes objects and sends $m$ to $\overline{[m]}$. Thus
$\iota(1_X)=1_X$, and each recomposition
$\tfrac{m_2}{m_1}\tripod m$ gives
$\iota(m_2)\circ\iota(m_1)=\iota(m)$ by the defining congruence.
Any functor $F$ from the hypercategory
to an ordinary category $\mathcal D$ extends uniquely to paths
by composition. It respects the generating relations, so there
is a unique functor $L:\mathcal C\to\mathcal D$ with $L\iota=F$.

Given a distinguished class of morphisms of the hypercategory,
let $W_0$ be its image under $\iota$. We use the
\emph{associated category localized at $W_0$},
\[
  \ell:\mathcal C\longrightarrow\mathcal C[W_0^{-1}].
\]
The objects are unchanged. Adjoin to the arrows of $\mathcal C$
a formal inverse $w^{-1}:Y\to X$ for each $w:X\to Y$ in $W_0$.
Take composable words modulo the relations of $\mathcal C$ and
the two inverse laws
\[
 w^{-1}\ell(w)=1_X,\qquad \ell(w)w^{-1}=1_Y,
\]
where $\ell$ sends each arrow of $\mathcal C$ to its image.

The composite $\ell\iota$ is universal among functors to ordinary
categories sending the distinguished morphisms to isomorphisms.
Indeed, for any such $F$ the functor $L$ above inverts $W_0$.
Putting $\widetilde L(\ell(f))=L(f)$ for $f$ in $\mathcal C$
and $\widetilde L(w^{-1})=L(w)^{-1}$ for $w\in W_0$ respects
all the relations and uniquely determines a functor
$\widetilde L:\mathcal C[W_0^{-1}]\to\mathcal D$ with
$\widetilde L\ell\iota=F$. Indeed, this last equality forces
$\widetilde L\ell=L$ by the universal property of $\iota$,
and then the inverse laws force the values on the new arrows.
\end{definition}

The following observation concerns the associated category
before localization. Suppose every concatenable pair has at most
one composite.
A path represents a single morphism $h$ of the hypercategory in
the associated category if and only if $h$ is a composite of the
path. Indeed, for a fixed bracketing take all composites allowed by
$\tripod$ at each step. For a path of length one take its sole
morphism, and for the empty path at $X$ take $1_X$.
Any two bracketings are connected by successive reassociations
of three adjacent subpaths, each preserving the set of composites
by \eqref{assoc}. To apply a generating relation inside a longer
path, first bracket the affected pair together. When it has a
composite $m$, its set of composites is exactly $\{m\}$ by
uniqueness. Replacing the pair by $[m]$ or conversely therefore
preserves the set of composites of the whole path. Insertion or
removal of an identity does so by \eqref{identS}. Hence a path
equivalent to $[h]$ has $h$ as a composite. Conversely, a composite
$h$ gives successive reductions of the path to $[h]$, using the
identity relation for the empty path. In particular, distinct
morphisms of the hypercategory remain distinct in the associated
category.
\subsection{Recomposition systems}\label{recomp-section}
We use a strict double category $\mathbb D$ \cite{e63}.
Its cells are squares with horizontal and vertical boundary arrows.
Horizontal and vertical pasting are associative and unital and
satisfy interchange. The vertical identity at a horizontal arrow
is the identity cell for vertical pasting, with that arrow on top
and bottom and identity maps on the sides. A cell is vertically
invertible if it has a two-sided inverse for vertical pasting.

In the quiver application of this subsection the objects of $\mathbb D$ are sets,
the horizontal arrows are functions, and the vertical arrows are
surjections, required to be proper in the proper case. The cells
are commutative squares. For a class $C$ of cells, $\frac{C}{C}$
denotes the class of pairs $\tfrac{c_2}{c_1}$ with the bottom
of $c_2$ equal to the top of $c_1$. We use the same notation
for pairs of spans of cells, with matching required on both sides.
A \emph{decomposition} is a
coassociative, counital relation from cells to such pairs.

We compare the $2$-out-of-$3$ property for ordinary composition
with the same property for a relation of composition.
\begin{definition}
In an ordinary category a class of \emph{formal weak equivalences}
contains all isomorphisms, is closed under retracts in the arrow
category, and satisfies the $2$-out-of-$3$ property, as detailed
in Definition~\ref{formalordinary}.
For a relation of composition $\tripod$, a class has the
\emph{$2$-out-of-$3$ property with respect to $\tripod$} if,
whenever $\tfrac{g}{f}\tripod h$, membership of any two of $f,g,h$
implies membership of the third. This condition does not require
every concatenable pair to have a composite. For diagrams, we
take retracts in the indicated category of diagrams.
\end{definition}

\begin{definition}\label{recompsys}
Fix a strict double category $\mathbb D$. We read vertical stacks
from bottom to top as arrows between horizontal arrows. The
vertical boundary maps in the quiver diagrams point downwards,
so the boundary of a composite is calculated by applying the
upper map first. On the left use ordinary vertical pasting of
cells of $\mathbb D$. On the right fix an ambient class $R_0$
of cells, possibly with chosen structure, containing one designated
vertical identity for each horizontal arrow. Fix a decomposition
relation $r\rightsquigarrow(r_2,r_1)$ in $R_0$. The factors stack
with the same top and bottom as $r$, and their vertical boundaries
compose to those of $r$. The transpose of the relation is given by
\[
  \tfrac{r_2}{r_1}\tripod r\quad\Longleftrightarrow\quad
  r\rightsquigarrow(r_2,r_1).
\]
Coassociativity and counitality mean that this transpose satisfies
\eqref{assoc} and \eqref{identS} with the designated identities.
For retracts, specify the categories of diagrams in which the
left and right cells are regarded as objects. For a structured
right cell, vertical invertibility below refers to its underlying
cell in $\mathbb D$.

A \emph{recomposition system} in this setting consists of
\begin{itemize}
\item a \emph{left class} $L$ of cells \emph{closed under vertical
composition}, that is, under vertical pasting,
\item a \emph{right class} $R\subseteq R_0$ of cells such that, for every
$r\rightsquigarrow(r_2,r_1)$ in $R_0$,
\[
 r\in R\quad\Longleftrightarrow\quad r_2,r_1\in R,
\]
\item the class $S$ of all horizontal spans $(\ell,r)$, $\ell\in L$, $r\in R$,
sharing their middle vertical arrow, with horizontal arrows pointing
outwards. In the quiver case we require in addition that the two
outer vertical arrows agree, including their endpoints.
\end{itemize}
We require $L$ to contain all vertically invertible cells of
$\mathbb D$ and $R$ to contain every cell of $R_0$ whose underlying
cell is vertically invertible, including the designated identities.
Both classes must be closed under the specified retracts of
diagrams. We require the $2$-out-of-$3$ property for $L$ under
vertical composition among the cells of $\mathbb D$. The displayed
condition says that $R$ is \emph{closed under vertical decomposition}
and under the transposed relation of composition. It implies the
$2$-out-of-$3$ property with respect to $\tripod$. The restriction
to $R$ still satisfies \eqref{assoc} and \eqref{identS}, since
all intermediate composites of pairs in $R$ belong to $R$.

The objects are horizontal spans, with equal outer objects in the
quiver case. In the quiver case a move from the bottom quiver
to the top quiver is represented by the quiver morphism pointing
from top to bottom, together with the specified right cell
structure. We assume that the cell pairs between any fixed two
spans form a set. The bottom span of a cell pair is its domain and
the top span is its codomain. When the horizontal arrows carry
marks, as in Section~\ref{lpa-section}, a quiver span has a target on the left
and a source on the right. All compatible cell pairs between
such spans are retained.
\end{definition}
\begin{samepage}
\begin{proposition}\label{spanprop}
For every recomposition system the horizontal spans are the
objects of a hypercategory with class of morphisms $S$.
Its distinguished subclass $I$ consists of pairs of vertical
identities, using the designated identity on the right.
Its relation of composition
\begin{equation}\label{rel}
 \tripod\ \subseteq \left(\frac{S}{S}\right)\times S
\end{equation}
is given on stacked pairs by
\begin{equation}\label{reldef}
 \frac{(\ell_2,r_2)}{(\ell_1,r_1)}\tripod(\ell,r)
 \quad\Longleftrightarrow\quad
 \frac{\ell_2}{\ell_1}\tripod\ell
 \quad\textnormal{and}\quad
 \frac{r_2}{r_1}\tripod r .
\end{equation}
On the left, $\tfrac{\ell_2}{\ell_1}\tripod\ell$ means that
$\ell$ is the ordinary vertical pasting of $\ell_2$ above $\ell_1$.
On the right, $\tfrac{r_2}{r_1}\tripod r$ means that $r$
decomposes into $r_2$ above $r_1$.
\end{proposition}
\end{samepage}
\begin{proof}
For a stack of three spans, either bracketing gives the same left
cell by associativity of pasting. On the right, \eqref{assoc}
identifies the possible composites of the two bracketings. Each
intermediate right cell has as its middle boundary the composite
of the corresponding two middle vertical arrows. This is precisely
the boundary of the pasted intermediate left cell. The same argument
applies to the outer arrows when they are required to agree.
Thus each intermediate pair is again a span in $S$. The two unit
laws follow from the identity pastings on the left and \eqref{identS}
on the right.
\end{proof}
\begin{definition}\label{convcategory}
The resulting relation $\tripod$ defined as \eqref{reldef} will be
called \emph{recomposition}, the resulting hypercategory will be
called the \emph{convolution hypercategory}, and its
associated category $\mathcal C$ will be called the
\emph{convolution category} of the given recomposition system.

For a convolution hypercategory of quivers containing the proper
Bates--Pask out-splits, we take these moves as the distinguished
morphisms in Definition~\ref{univ}. We use the convolution
category localized at their images
\[
 W_0=\{\,\iota(m)\mid m\text{ is a proper Bates--Pask out-split}\,\}
 \quad\text{in }\mathcal C .
\]
Here $\mathcal C$ is formed from all the moves of the given
hypercategory. Each recomposition $\tfrac{g}{f}\tripod h$
imposes $\iota(g)\iota(f)=\iota(h)$ in $\mathcal C$.
The image of a single move is the class of a path of length
one. Passing to the associated category of a sub-hypercategory
also includes composites of arbitrary finite paths of its moves.
\end{definition}
For the rest of this subsection $\mathbb D$ denotes the double
category of sets and commutative squares described above, with
surjective vertical maps, required to have finite fibers in the
proper case. These two choices of vertical maps are both closed
under composition. In the proper case a fiber of a composite is
a finite union of finite fibers. The horizontal arrows are arbitrary
maps. Where a lemma concerns arbitrary commutative squares of sets,
the only restrictions on their vertical maps are those stated
in the lemma. We first construct the two operations used in
\eqref{reldef} for Cartesian left cells and all split right cells.
We then restrict the right cells by preservation of sinks in
Proposition~\ref{sinksystem} and by the bijectivity conditions
of Theorem~\ref{main} in Subsection~\ref{proper-sub-section}.
\begin{lemma}\label{cartcat}
In the double category $\mathbb D$
the class $L$ of Cartesian squares is a class of morphisms of a hypercategory, where the bottom and top horizontal arrows of these squares are their domain and codomain, respectively.
\end{lemma}
\begin{proof}
For a square with bottom $t:E\to V$ and top
$\widetilde t:\widetilde E\to\widetilde V$, the map \eqref{bij}
is bijective precisely when, for every $u\in\widetilde V$,
\[
 \pi_E:\widetilde t^{-1}(u)\longrightarrow t^{-1}(\pi_V(u))
\]
is bijective. Indeed, these are the restrictions of the comparison
map to the fibers over $u$, identifying $(u,e)$ with $e$.
In a vertical pasting the restricted maps compose. Thus Cartesian
squares paste, and the vertical identities are Cartesian.
Associativity and the unit laws follow from those for maps of
sets. With bottom as domain and top as codomain this gives a
category and hence a hypercategory.
\end{proof}
\begin{lemma}\label{splitcat}
In the double category $\mathbb D$
the class $R_0$ of split commutative squares with a chosen diagonal filler is a class of morphisms of a hypercategory, where the bottom and top horizontal arrows of these squares are their domain and codomain, respectively.
\end{lemma}

\begin{proof}
We define the relation of composition $\tripod$ on split
commutative squares by transposing the following decomposition.
We include the diagonal filler in the data of a split square.
It is unique since $\lambda\pi_E=\widetilde s$ and $\pi_E$
is surjective.

To define this decomposition, we introduce a graphical simplification.
The filler and the two vertical maps recover both horizontal
maps by \eqref{triang}. We can therefore record the square by
its \emph{linear reduction}
\begin{equation}\label{linred}
\begin{tikzcd}[column sep=large]
\widetilde{E}  \arrow[r, "\pi_E"]
& E \arrow[r, "\lambda", dashed]& \widetilde{V} \arrow[r, "\pi_V"]  & V.
\end{tikzcd}
\end{equation}
\par\noindent\begin{minipage}{\linewidth}
Number the rows from the bottom, starting at $0$. For $X=E,V$
write $X_0=X$, $X_1=\widetilde X$, $X_2=\doublewidetilde X$ and
$X_3=\triplewidetilde X$. The horizontal map in row $i$ is
$s_i:E_i\to V_i$, with $s_0=s$, $s_1=\widetilde s$,
$s_2=\doublewidetilde s$ and $s_3=\triplewidetilde s$.
The subscript of $\pi$ records the row of its codomain, even
when two rows have equal underlying sets. Tildes over the
whole map indicate composition as follows.
\[
\begin{aligned}
 \pi_{X_i}&:X_{i+1}\to X_i &&(0\le i\le 2),\\
 \widetilde{\pi_{X_i}}&=\pi_{X_i}\circ\pi_{X_{i+1}}
                  :X_{i+2}\to X_i &&(i=0,1),\\
 \doublewidetilde{\pi_X}&=\pi_X\circ\pi_{\widetilde X}
                  \circ\pi_{\doublewidetilde X}:X_3\to X_0 .
\end{aligned}
\]
A filler from row $i$ to row $j$ has type $E_i\to V_j$.
Tildes on $\lambda$ specify the starting row, and each $L$ in
the superscript adds one row to the span of the filler. Thus
\[
\begin{aligned}
 \lambda &:E_0\to V_1, &\widetilde\lambda &:E_1\to V_2,
    &\doublewidetilde\lambda &:E_2\to V_3,\\
 \lambda^L &:E_0\to V_2, &\widetilde\lambda^L &:E_1\to V_3,
    &\lambda^{LL} &:E_0\to V_3 .
\end{aligned}
\]
In \eqref{dec}, $r_1$ is the lower square, $r_2$ the upper
square and $r$ the outer square on the right. Thus the diagram
reads $\tfrac{r_2}{r_1}\tripod r$.
\end{minipage}\par

Consider the following decomposition of $r$.
\begin{equation}\label{dec}
\begin{tikzcd}[column sep=large, row sep=large]
 \doublewidetilde{E} \arrow[r, "\doublewidetilde{s}"] \arrow[d, "\pi_{\widetilde{E}}"'] & \doublewidetilde{V} \arrow[d, "\pi_{\widetilde{V}}"] \\
 \widetilde{E} \arrow[r, "\widetilde{s}"] \arrow[d, "\pi_E"'] \arrow[ur, "\widetilde{\lambda}", dashed] & \widetilde{V} \arrow[d, "\pi_V"]  \\
 E \arrow[r, "s"'] \arrow[ur, "\lambda", dashed] & V
\end{tikzcd}\hspace{20pt} \raisebox{-7pt}{$\tripod$}\hspace{20pt}
\begin{tikzcd}[column sep=large, row sep=large]
\doublewidetilde{E} \arrow[r, "\doublewidetilde{s}"] \arrow[d, "\widetilde{\pi_E}"'] & \doublewidetilde{V} \arrow[d, "\widetilde{\pi_V}"] \\
E \arrow[r, "s"'] \arrow[ur, "\lambda^L", dashed] & V
\end{tikzcd}
\end{equation}
The diagonal $\lambda^L$ in the outer square is a filler precisely when
\begin{align}\label{tildetriang}
\widetilde{\pi_V}\circ \lambda^L=s,\\
\lambda^L\circ \widetilde{\pi_E}=\doublewidetilde{s}.
\end{align}
To obtain the two squares on the left, choose factorizations
within the specified class of vertical maps
\begin{align}
\widetilde{\pi_V}&=\pi_V\circ \pi_{\widetilde V},\label{tildepiV}\\
\widetilde{\pi_E}&=\pi_E\circ \pi_{\widetilde E}\label{tildepiE}
\end{align}
and next define
\begin{equation}\label{twosplit}
\begin{aligned}
\widetilde{s}&:=\pi_{\widetilde V}\circ \lambda^L\circ \pi_E,\\
\lambda&:=\pi_{\widetilde V}\circ \lambda^L,\\
\widetilde{\lambda}&:=\lambda^L\circ \pi_E.
\end{aligned}
\end{equation}
Indeed, by following simple calculations we prove  that the resulting two squares are commutative
\begin{align}
\pi_{V} \circ  \widetilde{s}= \pi_V\circ\pi_{\widetilde V}\circ \lambda^L\circ \pi_E = \widetilde{\pi_V} \circ \lambda^L\circ \pi_E = s\circ \pi_E,\\
\pi_{\widetilde V} \circ  \doublewidetilde{s}= \pi_{\widetilde V}\circ   \lambda^L\circ \widetilde{\pi_E} =\pi_{\widetilde V}\circ   \lambda^L\circ \pi_E\circ \pi_{\widetilde E}= \widetilde{s}\circ \pi_{\widetilde E},
\end{align}
and that $\lambda$ and $\widetilde \lambda$ are their diagonal fillers
\begin{align}
\pi_V\circ \lambda &= \pi_V\circ \pi_{\widetilde V}\circ \lambda^L = \widetilde{\pi_V}\circ \lambda^L = s\\
\lambda\circ \pi_E &= \pi_{\widetilde V}\circ \lambda^L\circ \pi_E = \widetilde{s}\\
\pi_{\widetilde V}\circ \widetilde{\lambda}&= \pi_{\widetilde V}\circ \lambda^L\circ \pi_E = \widetilde{s}
,\\
\widetilde{\lambda}\circ \pi_{\widetilde E}&=\lambda^L\circ \pi_E\circ \pi_{\widetilde E}=\lambda^L\circ \widetilde{\pi_E}=\doublewidetilde s.
\end{align}
Thus $\tfrac{r_2}{r_1}\tripod r$ holds precisely when the
boundaries satisfy \eqref{tildepiV}--\eqref{tildepiE} and the two
given fillers are induced by the outer filler as in \eqref{twosplit}.
For a fixed pair, this says that $\widetilde\lambda$ must factor
through $\pi_E$. Indeed, if $\widetilde\lambda=\lambda^L\pi_E$,
then $\pi_{\widetilde V}\lambda^L\pi_E=\widetilde s=\lambda\pi_E$,
so surjectivity gives $\pi_{\widetilde V}\lambda^L=\lambda$.
We therefore have the two outer triangle identities
\[
 \widetilde{\pi_V}\lambda^L=\pi_V\lambda=s,\qquad
 \lambda^L\widetilde{\pi_E}
   =\widetilde\lambda\pi_{\widetilde E}=\doublewidetilde s .
\]
Such a factorization exists precisely when $\widetilde\lambda$
is constant on each fiber of $\pi_E$. In fact, then
$\lambda^L(e)$ is the common value on the nonempty fiber over $e$,
so $\lambda^L$ is uniquely determined.

To prove associativity of $\tripod$ we verify coassociativity
of decomposition. Consider a split square with linear reduction
\begin{equation}
\begin{tikzcd}[column sep=large]
\triplewidetilde{E}  \arrow[r, "\doublewidetilde{\pi_E}"]
& E \arrow[r, "\lambda^{LL}", dashed]& \triplewidetilde{V} \arrow[r, "\doublewidetilde{\pi_V}"]  & V,
\end{tikzcd}
\end{equation}
and decompose it in two ways into three split squares, the top, the middle and the bottom, as follows.

On one hand, perform the decomposition according to
\begin{equation}
\begin{tikzcd}[column sep=large]
\triplewidetilde{E}  \arrow[r, "\pi_{\doublewidetilde{E}}"] & \doublewidetilde{E}  \arrow[r, "\widetilde{\pi_{E}}"] \arrow[rr,  out=-45, in=225, dashed, "\doublewidetilde \lambda"]
& E \arrow[r, "\lambda^{LL}", dashed] \arrow[rr, out=45, in=135, dashed, "\lambda^L"]& \triplewidetilde{V} \arrow[r, "\pi_{\doublewidetilde{V}}"] & \doublewidetilde{V} \arrow[r, "\widetilde{\pi_{V}}"]  & V,
\end{tikzcd}
\end{equation}
into the following (written as linear reductions) top
\begin{equation}\label{top'}
\begin{tikzcd}[column sep=large]
\triplewidetilde{E}  \arrow[r, "\pi_{\doublewidetilde E}"] & \doublewidetilde{E} \arrow[r,  dashed, "\doublewidetilde \lambda"]
& \triplewidetilde{V} \arrow[r, "\pi_{\doublewidetilde V}"] & \doublewidetilde{V},
\end{tikzcd}
\end{equation}
and  intermediate bottom
\begin{equation}
\begin{tikzcd}[column sep=large]
 \doublewidetilde{E}  \arrow[r, "\widetilde{\pi_{E}}"]
& E  \arrow[r, dashed, "\lambda^L"]&  \doublewidetilde{V} \arrow[r, "\widetilde{\pi_{V}}"]  & V
\end{tikzcd}
\end{equation}
split squares. Next, decompose the intermediate bottom split square according to
\begin{equation}
\begin{tikzcd}[column sep=large]
\doublewidetilde{E}  \arrow[r, "\pi_{\widetilde{E}}"] & \widetilde{E}  \arrow[r, "\pi_{E}"] \arrow[rr,  out=-45, in=225, dashed, "\widetilde \lambda"]
& E \arrow[r, "\lambda^{L}", dashed] \arrow[rr, out=45, in=135, dashed, "\lambda"]& \doublewidetilde{V} \arrow[r, "\pi_{\widetilde{V}}"] & \widetilde{V} \arrow[r, "\pi_{V}"]  & V,
\end{tikzcd}
\end{equation}
into the following  middle and bottom split squares,  linearly reduced to
\begin{equation}\label{middle'}
\begin{tikzcd}[column sep=large]
\doublewidetilde{E}  \arrow[r, "\pi_{\widetilde E}"] & \widetilde{E} \arrow[r,  dashed, "\widetilde \lambda"]
& \doublewidetilde{V} \arrow[r, "\pi_{\widetilde V}"] & \widetilde{V},
\end{tikzcd}
\end{equation}
\begin{equation}\label{bottom'}
\begin{tikzcd}[column sep=large]
 \widetilde{E}  \arrow[r, "\pi_{E}"]
& E  \arrow[r, dashed, "\lambda"]&  \widetilde{V} \arrow[r, "\pi_{V}"]  & V.
\end{tikzcd}
\end{equation}
In effect, we obtain the top, the middle and the bottom split squares with linear reductions \eqref{top'}, \eqref{middle'}, and \eqref{bottom'},  with diagonal fillers
\begin{align}
\doublewidetilde \lambda & = \lambda^{LL}\circ  \widetilde{\pi_E}=\lambda^{LL}\circ  \pi_E \circ \pi_{\widetilde{E}} ,\label{ttlambda'}\\
\widetilde \lambda & = \lambda^L\circ \pi_E=\pi_{\doublewidetilde{V}}\circ \lambda^{LL}\circ  \pi_E,\label{tlambda'}\\
\lambda & =  \pi_{\widetilde{V}}\circ \lambda^{L}=\pi_{\widetilde{V}}\circ \pi_{\doublewidetilde{V}}\circ \lambda^{LL}\label{lambda'}
\end{align}
respectively.

On the other hand, perform the decomposition according to
\begin{equation}
\begin{tikzcd}[column sep=large]
\triplewidetilde{E}  \arrow[r, "\widetilde{\pi_{\widetilde{E}}}"] & \widetilde{E}  \arrow[r, "\pi_{E}"] \arrow[rr,  out=-45, in=225, dashed, "\widetilde{\lambda}^L"]
& E \arrow[r, "\lambda^{LL}", dashed] \arrow[rr, out=45, in=135, dashed, "\lambda"]& \triplewidetilde{V} \arrow[r, "\widetilde{\pi_{\widetilde{V}}}"] & \widetilde{V} \arrow[r, "\pi_{V}"]  & V,
\end{tikzcd}
\end{equation}
into the following (written as linear reductions) intermediate top
\begin{equation}\label{intertop}
\begin{tikzcd}[column sep=large]
\triplewidetilde{E}  \arrow[r, "\widetilde{\pi_{\widetilde E}}"] & \widetilde{E} \arrow[r,  dashed, "{\widetilde \lambda}^L"]
& \triplewidetilde{V} \arrow[r, "\widetilde{\pi_{\widetilde V}}"] & \widetilde{V},
\end{tikzcd}
\end{equation}
and bottom
\begin{equation}\label{bottom-second}
\begin{tikzcd}[column sep=large]
 \widetilde{E}  \arrow[r, "\pi_{E}"]
& E  \arrow[r, dashed, "\lambda"]&  \widetilde{V} \arrow[r, "{\pi_{V}}"]  & V
\end{tikzcd}
\end{equation}
split squares. Next, decompose the intermediate top split square according to
\begin{equation}
\begin{tikzcd}[column sep=large]
\triplewidetilde{E}  \arrow[r, "\pi_{\doublewidetilde{E}}"] & \doublewidetilde{E}  \arrow[r, "\pi_{\widetilde E}"] \arrow[rr,  out=-45, in=225, dashed, "\doublewidetilde \lambda"]
& \widetilde E \arrow[r, "{\widetilde\lambda}^{L}", dashed] \arrow[rr, out=45, in=135, dashed, "\widetilde\lambda"]& \triplewidetilde{V} \arrow[r, "\pi_{\doublewidetilde{V}}"] & \doublewidetilde{V} \arrow[r, "\pi_{\widetilde V}"]  & \widetilde V,
\end{tikzcd}
\end{equation}
into the following  top and middle split squares,  linearly reduced to
\begin{equation}\label{top-second}
\begin{tikzcd}[column sep=large]
\triplewidetilde{E}  \arrow[r, "\pi_{\doublewidetilde E}"] & \doublewidetilde{E} \arrow[r,  dashed, "\doublewidetilde \lambda"]
& \triplewidetilde{V} \arrow[r, "\pi_{\doublewidetilde V}"] & \doublewidetilde{V},
\end{tikzcd}
\end{equation}
\begin{equation}\label{middle-second}
\begin{tikzcd}[column sep=large]
 \doublewidetilde{E}  \arrow[r, "\pi_{\widetilde E}"]
& \widetilde E  \arrow[r, dashed, "\widetilde\lambda"]&  \doublewidetilde{V} \arrow[r, "\pi_{\widetilde V}"]  & \widetilde V.
\end{tikzcd}
\end{equation}
In effect, we obtain the top, the middle and the bottom split squares with linear reductions \eqref{top-second}, \eqref{middle-second}, and \eqref{bottom-second},  with diagonal fillers
\begin{align}
\doublewidetilde \lambda & = {\widetilde\lambda}^{L}\circ \pi_{\widetilde E}=\lambda^{LL}\circ  \pi_E \circ    \pi_{\widetilde{E}},\label{ttlambda''}\\
\widetilde \lambda & =\pi_{\doublewidetilde{V}}\circ {\widetilde\lambda}^L=\pi_{\doublewidetilde{V}}\circ \lambda^{LL}\circ  \pi_E,\label{tlambda''}\\
\lambda & =  \widetilde{\pi_{\widetilde{V}}}\circ \lambda^{LL}=\pi_{\widetilde{V}}\circ \pi_{\doublewidetilde{V}}\circ \lambda^{LL}\label{lambda''}
\end{align}
respectively. Every threefold factorization of the vertical maps
can be grouped in either order because the class of vertical maps is
closed under composition. Formulas
\eqref{ttlambda'}--\eqref{lambda'} and
\eqref{ttlambda''}--\eqref{lambda''} give the same three fillers,
and hence the same horizontal maps, in both orders. This proves
coassociativity and therefore \eqref{assoc}.

For the unit laws, let $I_{R_0}$ be the class of vertical
identity squares $1_s$ in $R_0$. The filler of $1_s$ is $s$ itself.
\begin{equation}\label{Id}
\begin{tikzcd}[column sep=large, row sep=large]
E \arrow[r, "s"] \arrow[d, "{\id_E}"']
& V \arrow[d, "{\id_V}"] \\
E \arrow[r, "s"'] \arrow[ur, "s", dashed] & V.
\end{tikzcd}
\end{equation}
For a square $r$ with bottom $s$ and top $\widetilde s$,
factoring off identity maps at either end of its vertical
boundaries gives the two decompositions with $r$ and an identity
square. Indeed, for an upper identity, \eqref{twosplit} gives
the lower filler $\lambda^L$ and the upper filler
$\lambda^L\pi_E=\widetilde s$. For a lower identity it gives the
lower filler $s$ and the upper filler $\lambda^L$.
Conversely, in either stack the outer vertical boundaries are
those of $r$, and the outer filler must be the filler of $r$
by surjectivity of its edge map. Thus for every parallel square
$r'$ we have
\begin{equation}\label{identR}
 \frac{1_{\widetilde s}}{r}\tripod r'
 \quad\Longleftrightarrow\quad r'=r\quad\Longleftrightarrow\quad
 \frac{r}{1_s}\tripod r'.
\end{equation}
\end{proof}

We now take proper surjections as vertical maps in the double
category of sets described above.
The left class consists of the Cartesian target squares. On the
right we use all split source squares as $R_0$, with all
decompositions \eqref{dec} through proper surjections. We take
arbitrary retracts of commutative squares. For the ambient
convolution hypercategory we require the vertex map on the
right to preserve sinks. A move $Q\to\widetilde Q$ is given
by the cover $\pi:\widetilde Q\to Q$ itself, with its unique
source-lift. By Theorem~\ref{main}, the proper Bates--Pask
out-splits among these moves are characterized by bijectivity
on sinks and on infinite emitters.

\begin{proposition}\label{sinksystem}
The Cartesian target squares and the split source squares whose
vertex maps preserve sinks form a recomposition system. The
morphisms in its convolution hypercategory of quivers are the
proper target-Cartesian, source-split covers preserving sinks.
In every recomposition in this hypercategory the outer move is
a proper Bates--Pask out-split if and only if both factors are.
\end{proposition}

\begin{proof}
A vertex above a sink is a sink by commutativity. Number the
rows of a stack $0,1,2$ from bottom to top, and let
$a_V:V_2\to V_1$ and $b_V:V_1\to V_0$ be the vertex maps.
Suppose that $b_Va_V$ takes sinks to sinks. If $x$ is a sink
in row $2$, then $a_Vx$ lies over the sink $b_Va_Vx$, so
$a_Vx$ is a sink. If $y$ is a sink in row $1$, choose $x$
with $a_Vx=y$. Then $x$ is a sink and $b_Vy=b_Va_Vx$ is a
sink. The converse follows by composition. Thus a source square
in $R_0$ belongs to the right class if and only if both factors
in any given decomposition belong to it. The decomposition of
Lemma~\ref{splitcat} therefore restricts to this class.

We use the facts about squares proved in
Section~\ref{formal-weak-section}. By
Lemma~\ref{cartcat} Cartesian squares paste, and by
Lemma~\ref{cart2-3} they satisfy $2$-out-of-$3$ among the
vertically surjective squares. A vertically invertible square
identifies corresponding horizontal fibers. It preserves sinks,
is Cartesian by Lemma~\ref{invcart} and is uniquely split by
Lemma~\ref{invsplit}.

Cartesian and split squares are stable under retracts by
Lemmas~\ref{cartretract} and~\ref{splitretract}. Properness and
surjectivity of the vertical maps pass to retracts, as shown
in Subsection~\ref{cart-retract-section}. For a retract
$D\xrightarrow{i}D'\xrightarrow{p}D$ of source squares,
Lemma~\ref{preim} says that both $i_{\widetilde V}$ and $i_V$
preserve and reflect sinks. If $\pi'_V$ preserves sinks and $u$
is a sink upstairs in $D$, then
$i_V\pi_V(u)=\pi'_V i_{\widetilde V}(u)$ is a sink.
Hence $\pi_V(u)$ is a sink.

Since the edge maps are surjective, commutative maps of
split squares respect their unique fillers by
Lemma~\ref{splitretract}. Thus these are the retracts of the
structured right cells required by Definition~\ref{recompsys}.
Proposition~\ref{spanprop} gives the stated convolution
hypercategory. In a recomposition all three covers are proper,
target-Cartesian and source-split. By Lemmas~\ref{sink23}
and~\ref{2-3infemit}, each of the two bijectivity conditions
of Theorem~\ref{main} holds for the outer cover if and only if
it holds for both factors. This proves the last assertion.
\end{proof}

This enlargement is strict. For quivers without edges, every
proper surjection of vertex sets gives a move, whereas a
Bates--Pask out-split must be bijective on vertices. Also, at an
infinite emitter one may use finitely many nonempty blocks with
several infinite blocks. The corresponding cover is proper and
preserves sinks.

We use the convolution hypercategory of
Proposition~\ref{sinksystem} as the \emph{ambient convolution
hypercategory of quivers}. We first identify the convolution
sub-hypercategory of proper Bates--Pask out-splits and its
image in the associated category. In Section~\ref{formal-weak-section}
we prove the lemmas on squares used in these arguments, stating
explicitly which hypotheses on the vertical maps are needed.

\par\ifdim\dimexpr\pagegoal-\pagetotal\relax<11\baselineskip\newpage\fi
\subsection{The sub-hypercategory of proper Bates--Pask out-splits}\label{proper-sub-section}
By Theorem~\ref{main}, a Bates--Pask out-split move from $Q$ to
$\widetilde Q$ is represented by a target-Cartesian, source-split
cover $\pi:\widetilde Q\to Q$ bijective on sinks, with its unique
source-lift. For a proper Bates--Pask out-split the cover is also
proper and bijective on infinite emitters. We use the covers
themselves as morphisms. Isomorphism classes over $Q$ enter only
in the classification up to relabeling in Theorem~\ref{main}.

\begin{theorem}\label{hypercat}
The proper Bates--Pask out-splits form a convolution
sub-hypercategory of the ambient convolution hypercategory of
Proposition~\ref{sinksystem}. It has all quivers as objects,
the same identities and the restriction of \eqref{reldef} as
its relation of recomposition. Every ambient composite of two
of its moves belongs to it.

With arbitrary surjective vertical maps the Bates--Pask
out-splits likewise form a convolution hypercategory of quivers.
In both cases the moves contain all quiver isomorphisms and
are stable under retracts of diagrams. They satisfy
$2$-out-of-$3$ with respect to recomposition among source-split
covers with the specified vertical maps, using ordinary vertical
pasting on the target side and \eqref{dec} on the source side.

In either case two successive out-split moves represent a single
move in the associated category precisely when the upper diagonal
filler is constant on the fibers of the lower edge map.
\end{theorem}
\begin{proof}
Take surjections as vertical maps, requiring them to be proper
in the case of proper Bates--Pask out-splits. Use all commutative
target squares and all split source squares with their diagonal
fillers as the ambient classes, with ordinary retracts of diagrams.
The left class $L$ consists of the Cartesian target squares.
The right class $R$ consists of those split source squares in $R_0$
that are bijective on sinks and, in the proper case, also on
infinite emitters. In the latter case all factorizations used in
decomposition are through proper surjections. By
Lemmas~\ref{sink23} and~\ref{2-3infemit}, these conditions hold
for a square if and only if they hold for both factors in any
given decomposition. Thus the decomposition of
Lemma~\ref{splitcat} restricts to $R$ with its coassociativity and
counit intact. Cartesian squares paste.

In a recomposition of source-split covers, Lemma~\ref{split2-3}
identifies the fillers of the two source squares with those
induced by the outer square. Suppose two of the three covers
represent Bates--Pask out-splits, proper in the proper case.
The third has a Cartesian target square by Lemma~\ref{cart2-3}
and has
the required bijectivities by Lemma~\ref{sink23} and, in the
proper case, Lemma~\ref{2-3infemit}. This is the asserted
$2$-out-of-$3$ property.

A vertically invertible square has bijective vertical maps and
therefore identifies corresponding horizontal fibers. It is
Cartesian by Lemma~\ref{invcart} and uniquely split by
Lemma~\ref{invsplit}. Thus $L$ and $R$ contain the required
invertible cells. In particular, a quiver isomorphism
$Q\to\widetilde Q$ gives a move in that direction represented
by its inverse cover. The opposite move is represented by the
original isomorphism. The two stacks have identity outer squares,
so they recompose to identities by Lemma~\ref{split2-3}.

Finally, apply
Lemmas~\ref{cartretract}, \ref{splitretract}, \ref{sinkretract}
and, in the proper case, \ref{infretract} to the two squares
of the retract. The vertical maps remain surjective and retain
finite fibers in the proper case. The induced filler is unique by
surjectivity. This verifies the axioms of a recomposition system.
Proposition~\ref{spanprop} and Theorem~\ref{main} identify the
resulting morphisms with the asserted moves.

In the proper case a vertex map bijective on sinks preserves
sinks. Thus we have restricted the right class of
Proposition~\ref{sinksystem}, keeping the same left class, the
same $R_0$ and the same decomposition. The identity squares
are unchanged. Formula~\eqref{reldef} gives exactly the
restriction of the ambient relation, and
Proposition~\ref{sinksystem} gives closure under every ambient
recomposition of two proper Bates--Pask out-splits.

For two successive moves the target squares compose by vertical
pasting. By Lemma~\ref{splitcat}, the source squares have a
composite precisely when $\widetilde\lambda$ is constant on the
fibers of $\pi_E$. In that case the outer filler is uniquely given
by $\lambda^L(e)=\widetilde\lambda(\widetilde e)$ for any
$\widetilde e$ over $e$. The closure properties of $L$ and $R$
ensure that this recomposition again gives a Bates--Pask out-split
move. Pasting fixes both vertical maps, so uniqueness of the
outer filler gives at most one composite. By the observation
after Definition~\ref{univ}, the path thus represents a single
move exactly when the stated constancy condition holds.
\end{proof}

More generally, consider a nonempty path of ambient moves, or
of out-split moves in either case of Theorem~\ref{hypercat}.
Number the quivers along the path $Q_0,\ldots,Q_r$, writing
$Q_j=(V_j,E_j,s_j,t_j)$. Let $\sigma_V:V_r\to V_0$ and
$\sigma_E:E_r\to E_0$ be the composites of the vertical maps. The path represents a single move
in the corresponding associated category if and only if
$s_r$ is constant on every fiber of $\sigma_E$. Indeed,
$\sigma_E$ is surjective, so constancy is equivalent to the
existence of a unique $\Lambda:E_0\to V_r$ with
$\Lambda\sigma_E=s_r$.
Commutativity then gives
$\sigma_V\Lambda\sigma_E=s_0\sigma_E$, hence
$\sigma_V\Lambda=s_0$. Thus the outer source square is split.
By Lemma~\ref{split2-3}, cutting this square at any intermediate
row gives two split squares with the induced fillers. Repeating
the cuts recovers the original fillers by uniqueness. The target
squares paste, and closure by Proposition~\ref{sinksystem}
or Theorem~\ref{hypercat} gives a recomposition. Conversely, every recomposition
supplies such a $\Lambda$. The observation following
Definition~\ref{univ} applies since every pair has at most one
composite in these hypercategories.

For instance, take the quiver with one vertex and two loops
$e,f$. Split the vertex into two copies using the singleton blocks $\{e\},\{f\}$. In the next
out-split put the two copies of $e$ in distinct singleton
blocks at their common source and leave the other vertex
unsplit. Both moves are proper Bates--Pask out-splits. The
upper filler takes different values on the two copies of $e$,
so this path represents no single move.

\par\ifdim\dimexpr\pagegoal-\pagetotal\relax<12\baselineskip\newpage\fi
\subsection{The image in the convolution category of quivers}\label{image-section}
Let $\mathcal C$ be the associated category of the ambient
hypercategory of Proposition~\ref{sinksystem}. The inclusion of
the sub-hypercategory of proper Bates--Pask out-splits induces
a functor between the associated categories. It fixes objects
and sends each path class to the class of the same path in
$\mathcal C$, since all relations are preserved by
Theorem~\ref{hypercat}. Write $W$ for the morphisms in its
image. With $W_0$ as in Definition~\ref{convcategory},
\[
 W=\{\,w_r\cdots w_1\mid r\geq 0,\quad
      w_1,\ldots,w_r\in W_0\ \text{successively composable}\,\},
\]
where the empty composite at each quiver is its identity.

\par\ifdim\dimexpr\pagegoal-\pagetotal\relax<11\baselineskip\newpage\fi
\begin{theorem}\label{imageofproper}
The induced functor between the associated categories is
faithful. Its image is a subcategory of $\mathcal C$ on all
objects. A morphism belongs to $W$ precisely when every
representative is a path of proper Bates--Pask out-splits.
For composable morphisms $f,g$ of $\mathcal C$,
\[
 gf\in W\quad\Longleftrightarrow\quad f\in W\ \text{and}\ g\in W .
\]
In particular, $W$ contains every isomorphism of $\mathcal C$,
satisfies $2$-out-of-$3$ and is stable under retracts in the
arrow category of $\mathcal C$. It is the smallest formal
weak-equivalence class containing $W_0$.
\end{theorem}

\begin{proof}
By Definition~\ref{univ}, equality in $\mathcal C$ is generated
by the following changes in either direction, where $a,b$ are
any paths with matching endpoints, possibly empty.
\[
 \begin{aligned}
 b\circ[m_2]\circ[m_1]\circ a
   &\longleftrightarrow b\circ[m]\circ a
      &&\text{if }\tfrac{m_2}{m_1}\tripod m,\\
 b\circ[1_Q]\circ a
   &\longleftrightarrow b\circ a .
 \end{aligned}
\]
Finite sequences of such changes give an equivalence relation
by taking empty sequences, reversing sequences and joining them.
It is compatible with concatenation on either side and contains
the defining relations. Conversely, every congruence containing
those relations allows all the displayed changes.

Suppose that every move of a path is a proper Bates--Pask
out-split. This includes the empty path. A recomposition
preserves this property by Proposition~\ref{sinksystem}.
For the reverse change, suppose $m$ is a proper Bates--Pask
out-split. Both ambient factors are already proper
target-Cartesian, source-split covers. By
Lemmas~\ref{sink23} and~\ref{2-3infemit}, bijectivity of the
outer vertex map on sinks and on infinite emitters implies both
bijectivities for each factor. Hence $m_1,m_2$ are proper
Bates--Pask out-splits by Theorem~\ref{main}. This applies to
every allowed expansion of $[m]$. Insertion and deletion of $1_Q$
also preserve the property, since the identity belongs to the
sub-hypercategory by Theorem~\ref{hypercat}. Induction on the
number of changes proves that every representative of the same
morphism has the property. Since membership in $W$ means having
one such representative, this proves the asserted criterion.

If two paths of proper Bates--Pask out-splits agree in
$\mathcal C$, every intermediate path joining them therefore
lies in the sub-hypercategory. Its identities are the same and
its recomposition is the restriction of the ambient relation by
Theorem~\ref{hypercat}. Thus each change is allowed there, so
the paths agree in its associated category. This proves faithfulness.

The empty paths give all identities, and concatenation gives
closure of $W$ under composition. Conversely, choose paths $p,q$
representing $f,g$, respectively. If $gf\in W$, every move of
$q\circ p$ is a proper Bates--Pask out-split. This holds for
each of $p$ and $q$, so $f,g\in W$. The resulting equivalence
implies $2$-out-of-$3$. Applied to $f^{-1}f=1_X$ for an
isomorphism $f:X\to Y$, it gives $f,f^{-1}\in W$.

Finally let $f:X\to Y$ be a retract of $g:X'\to Y'$ in the
arrow category, with $g\in W$. Thus there are commutative
squares $i:f\to g$ and $p:g\to f$ with $p\circ i=1_f$. In components,
\[
 g i_X=i_Y f,\qquad f p_X=p_Yg,\qquad
 p_X i_X=1_X,\qquad p_Y i_Y=1_Y .
\]
Applying the equivalence just proved to both identity
factorizations gives $i_X,p_X,i_Y,p_Y\in W$. Since
$p_Y i_Y f=f$, the first square gives $f=p_Y g i_X\in W$ by
closure under composition. This proves stability under retracts
for arbitrary arrows of $\mathcal C$.

Thus $W$ is a formal weak-equivalence class. Every such class
containing $W_0$ contains identities and is closed under
composition by $2$-out-of-$3$, so it contains $W$.
\end{proof}

\par\ifdim\dimexpr\pagegoal-\pagetotal\relax<6\baselineskip\newpage\fi
\section{Leavitt path algebra as a functor}\label{lpa-section}
We take as moves of the ambient convolution hypercategory of
quivers the proper target-Cartesian, source-split covers
preserving sinks, with recomposition \eqref{reldef}. In
Section~\ref{ambient-section} we prove that these moves form
a convolution hypercategory (Proposition~\ref{sinksystem}).
Section~\ref{formal-weak-section} establishes the properties
of squares used here.
Let $\mathcal C$ and $W_0$ be as in Definition~\ref{convcategory}
for this ambient convolution hypercategory. Write $W$ for the
class of finite composites of arrows of $W_0$, including the
identity at each quiver.

Write $\AlgK$ for
the category of $\mathbb Z$-graded
$*$-$K$-algebras $A$ with $(A_n)^*=A_{-n}$ and degree-preserving
$K$-linear $*$-homomorphisms, with the unit convention of
Section~\ref{quivers-section}.
We use the fiber sums \eqref{isolp} also for morphisms of quivers
beyond Corollary~\ref{diagriso}, writing $\pi^*$ for the induced
homomorphism whenever it exists. In each maximality assertion
we prescribe $Q\mapsto L_K(Q)$ on all quivers and \eqref{isolp}
on every move, with ghost edges sent to the adjoints of the edge
sums. We compare domains by inclusion of moves and of triples
$\tfrac{m_2}{m_1}\tripod m$. Thus we must both construct a
recomposition system realizing the asserted domain and prove
that it admits every move and every recomposition of each
competing system. The classes of individual squares need only
be compared insofar as they give such moves and recompositions.
In Theorems~\ref{largest} and~\ref{fixedring} the moves being
compared are pairs $(\pi,\lambda)$ satisfying \eqref{triang}.
Every competing recomposition must use vertical pasting on the
left and satisfy \eqref{twosplit} on the right. For covers,
$\pi_E$ is surjective, so the filler is unique and we identify
the pair with $\pi$.

For the related construction over a field on an ordinary category
of graph homomorphisms, see
\cite[Definition~2.6 and Theorem~4.5]{htcontra}. Here the
direction of a move is opposite to that of its cover, and its
recomposition must respect the source-lifts.

We shall use the fact that vertices are nonzero when $K\ne 0$.
We shall also use the following representation in
Proposition~\ref{isoexact}. A \emph{boundary path} is an infinite sequence of
successive edges, or a finite such path ending at a sink or an
infinite emitter, including the path of length zero at any such
vertex. Successive edges satisfy $t(e_i)=s(e_{i+1})$. A path
starts at the source of its first edge, or at its only vertex
in length zero. Every vertex starts a boundary path, since at
each regular vertex we can choose an outgoing edge and continue.

On the free $K$-module on these paths let a vertex project onto
the paths starting there. An edge $e$ prefixes $e$ to a path
starting at $t(e)$ and kills all other paths. Its ghost removes
that prefix when present and acts by zero otherwise. The matrices
of these operators have at most one nonzero entry in each row
and column. Matrices with finitely many nonzero entries in
each row and each column form a $*$-$K$-algebra under matrix
multiplication and conjugate transpose. Prefixing and removing
a prefix are adjoint in this algebra. The starting vertices give
\textup{(CK0)}, cancellation of the first edge gives
\textup{(CK1)}, and at a regular vertex the boundary paths are
partitioned by their first edge, giving \textup{(CK2)}.
Thus Definition~\ref{ckrelations} gives a representation of
$L_K(Q)$. In particular, $kv=0$ implies $k=0$ for every vertex
$v$ and $k\in K$, by evaluating on a path starting at $v$.
\par\ifdim\dimexpr\pagegoal-\pagetotal\relax<19\baselineskip\newpage\fi
\begin{theorem}\label{mainappl}
The Leavitt path algebra construction is a functor from the
ambient convolution hypercategory of quivers of
Proposition~\ref{sinksystem} to $\AlgK$, inverting proper
Bates--Pask out-splits. It sends $Q$ to $L_K(Q)$ and the move
$Q\to\widetilde Q$ represented by $\pi:\widetilde Q\to Q$ to
the graded $*$-$K$-homomorphism $\pi^*$ given by \eqref{isolp}.

For $K\ne 0$ this is the largest convolution hypercategory of
quivers containing the proper Bates--Pask out-splits on which
the functor acts by \eqref{isolp}, subject to the following
conventions. The vertical maps are proper surjections, the
ambient target squares are all commutative squares, and $R_0$
consists of all split source squares with all decompositions
\eqref{dec}. Both the left and the right class may vary, subject
to Definition~\ref{recompsys} with arbitrary retracts of the
target and source squares separately. Every pair of cells in
the two classes with the same vertical maps gives a move.
\end{theorem}
\begin{proof}
\emph{The defining relations.}
Let $\pi:\widetilde Q\to Q$ be a proper target-Cartesian
morphism of quivers. For the algebra calculation we require only
that every vertex over a regular vertex be regular, that is,
\begin{equation*}
 \tag{Reg}\label{regcondition}
 0<|s^{-1}(v)|<\infty,\quad \pi_V(u)=v
 \quad\Longrightarrow\quad
 0<|\widetilde s^{-1}(u)|<\infty.
\end{equation*}
For the covers in Proposition~\ref{sinksystem} this follows
because $\widetilde s^{-1}(u)\subseteq\pi_E^{-1}(s^{-1}(v))$
is finite over a regular $v$, and a sink cannot map to $v$.
We allow empty fibers in the calculation below.
In $L_K(\widetilde Q)$ put, as in the proof of Theorem~\ref{bp},
\[
 P_v=\sum_{u\in\pi_V^{-1}(v)}u,\qquad
 T_e=\sum_{a\in\pi_E^{-1}(e)}a
 \qquad(v\in V,\ e\in E).
\]
Properness makes both sums finite. We verify the relations of
Definition~\ref{ckrelations} for $v\mapsto P_v$, $e\mapsto T_e$
and $e^*\mapsto T_e^*$. Orthogonality of vertices and disjointness
of distinct vertex fibers give
\[
 P_v^*=P_v,\qquad P_vP_w=\delta_{v,w}P_v\qquad(v,w\in V).
\]

For $a\in\pi_E^{-1}(e)$, commutativity of \eqref{pi} gives
$\pi_V(\widetilde s(a))=s(e)$ and
$\pi_V(\widetilde t(a))=t(e)$. Thus in $P_{s(e)}a$ only the
summand $\widetilde s(a)a=a$ can contribute, and in $aP_{t(e)}$
only $a\widetilde t(a)=a$ can contribute. Summing and taking
adjoints gives \textup{(CK0)},
\[
 P_{s(e)}T_e=T_e=T_eP_{t(e)},\qquad
 P_{t(e)}T_e^*=T_e^*=T_e^*P_{s(e)}.
\]

By the Cartesian property \eqref{bij}, for each $e$ the map
\[
 \widetilde t:\pi_E^{-1}(e)\longrightarrow\pi_V^{-1}(t(e))
\]
is a bijection. Indeed, each vertex $u$ over $t(e)$ determines
exactly one edge over $e$ with target $u$. Applying
\textup{(CK1)} in $L_K(\widetilde Q)$, we get for $e,f\in E$
\[
 \begin{aligned}
 T_e^*T_f
 &=\sum_{a\in\pi_E^{-1}(e)}\sum_{b\in\pi_E^{-1}(f)}
                  a^*b\\
 &=\sum_{a\in\pi_E^{-1}(e)}\sum_{b\in\pi_E^{-1}(f)}
                  \delta_{a,b}\,\widetilde t(a)\\
 &=\delta_{e,f}\sum_{a\in\pi_E^{-1}(e)}\widetilde t(a)
   =\delta_{e,f}P_{t(e)} .
 \end{aligned}
\]
Here only equal edges can contribute, and then $e=f$.
The bijection counts every vertex over $t(e)$ exactly once.

For \textup{(CK2)}, let $v$ be regular. By \eqref{comm1},
\[
 \coprod_{s(e)=v}\pi_E^{-1}(e)
 =\pi_E^{-1}\bigl(s^{-1}(v)\bigr)
 =\coprod_{u\in\pi_V^{-1}(v)}\widetilde s^{-1}(u).
\]
This set is finite since $s^{-1}(v)$ is finite and $\pi_E$
is proper. By \eqref{regcondition} every $u$ over $v$ is
regular. Moreover,
distinct $a,b\in\pi_E^{-1}(e)$ have distinct targets by the
same Cartesian property. Thus
\[
 ab^*=a\,\widetilde t(a)\,\widetilde t(b)\,b^*=0
 \qquad(a\ne b,\ \pi_E(a)=\pi_E(b)).
\]
Consequently the mixed terms in $T_eT_e^*$ vanish, and
\[
 \begin{aligned}
 \sum_{s(e)=v}T_eT_e^*
 &=\sum_{s(e)=v}\sum_{a\in\pi_E^{-1}(e)}aa^*\\
 &=\sum_{u\in\pi_V^{-1}(v)}
       \sum_{\widetilde s(a)=u}aa^*
   =\sum_{u\in\pi_V^{-1}(v)}u=P_v ,
 \end{aligned}
\]
where the penultimate equality uses \textup{(CK2)} at each $u$.
No \textup{(CK2)} relation is imposed at a sink or an infinite emitter.

The universal property now gives a unique $*$-$K$-homomorphism
$\pi^*:L_K(Q)\to L_K(\widetilde Q)$ with the indicated values.
It is graded because $P_v,T_e,T_e^*$ lie in degrees $0,1,-1$,
respectively. For a proper Bates--Pask out-split this is the
isomorphism of Corollary~\ref{diagriso}, since the maps agree
on all generators.

\emph{Identities and recomposition.}
The identity cover has singleton fibers, so its map fixes every
generator. Now let two successive moves be represented by
$\pi:\widetilde Q\to Q$ and
$\rho:\doublewidetilde Q\to\widetilde Q$, where
$\doublewidetilde Q$ is the quiver in row $2$.
Suppose the moves admit a recomposition in \eqref{reldef}.
By Proposition~\ref{sinksystem} the result is again a proper
target-Cartesian, source-split cover preserving sinks.
For $X=V,E$, the lower map is
$\pi_X=b_X$ and the upper map is $\rho_X=\pi_{\widetilde X}=a_X$
in the notation of Subsection~\ref{stack-section}. Hence the cover
of the recomposition is $\sigma=\pi\circ\rho$ by
\eqref{tildepiV}--\eqref{tildepiE}, with
$\sigma_X=\pi_X\circ\rho_X=b_Xa_X=\widetilde{\pi_X}$.
For $x\in X$, every element of $\sigma_X^{-1}(x)$ belongs to
exactly one fiber of $\rho_X$ over an element of $\pi_X^{-1}(x)$.
Applying $\rho^*$ to the finite sums in \eqref{isolp} therefore gives
\begin{align}
 (\rho^*\circ\pi^*)(v)
 &=\sum_{\widetilde v\in\pi_V^{-1}(v)}
       \sum_{u\in\rho_V^{-1}(\widetilde v)}u
   =\sum_{u\in\sigma_V^{-1}(v)}u=\sigma^*(v),\label{doublesums}\\
 (\rho^*\circ\pi^*)(e)
 &=\sum_{\widetilde e\in\pi_E^{-1}(e)}
       \sum_{a\in\rho_E^{-1}(\widetilde e)}a
   =\sum_{a\in\sigma_E^{-1}(e)}a=\sigma^*(e).\label{doubleedges}
\end{align}
Taking adjoints in \eqref{doubleedges} gives equality on ghost
edges. Since the vertices, edges and ghost edges generate $L_K(Q)$,
\eqref{doublesums} and \eqref{doubleedges} imply
$\sigma^*=\rho^*\circ\pi^*$ on the whole algebra. This is the
functor law for every recomposition in the convolution hypercategory
of quivers.

\emph{Necessity for individual maps.}
Let $K\ne 0$. The sums in \eqref{isolp} are ordinary finite
sums in the algebra. Every vertex is nonzero, and every edge
$a$ is nonzero since $a^*a$ is its target vertex. Thus the
prescribed sums require both vertical maps to have finite
fibers. For any proper morphism of quivers for which
\eqref{isolp} defines a $*$-$K$-homomorphism, \textup{(CK2)} forces
\eqref{regcondition}. Indeed, if $v$ is regular and $\pi_V(u)=v$,
the fiber $\widetilde s^{-1}(u)$ is finite as above. If $u$ were
a sink, then $uT_e=0$ for every $e$, whereas $uP_v=u\ne0$.
Multiplication on the left by $u$ in the image of
\textup{(CK2)} rules this out. Also, for each $e$ and each $u$
over $t(e)$, let
\[
 m(e,u)=|\{a\in\pi_E^{-1}(e)\mid\widetilde t(a)=u\}|.
\]
Here we can use \textup{(CK1)} before imposing any Cartesian
condition. In the product $T_e^*T_e$ only equal lifts contribute.
Orthogonality of vertices then gives
\[
 u=uP_{t(e)}=uT_e^*T_e
   =\sum_{a\in\pi_E^{-1}(e)}u\,\widetilde t(a)=m(e,u)u .
\]
The boundary path representation therefore gives
$m(e,u)1_K=1_K$. In particular, $m(e,u)$ is positive. For
$K=\mathbb Z$ this already gives $m(e,u)=1$.

\emph{Maximality with arbitrary retracts of squares.}
Fix a competing recomposition system as in the statement.
By Definition~\ref{recompsys}, we may take a retract of a target
square in its left class and, independently, a retract of a
source square in its right class. If the resulting squares have the
same edge map and the same vertex map, they give a move of the
system.
In particular, we can identify isomorphic squares, since an
isomorphism and its inverse exhibit a retract. The source-lifts
are respected automatically by Lemma~\ref{splitretract}.

\emph{The target square.}
Let $\pi$ represent any move of the competing system. We have
just proved that there is at least one lift of each $e$ to
each prescribed target $u$ over $t(e)$. Suppose $a,b$ are two
distinct such lifts. They have a common source, since
\[
 \widetilde s(a)=\lambda(e)=\widetilde s(b).
\]
In each square retain the bottom edge $e$ and the top edges
$a,b$. In the target square retain just the vertices $t(e)$
and $u$ below and above, respectively. In the source square
retain $s(e)$ and $\lambda(e)$ instead. In each case the
inclusion has a retraction. Collapse each vertex set and the
bottom edge set to the retained singleton, fix $a,b$ and send
all other top edges to $a$. The horizontal maps commute with
these retractions because the retained endpoints coincide in
each row. The vertical maps commute with them because both
retained edges lie over $e$ and the retained upper vertex lies
over the retained lower vertex.

Identify the two bottom singletons and the two top singletons.
Both squares now have edge map $\{a,b\}\to\{e\}$ and the same
map between singleton vertex sets. Hence they give a move.
For this move the necessary equality from \textup{(CK1)} is
$2\,1_K=1_K$, impossible for $K\ne 0$. Thus $m(e,u)=1$ in the
original move for every prescribed pair $(e,u)$. The fiber
of \eqref{bij} over $(u,e)$ has cardinality $m(e,u)$, so
the target square is Cartesian.

\emph{The source square.}
Suppose that a sink $u$ lies over an emitter $v$. We first
obtain a retract in the right class in which $v$ is regular
and $u$ is still a sink. For every $z\in\lambda(E)$ choose
$e_z\in\lambda^{-1}(z)$ and put
\[
 B=\{e_z\mid z\in\lambda(E)\},\qquad
 \widetilde B=\pi_E^{-1}(B).
\]
Keep both vertex sets and restrict the source square to these
edge sets. Define $r:E\to B$ by $r(e)=e_{\lambda(e)}$.
Then $r|_B=\id_B$ and $(\lambda|_B)r=\lambda$, so $(s|_B)r=s$.
Define $\widetilde r:\widetilde E\to\widetilde B$ to fix
$\widetilde B$ and to send each omitted edge $a$ to a lift
of $r(\pi_E(a))$, possible by surjectivity of $\pi_E$.
With the vertex maps equal to the identities, we have
\[
 \begin{aligned}
 (\pi_E|_{\widetilde B})\widetilde r &=r\pi_E,\\
 (\widetilde s|_{\widetilde B})\widetilde r
   &=(\lambda|_B)r\pi_E=\lambda\pi_E=\widetilde s .
 \end{aligned}
\]
This gives the retraction with restricted filler $\lambda|_B$.
For any vertex $w$, the map $e\mapsto\lambda(e)$ gives a bijection
\[
 B\cap s^{-1}(w)\ \longrightarrow\
       \lambda(E)\cap\pi_V^{-1}(w).
\]
Thus $v$ emits a finite, nonzero number of retained edges,
and $u$ emits none.

We need a target square in the competing left class with
vertical maps $\pi_V$ and $\pi_E|_{\widetilde B}:\widetilde B\to B$.
Keeping all lifts over $B$ gives a Cartesian target square,
but membership in the left class requires proof. Choose $e_0\in B$
and form $B^+$ by adjoining to $B$ one edge $d_z$ for every
$z\in\widetilde V$, with source $\pi_V(z)$ and target $t(e_0)$.
Use the old endpoints on $B$ and write $t^+$ for this target
map. At $w$ take the blocks indexed by $z\in\pi_V^{-1}(w)$,
putting $d_z$ in block $z$ and each $e\in B$ in block
$\lambda(e)$. Each block has one or two edges, and each
index set is finite and nonempty since $\pi_V$ is a proper
surjection. This gives a proper
Bates--Pask out-split, so its target square belongs to the
competing left class.

Identify its upper vertices with $\widetilde V$ by
$(z,\pi_V(z))\mapsto z$. Its upper edges are the pairs
$(z,d)$ with $\pi_V(z)=t^+(d)$, with target $z$ and projection
$d$. Over $B$ these pairs identify with $\widetilde B$ by
\eqref{bij} for the original move. Let $h:B^+\to B$ fix $B$
and send each $d_z$ to $e_0$. Since $(t|_B)h=t^+$, the maps
\[
 d\longmapsto h(d),\qquad (z,d)\longmapsto(z,h(d))
\]
on the lower and upper edge sets, with identities on the vertex
sets, commute with both targets and the projections. They fix
the restricted square. This proves that it is a retract in the
left class.

Pairing it with the restricted source square gives a move of
the competing system. Its sink $u$ lies over the now regular
vertex $v$, contrary to \eqref{regcondition}. Thus a sink can lie
only over a sink.

\emph{Inclusion of the recompositions.}
Every competing move is therefore a move of
Proposition~\ref{sinksystem}. For any recomposition in the
competing system, the left cell is the same vertical pasting
and the right cell has the same decomposition \eqref{dec}.
All three source squares preserve sinks, so this decomposition
belongs to the restriction used in Proposition~\ref{sinksystem}.
Hence \eqref{reldef} gives the same recomposition there. Since
that system contains the proper Bates--Pask out-splits by
Theorem~\ref{hypercat} and admits the functor proved above,
it gives the largest domain under the stated conventions.
\end{proof}
\par\ifdim\dimexpr\pagegoal-\pagetotal\relax<10\baselineskip\newpage\fi
\begin{samepage}
\begin{corollary}\label{mainappl-cor}
Let $\mathcal C$, $W_0$ and $W$ be as in
Subsection~\ref{image-section}. The functor of
Theorem~\ref{mainappl} induces a functor $L_K:\mathcal C\to\AlgK$
which inverts $W$ and has a unique factorization
\[
 \mathcal C\xrightarrow{\ \ell\ }\mathcal C[W_0^{-1}]
 \xrightarrow{\ \widetilde L_K\ }\AlgK,
 \qquad \widetilde L_K\ell=L_K .
\]
\end{corollary}
\end{samepage}
\begin{proof}
\emph{The functor on paths.}
Consider a nonempty path of moves in the ambient convolution
hypercategory of quivers of Proposition~\ref{sinksystem},
\[
 p=[m_r]\circ\cdots\circ[m_1],\qquad
 m_i:Q_{i-1}\to Q_i\quad(1\le i\le r).
\]
Let the cover $\pi_i:Q_i\to Q_{i-1}$ represent $m_i$.
By Theorem~\ref{mainappl} the fiber sums \eqref{isolp}
give a graded $*$-$K$-homomorphism
$\pi_i^*:L_K(Q_{i-1})\to L_K(Q_i)$. Put
\[
 F(Q)=L_K(Q),\qquad
 F(p)=\pi_r^*\circ\cdots\circ\pi_1^*:L_K(Q_0)\to L_K(Q_r)
\]
and $F(\varepsilon_Q)=\id_{L_K(Q)}$ for the empty path at $Q$.
This composite is defined even when the moves admit no
recomposition to a single move.

More explicitly, write $Q_i=(V_i,E_i,s_i,t_i)$. For $X=V,E$ let
$(\pi_i)_X:X_i\to X_{i-1}$ be the corresponding component of
$\pi_i$. For a vertex or an edge $x\in X_0$ we have
\[
 F(p)(x)=
 \sum_{\substack{y\in X_r\\
       ((\pi_1)_X\circ\cdots\circ(\pi_r)_X)(y)=x}} y .
\]
For $r=1$ this is \eqref{isolp}. Appending the last move to
a path of length $r-1$ replaces each summand $z\in X_{r-1}$
by the sum over $(\pi_r)_X^{-1}(z)$. These fibers are finite
and disjoint for distinct $z$, and each $y$ in the displayed
sum occurs for the unique $z=(\pi_r)_X(y)$. This proves the
formula by induction. For $e\in E_0$ we have
$F(p)(e^*)=F(p)(e)^*$, since each factor preserves the
involution. Only the component maps of the covers are composed
in the condition under the sum. No outer source-lift is required.

If $q$ is a path starting at $Q_r$, concatenation gives
\[
 F(q\circ p)=F(q)\circ F(p)
\]
by associativity of composition in $\AlgK$. This also holds
when either path is empty. Thus $F$ is a functor on the free
category of Definition~\ref{univ}.

\emph{Passage to the ambient convolution category of quivers.}
The objects of $\mathcal C$ are quivers. By
\mbox{Definitions}~\ref{univ} and~\ref{convcategory}, its morphisms
are classes of paths modulo the congruence generated by
recompositions and the identity relations. We check that
$F$ respects both.

Consider any ambient recomposition $\tfrac{m_2}{m_1}\tripod m$,
with $m_1:Q_0\to Q_1$ and $m_2:Q_1\to Q_2$ represented by
$\pi_1$ and $\pi_2$. By \eqref{reldef} and
\eqref{tildepiV}--\eqref{tildepiE} the cover of $m$ is
$\sigma=\pi_1\circ\pi_2$. The preceding sum for $r=2$ is
therefore exactly the sum over $\sigma_X^{-1}(x)$, as in
\eqref{doublesums} and \eqref{doubleedges}. This proves equality
on vertices and edges, and taking adjoints proves it on ghost
edges. These three families generate $L_K(Q_0)$, so
\[
 F([m_2]\circ[m_1])=\pi_2^*\circ\pi_1^*=\sigma^*=F([m]).
\]
The identity cover has singleton fibers. Hence \eqref{isolp} gives
\[
 F([1_Q])=\id_{L_K(Q)}=F(\varepsilon_Q).
\]

For parallel paths $p,p'$ with $F(p)=F(p')$ and any paths
$a,b$ for which the concatenations are defined, we have
\[
 \begin{aligned}
 F(b\circ p\circ a)
   &=F(b)\circ F(p)\circ F(a)\\
   &=F(b)\circ F(p')\circ F(a)=F(b\circ p'\circ a).
 \end{aligned}
\]
Thus equality of the images under $F$ is an equivalence
relation on parallel paths compatible with concatenation on
both sides. This congruence contains both types of generating
relations of Definition~\ref{univ}. By minimality of the
defining congruence we have $F(p)=F(p')$ whenever $p\equiv p'$.
In particular, expansions as well as recompositions preserve
the homomorphism, even inside a longer path.

We may therefore set $L_K(\overline p)=F(p)$ independently of
the representative. Since $\overline q\circ\overline p$ is
represented by $q\circ p$, for any two composable classes we have
\[
 \begin{aligned}
 L_K(\overline q\circ\overline p)
   &=L_K(\overline{q\circ p})=F(q\circ p)\\
   &=F(q)\circ F(p)=L_K(\overline q)\circ L_K(\overline p),\\
 L_K(1_Q)&=L_K(\overline{\varepsilon_Q})=\id_{L_K(Q)} .
 \end{aligned}
\]
This proves that the Leavitt path algebra construction defines
a functor $L_K:\mathcal C\to\AlgK$. For each move $m$ represented by
$\pi$ we have $L_K(\iota(m))=F([m])=\pi^*$. Together with
$Q\mapsto L_K(Q)$ these values force the functor uniquely,
since $\overline p=\iota(m_r)\circ\cdots\circ\iota(m_1)$
for every nonempty path and the empty paths give the identities.

\emph{Localization.}
By Corollary~\ref{diagriso}, $L_K$ sends every arrow of
$W_0$ to an isomorphism. If $\overline p\in W$, then by
Theorem~\ref{imageofproper} each $m_i$ in any representative
$p$ is a proper Bates--Pask out-split. Hence
\[
 L_K(\overline p)^{-1}
   =(\pi_1^*)^{-1}\circ\cdots\circ(\pi_r^*)^{-1},
\]
with the identity for the empty path. Thus $L_K$ inverts $W$.

In the presentation of $\mathcal C[W_0^{-1}]$ in
Definition~\ref{univ}, keep the value $L_K(Q)$ on objects and set
\[
 \widetilde L_K(\ell(f))=L_K(f),\qquad
 \widetilde L_K(w^{-1})=L_K(w)^{-1}\quad(w\in W_0).
\]
In particular, for a proper Bates--Pask out-split $m$ represented
by $\pi$, we have
$\widetilde L_K(\ell(\iota(m))^{-1})=(\pi^*)^{-1}$.
Evaluate a word by composition. The relations of $\mathcal C$
hold by the functor laws just proved, and both inverse laws
hold since $L_K(w)$ is an isomorphism. The value is therefore
independent of the word. Conversely, $\widetilde L_K\ell=L_K$
forces the first assignment and the inverse laws force the
second. This proves existence and uniqueness of the factorization.
\end{proof}
\subsection{The largest domain for the fiber sums with a chosen source-lift}
The proof of Theorem~\ref{mainappl} separates two questions.
For a single proper target-Cartesian map the exact condition
for $K\ne 0$ is \eqref{regcondition}. Equivalently, no sink
lies over a regular vertex, since properness of the edge map
ensures finiteness of the outgoing fibers there. A sink may
therefore lie over an infinite emitter. Closure of the two
classes under arbitrary retracts of squares forced sinks to
map to sinks. We now specify the decompositions and
retracts for which the full range of \eqref{regcondition} can be
used. The formula for recomposition is unchanged. The resulting
larger domains will be considered separately from the ambient
hypercategory of Proposition~\ref{sinksystem}.

\par\ifdim\dimexpr\pagegoal-\pagetotal\relax<25\baselineskip\newpage\fi
\begin{theorem}\label{largest}
Take all quivers as objects. For a morphism $Q\to\widetilde Q$
take a proper target-Cartesian morphism of quivers
$\pi:\widetilde Q\to Q$ satisfying \eqref{regcondition}, together
with a source-lift $\lambda:E\to\widetilde V$ satisfying
\eqref{triang}. Neither vertical map is required to be surjective.
Use vertical pasting on the left and \eqref{twosplit} on the
right, admitting every outer filler inducing the two given
fillers. Explicitly, in the notation of \eqref{dec}, the possible
source-lifts of the composite are exactly the maps
\[
 \lambda^L:E\longrightarrow\doublewidetilde V,\qquad
 \pi_{\widetilde V}\lambda^L=\lambda,\quad
 \lambda^L\pi_E=\widetilde\lambda .
\]

These data form a convolution hypercategory of quivers. The
assignment $Q\mapsto L_K(Q)$, $(\pi,\lambda)\mapsto\pi^*$,
with $\pi^*$ given by \eqref{isolp}, defines a functor to
$\AlgK$ inverting the proper Bates--Pask out-splits.
With the indicated source-lifts and rule of recomposition,
this is the largest domain with Cartesian target squares on
which the finite fiber sums define a functor for a fixed
$K\ne 0$. It is also the largest domain on which they define a
functor for every $K$, even if the Cartesian condition is not
imposed in advance.

Both maximality assertions hold upon restricting to covers
and requiring surjective vertical maps of the competing moves.
The source-lift is then unique.
\end{theorem}
\begin{proof}
\emph{The right class.}
Start with all split source squares with proper vertical maps
and a chosen filler. Use the decomposition
\eqref{tildepiV}--\eqref{twosplit} through proper vertical maps.
For a fixed outer filler and fixed factorizations the middle
horizontal map and the two fillers are determined by
\eqref{twosplit}. The triangle identities there use only
commutativity and the two outer triangle identities.
To check coassociativity, fix three successive squares and
a proposed outer filler $\lambda^{LL}:E_0\to V_3$ for the
composite vertical maps. Use the row notation in the proof
of Lemma~\ref{splitcat}. By \eqref{twosplit}, either iterated
decomposition requires the fillers of the lower, middle and
upper squares, in that order, to be
\[
 \pi_{V_1}\pi_{V_2}\lambda^{LL},\qquad
 \pi_{V_2}\lambda^{LL}\pi_{E_0},\qquad
 \lambda^{LL}\pi_{E_0}\pi_{E_1}.
\]
Conversely, if these are the given fillers, take
$\lambda^L=\pi_{V_2}\lambda^{LL}$ between rows $0,2$ for the
first bracketing and
$\widetilde\lambda^L=\lambda^{LL}\pi_{E_0}$ between rows $1,3$
for the second. Substitution in \eqref{twosplit} recovers the
three given fillers in each case. The horizontal maps are then
the given ones by \eqref{triang}. Explicitly, the intermediate
fillers satisfy
\[
 \lambda^L\pi_{E_0}\pi_{E_1}
 =\widetilde\lambda\pi_{E_1}=s_2,\qquad
 \pi_{V_0}\pi_{V_1}\lambda^L=s_0,
\]
and
\[
 \widetilde\lambda^L\pi_{E_1}\pi_{E_2}=s_3,\qquad
 \pi_{V_1}\pi_{V_2}\widetilde\lambda^L
 =\pi_{V_1}\pi_{V_2}\lambda^{LL}\pi_{E_0}=s_1 .
\]
The intermediate vertical
maps are proper since composites of proper maps are proper.
Thus the two bracketings give exactly the same outer fillers,
without any cancellation of a vertical map.

If the upper factor is an identity,
$\pi_{\widetilde V}$ is an identity and \eqref{twosplit} forces
$\lambda^L=\lambda$. If the lower factor is an identity, $\pi_E$
is an identity and $\lambda^L=\widetilde\lambda$. Factoring off
the identities realizes both decompositions, proving counitality.

On sources take as $R_0$ the split squares with proper vertical
maps, a chosen filler and property \eqref{regcondition}. Keep
precisely the decompositions in which both factors belong to
this $R_0$, and put $R=R_0$.
In any recomposition of two such cells every vertex over a
regular vertex in row $0$ lies over a regular vertex in row $1$,
and hence is regular in row $2$. Thus every possible outer cell
satisfies \eqref{regcondition}. In particular, if three given
cells belong to $R_0$, every intermediate cell in either
bracketing belongs to $R_0$. Coassociativity therefore survives
the restriction, as do the unit laws. This choice restricts
the ambient decompositions of Definition~\ref{recompsys}.
It retains every recomposition of two admitted cells, since
\eqref{regcondition} for the composite follows from the two
factors. The equivalence required there for the right class
holds because $R=R_0$.

For the right class on sources use maps of diagrams with
proper components respecting the chosen fillers, that is,
$f_{\widetilde V}\lambda=\lambda' f_E$ for a map $f:D\to D'$.
These maps are closed under composition and include identities. In a proper retract
$D\xrightarrow{i}D'\xrightarrow{p}D$, a vertex is regular if and
only if its image under the inclusion is regular, in either
row. Indeed, the edge inclusion embeds the outgoing fiber in
the corresponding fiber and the edge retraction maps that
fiber back with finite fibers. This preserves and reflects
both finiteness and nonemptiness. Commutation with the vertical
vertex maps now proves stability of \eqref{regcondition}.
The formula for the induced filler in Lemma~\ref{splitretract}
agrees with the given one by compatibility with the retraction.
Invertible vertical maps preserve the horizontal fibers up to
bijection.

\emph{The target squares.}
Cartesian squares paste and are stable under retracts by
Lemma~\ref{cartretract}. For covers we can use exactly the
double category with proper surjective vertical maps of
Subsection~\ref{recomp-section}, the Cartesian left class and
the above choice of $R_0$ restricted to surjections.
Lemma~\ref{cart2-3} gives the required $2$-out-of-$3$ property.
Surjectivity of the edge map gives uniqueness of a filler by
\eqref{triang}.

For arbitrary proper maps we specify the ambient double category
explicitly, since the cancellation in Lemma~\ref{cart2-3}
uses surjectivity. Use two copies of the category of sets and
proper maps for the vertical category, one for edge sets and
one for vertex sets. Besides identities the horizontal arrows
are maps from an edge set to a vertex set, marked as targets or
sources. The top and bottom arrows of a cell have the same mark.
Use Cartesian squares for targets and all commutative squares
for sources. Over a pair of horizontal identities use the
horizontal identity cell of each vertical arrow, with that
arrow on both sides.
Vertical pasting is defined because Cartesian squares paste.
A horizontal pasting has at most one nonidentity horizontal
arrow in each row, so the horizontal unit laws and interchange
follow from pasting squares of sets. This is a strict double
category.

Take all its cells as the left class. Thus the left class has
$2$-out-of-$3$ in this ambient double category and the target
cells are exactly the Cartesian squares. On sources use the
right class and decomposition just constructed. On the other
horizontal arrows complete $R_0=R$ by the vertically invertible
cells, with decomposition into vertically invertible factors
by ordinary pasting. The transpose of this decomposition is
ordinary vertical pasting, hence is associative and unital. A retract of a bijection is a
bijection, with inverse obtained by composing the inclusion,
the original inverse and the retraction. For a commutative square
with bijective vertical maps the inverse square is Cartesian
by Lemma~\ref{invcart}, so it is admitted also on the target
side. All diagram maps preserve the horizontal types. On
targets use ordinary maps of squares, on horizontal identities
use maps of the corresponding vertical arrows, and for the
left class on sources use ordinary maps of the underlying
squares. The right class on sources uses the maps specified
above. Properness of the vertical maps passes to retracts
by Subsection~\ref{cart-retract-section}.

Apply Proposition~\ref{spanprop} to quiver spans, with the left
arrow marked as target, the right as source and equal outer
vertical maps. This restriction is closed under both bracketings,
since an intermediate span has the same marks and its outer
maps are equal composites. Thus we obtain exactly the stated
convolution hypercategory. On covers the relation agrees with
the preceding construction. In particular it restricts to the
original recomposition on the proper Bates--Pask out-splits.

For clarity, the two displayed conditions on $\lambda^L$ imply
both outer triangle identities by composition with $\pi_V$ and
$\pi_{\widetilde E}$, respectively. On the image of $\pi_E$
the value of $\lambda^L$ is forced by $\widetilde\lambda$,
which must be constant on each fiber. Conversely, under this
constancy condition, set $\lambda^L(e)=\widetilde\lambda(a)$
when $\pi_E(a)=e$. Then
\[
 \pi_{\widetilde V}\lambda^L(e)
 =\pi_{\widetilde V}\widetilde\lambda(a)
 =\widetilde s(a)=\lambda(e).
\]
For each $e$ outside the image choose any element of
$\pi_{\widetilde V}^{-1}(\lambda(e))$. If one of these fibers
is empty there is no composite. Otherwise every such choice,
together with the forced values, satisfies both conditions
and gives a recomposition. This describes the full relation
also when $\pi_E$ is not surjective.

\emph{The functor and maximality.}
The verification of \textup{(CK0)}--\textup{(CK2)} in
Theorem~\ref{mainappl} used only properness, the Cartesian target
square and \eqref{regcondition}. The argument applies also to
empty fibers. For every allowed outer filler the vertical maps
are the same composites, so \eqref{doublesums} and
\eqref{doubleedges} prove the functor law simultaneously for
all choices of that filler. The identity law is unchanged.
Corollary~\ref{diagriso} applies to the proper Bates--Pask
out-splits.

For the first maximality assertion fix $K\ne 0$ and take any
move $(\pi,\lambda)$ of a competing domain with Cartesian target
squares. The necessity argument of Theorem~\ref{mainappl}
applies to the homomorphism attached to this move. It forces
properness and \eqref{regcondition}, including when a vertex
fiber is empty. The given $\lambda$ satisfies \eqref{triang}.
Thus the target square and the source square with this very
filler are admitted. Their vertical maps agree, so the move
belongs to the constructed domain.

For the second assertion take a single competing domain
working for every coefficient ring. Apply the same necessity
argument over $\mathbb Z$ with its identity involution. In
addition to properness and \eqref{regcondition}, it gives
$m(e,u)=1$ as an equality of integers for every pair
$(u,e)\in\widetilde V\times_V E$. Thus \eqref{bij} is bijective,
including when the pullback is empty. This reduces the
inclusion of moves to the first case.

In either case take any recomposition in the competing domain.
Its vertical maps are the prescribed composites, its target
square is their vertical pasting, and its outer filler satisfies
the two displayed conditions of the theorem. We have admitted
every such filler. Thus the entire recomposition belongs to
the constructed relation. Finally, a composite of surjections
is surjective. For covers the same argument gives inclusion
in the restriction to covers, which was itself realized by a
recomposition system above.
\end{proof}

The enlargement is strict even among covers. Let $v$ be an
infinite emitter with no incoming edges. Adjoin an isolated
vertex over $v$, leaving all old vertices and edges fixed.
The target square is Cartesian because no edge ends at $v$.
The old source map followed by the inclusion of the old vertices
gives a source-lift, and \eqref{regcondition} holds. Dropping
surjectivity further allows the inclusion of any subset of the
vertices of a quiver without edges.

\subsection{Which moves induce isomorphisms?}
\begin{proposition}\label{isoexact}
Let $K\ne 0$. For a single move of Theorem~\ref{largest}, the
map $\pi^*$ is an isomorphism if and only if the move is a
proper Bates--Pask out-split. If the given move is represented
by a cover, surjectivity of $\pi^*$ suffices.
\end{proposition}
\begin{proof}
Sufficiency is Corollary~\ref{diagriso}. If $\pi^*$ is injective,
no $\pi_V^{-1}(v)$ is empty, since otherwise the nonzero vertex
$v$ maps to zero. Then $\pi_V$ is surjective, and so is $\pi_E$
by \eqref{bij}. It therefore suffices to assume that $\pi$ is
a cover and $\pi^*$ is surjective.

For a sink or infinite emitter $u$ upstairs, let $d_u$ take
the coefficient of the length-zero path $u$ in the result of
applying an algebra element to that path in the boundary path
representation. We claim that $d_u\pi^*=d_z\pi^*$ whenever
$u,z$ are sinks or infinite emitters with $\pi_V(u)=\pi_V(z)$.
Indeed, in a word of length at least two a vertex next to a
vertex, an edge or a ghost can be removed or the product is zero.
This follows from orthogonality and \textup{(CK0)}, for instance
$ve=v s(e)e=\delta_{v,s(e)}e$. Replace each adjacent pair
$e^*f$ by $\delta_{e,f}t(e)$ and repeat. Each step shortens
the word. A remaining nonzero word is a vertex or has all
real edges before all ghosts, allowing either string to be
empty. In the latter case there is at least one edge or ghost.
If the last symbol is a ghost, every summand of its image kills
a path of length zero. If there are only real edges, every
nonzero term strictly increases its length. In both cases the
coefficient in question is zero. For a vertex,
$d_u(P_v)=\delta_{\pi_V(u),v}$. Linearity proves the claim.

For $u\ne z$ we have $d_u(u)=1_K$ and $d_z(u)=0$.
Surjectivity of $\pi^*$ therefore permits at most one sink or
infinite emitter in total in each vertex fiber. Over a sink
the fiber is nonempty and consists of sinks, hence is a
singleton. Over an infinite emitter there is an infinite emitter
by Lemma~\ref{propequal}, so there is exactly one and there are
no sinks. Over a regular vertex all vertices are regular by
\eqref{regcondition}. Thus $\pi$ is bijective both on sinks
and on infinite emitters. Apply Theorem~\ref{main}.
\end{proof}

It follows at once that the proper Bates--Pask out-splits have
the $2$-out-of-$3$ property with respect to recomposition in
the entire convolution hypercategory of Theorem~\ref{largest}.
Indeed, take $K=\mathbb Z$ and apply the functor law and the
$2$-out-of-$3$ property of isomorphisms. Their stability under
retracts of diagrams still follows from Theorem~\ref{hypercat},
since surjectivity of both vertical maps passes to retracts.

\par\ifdim\dimexpr\pagegoal-\pagetotal\relax<32\baselineskip\newpage\fi
\subsection{The largest domain for a fixed coefficient ring}

Fix $K\ne 0$. For a commutative target square with proper
vertical maps $\pi=(\pi_V,\pi_E)$ and $\pi_V(u)=t(e)$ put
\[
 m_\pi(e,u)=|\{a\in\widetilde E\mid
           \pi_E(a)=e,\ \widetilde t(a)=u\}|.
\]
For a morphism of quivers this is the number $m(e,u)$ in the
proof of Theorem~\ref{mainappl}. Given a source map $s:E\to V$, put
\[
 A=\{e\in E\mid s(e)\text{ is regular}\}.
\]
Define $\widetilde A\subseteq\widetilde E$ similarly using
$\widetilde s$.

\begin{theorem}\label{fixedring}
Take all quivers and retain the source-lifts and the rule of
recomposition of Theorem~\ref{largest}, without assuming that
the target squares are Cartesian.
The largest convolution hypercategory of quivers on which
\eqref{isolp} defines a functor over the fixed ring $K\ne 0$
has the following moves. Take all pairs $(\pi,\lambda)$ with
$\pi:\widetilde Q\to Q$ a proper morphism of quivers satisfying
\eqref{regcondition} and $\lambda$ a source-lift satisfying
\eqref{triang}. We require in addition that for every $e\in E$
and $u\in\pi_V^{-1}(t(e))$ we have
\begin{equation*}
 \tag{M}\label{multiplicity}
 m_\pi(e,u)1_K=1_K,\qquad
 e\in A\ \Longrightarrow\ m_\pi(e,u)=1 .
\end{equation*}
The functor sends a single move to an isomorphism precisely
when it is a proper Bates--Pask out-split. Restricting to covers
gives the largest such domain with surjective vertical maps.
On this restriction a surjective $\pi^*$ is an isomorphism.
\end{theorem}

\begin{proof}
\emph{Necessity and sufficiency.}
Suppose the fiber sums for a single morphism of quivers
define a $*$-$K$-homomorphism. The necessity argument of
Theorem~\ref{mainappl} gives properness, \eqref{regcondition}
and $m_\pi(e,u)1_K=1_K$. In particular, $m_\pi(e,u)\geq 1$
for each prescribed pair. To obtain the integer equality in
\eqref{multiplicity}, let $e\in A$ and suppose distinct lifts
$a,b$ of $e$ have the same target $u$. Write $v=s(e)$. Since
$\pi_V(\widetilde s(b))=v$, we have $P_v b=b$. For each edge
$f$, relation \textup{(CK1)} gives
\[
  a^*T_f=\delta_{e,f}u,\qquad T_f^*b=\delta_{e,f}u .
\]
Since $v$ is regular, multiplying the image of
\textup{(CK2)} at $v$ on the left by $a^*$ and on the right by $b$
gives
\[
 0=a^*b=a^*P_v b
 =\sum_{s(f)=v}(a^*T_f)(T_f^*b)=u^2=u .
\]
The vertex $u$ is nonzero. Thus at a regular source the
multiplicity is exactly one, independently of the characteristic.

Conversely, the calculation of \textup{(CK0)} is unchanged, and
\textup{(CK1)} follows from
\[
 T_e^*T_f
 =\delta_{e,f}\sum_{u\in\pi_V^{-1}(t(e))}m_\pi(e,u)u
 =\delta_{e,f}P_{t(e)}.
\]
For a regular $v$ and $s(e)=v$, distinct lifts of $e$ have
distinct targets by the integer equality in \eqref{multiplicity}.
Thus $ab^*=0$ for distinct lifts of the same such edge.
Regrouping the remaining terms by source gives
\[
 \sum_{s(e)=v}T_eT_e^*
   =\sum_{\pi_V(u)=v}\ \sum_{\widetilde s(a)=u} aa^*
   =\sum_{\pi_V(u)=v}u=P_v ,
\]
using \eqref{regcondition} to apply \textup{(CK2)} at each $u$.
The vertex projections are orthogonal as in
Theorem~\ref{mainappl}. Definition~\ref{ckrelations} now gives
the unique graded $*$-$K$-homomorphism. This proves the
criterion for a single map, even without a source-lift.

\emph{Pasting and recomposition.}
Let the lower and upper maps $\pi,\rho$ satisfy the stated
conditions and let $\pi_V\rho_V(w)=t(e)$. Each lift counted
by $m_{\pi\rho}(e,w)$ projects under $\rho_E$ to a unique
edge $a$ over $e$ with $\widetilde t(a)=\rho_V(w)$. For each
such $a$, all its lifts ending at $w$ occur. Thus
\[
 m_{\pi\rho}(e,w)=
 \sum_{\substack{\pi_E(a)=e\\ \widetilde t(a)=\rho_V(w)}}
                         m_\rho(a,w).
\]
Multiplying this equality by $1_K$ and using
\eqref{multiplicity} first for $\rho$ and then for $\pi$ gives
\[
 m_{\pi\rho}(e,w)1_K=m_\pi(e,\rho_V(w))1_K=1_K .
\]
If $e\in A$, then $m_\pi(e,\rho_V(w))=1$ as an integer, so
the sum has just one term. Its edge $a$ belongs to
$\widetilde A$ by \eqref{regcondition}, whence
$m_\rho(a,w)=1$ as an integer too. Thus \eqref{multiplicity}
is preserved by pasting.

To realize this as a recomposition system, use the double
category in the proof of Theorem~\ref{largest} with the following
changes. The edge objects are pairs $(E,A)$ with $A\subseteq E$.
A vertical edge map is proper and satisfies
$\pi_E^{-1}(A)\subseteq\widetilde A$. Such a map is invertible
as a vertical arrow precisely when it is a bijection and
$\pi_E^{-1}(A)=\widetilde A$, since its inverse must also
satisfy the subset condition. A horizontal source map
$s:E\to V$ must give exactly the specified $A$ by the formula
above. Horizontal target maps are arbitrary. For target cells
take all commutative squares satisfying \eqref{multiplicity}.
The preceding count uses only the condition on the vertical
edge map to pass from $e\in A$ to $a\in\widetilde A$.
It therefore proves closure of these target cells under
vertical pasting independently of the source squares.
For successive vertical edge maps we have
\[
 (\pi_E\rho_E)^{-1}(A)
  =\rho_E^{-1}(\pi_E^{-1}(A))\subseteq\rho_E^{-1}(\widetilde A)
  \subseteq A_2 ,
\]
where $A_2$ is the specified subset in the top row. Vertical
identities satisfy both the subset condition and
\eqref{multiplicity}. Horizontal pasting and interchange are
unchanged. This defines the required strict double category.

Take all its cells as the left class, so that the required
$2$-out-of-$3$ property holds in this double category. Keep the right class,
its ambient decompositions and the proper retracts of source
squares from Theorem~\ref{largest}, respecting the specified
subsets on edge objects. More precisely, every edge component
$g:(E',A')\to(E,A)$ of a diagram map must satisfy
$g^{-1}(A)\subseteq A'$. These conditions are preserved by
composition. For a source square in $R_0$, a lift of an edge
with regular source has its source over that regular vertex,
so $\pi_E^{-1}(A)\subseteq\widetilde A$ by \eqref{regcondition}.
Rebracketing a threefold recomposition fixes the source maps
in the four rows and hence their specified subsets. The
intermediate edge maps are composites and still satisfy the
subset condition. Thus both bracketings of Theorem~\ref{largest}
remain available whenever one is. On horizontal arrows other
than sources use the vertically invertible cells on the right
as before.

For clarity, the subset condition on vertical arrows also
passes to retracts of diagrams. In a retract
$D\xrightarrow{i}D'\xrightarrow{p}D$, suppose
$\pi_E(a)\in A$. Then
\[
 \pi'_E(i_{\widetilde E}(a))=i_E(\pi_E(a))
       \in p_E^{-1}(A)\subseteq A'.
\]
Thus $i_{\widetilde E}(a)\in\widetilde A'$ by the condition
for $\pi'_E$, and $a\in\widetilde A$ by the condition for
$i_{\widetilde E}$. On source rows the marking itself is
preserved and reflected by the inclusion of a proper retract,
since regularity of the source is preserved and reflected as
proved in Theorem~\ref{largest}.

For retracts of target squares require the maps between diagrams
to be Cartesian on both rows, with proper components respecting
the subsets as above. Such maps include identities and are
closed under composition because Cartesian squares paste.
For a retract
$D\xrightarrow{i}D'\xrightarrow{p}D$, write $\pi,\pi'$ for
the respective pairs of vertical maps. For $e\in E$ and
$u\in\pi_V^{-1}(t(e))$ we have
\[
 m_\pi(e,u)=m_{\pi'}(i_E(e),i_{\widetilde V}(u)).
\]
Indeed, by the Cartesian property of the top row of $i$, every
lift on the right has a unique preimage $a$ with target $u$.
Commutativity gives
$i_E(\pi_E(a))=i_E(e)$, so $\pi_E(a)=e$ by injectivity.
Conversely each lift on the left maps to one on the right.
If $e\in A$, then $p_E i_E(e)=e$ gives $i_E(e)\in p_E^{-1}(A)
\subseteq A'$, where $A'$ is the specified subset in the bottom
row of $D'$. Thus both parts of \eqref{multiplicity} pass to
these retracts. Vertical invertibility also passes to
retracts. Indeed, the inverse of each retracted vertical map is
obtained by composing the inclusion, the original inverse and
the retraction. On edge objects this composite still respects
the specified subsets. The inverse target square satisfies
\eqref{multiplicity} since its vertical maps are bijective.

\emph{The functor and maximality.}
Proposition~\ref{spanprop} now applies. Each quiver determines
its subset $A$ uniquely. For every pair $(\pi,\lambda)$ in
the statement, \eqref{regcondition} ensures the subset condition
on the common edge map. Its target square is admitted by
\eqref{multiplicity} and its source square with the given
filler is admitted by \eqref{regcondition} and \eqref{triang}.
Conversely, any compatible pair of the indicated cells has
exactly these properties. Thus no extra choice or restriction
on the moves results from specifying $A$.

The identity maps have singleton fibers. For every allowed
recomposition the vertical maps are the same composites
independently of the outer filler. Hence \eqref{doublesums}
and \eqref{doubleedges} give the functor law on vertices and
edges, and taking adjoints gives it on ghost edges. Every
proper Bates--Pask out-split is
included, since it satisfies \eqref{regcondition} and has
multiplicity one for every prescribed target. Its map is the
isomorphism of Corollary~\ref{diagriso}.

Now let a competing convolution hypercategory admit the
prescribed functor over $K$. For every one of its moves,
necessity for a single map gives properness,
\eqref{regcondition} and both parts of \eqref{multiplicity}.
The preceding construction therefore admits this move with
its specified source-lift. For any of its recompositions the
pasted target square is admitted by the count above, and the
outer source-lift induces the two given fillers by
\eqref{twosplit}. The right class admits every such lift by
the source-square argument in the proof of Theorem~\ref{largest},
which is independent of the target square.
The common vertical maps satisfy the
subset condition by composition. This proves inclusion of
the recompositions as well as of the moves.

For the restriction to covers take surjective vertical maps
throughout this double category. Identities and composites
remain surjective, and surjectivity passes to retracts.
The intermediate vertical maps in either bracketing are still
surjective, so the proof of coassociativity is unchanged.
The resulting system realizes precisely the restriction to
covers. The same inclusions apply to every competing domain
of covers, proving maximality there as well.

\emph{Isomorphisms.}
If distinct lifts $a,b$ of $e$ have the same target, they have
the same source $\lambda(e)$ as well. Swapping the two edges
and fixing all vertices and all other edges is a quiver
automorphism over $Q$. By the relabeling argument in
Corollary~\ref{diagriso}, it induces a graded $*$-automorphism
fixing every fiber sum, hence the image of $\pi^*$ pointwise.
It is nontrivial since $a^*a\ne0$ and $a^*b=0$.
Thus surjectivity of $\pi^*$ gives $m_\pi(e,u)\le 1$, and
\eqref{multiplicity} gives equality for every prescribed pair.
The target square is therefore Cartesian. The same move with
its given source-lift is now a move of Theorem~\ref{largest}.
If $\pi^*$ is an isomorphism, or if it is surjective and $\pi$
is a cover, Proposition~\ref{isoexact} gives a proper
Bates--Pask out-split. The converse is
Corollary~\ref{diagriso}.
\end{proof}

In characteristic zero the domain is exactly that of
Theorem~\ref{largest}. In characteristic $n>0$, at an infinite
emitter \eqref{multiplicity} permits any number of lifts per
prescribed target congruent to $1$ modulo $n$. The enlargement
is strict even for covers. At a single vertex with countably
many loops, replace one loop by $n+1$ loops mapping to it
and keep each other loop unchanged. The source-lift is unique,
\eqref{regcondition} is vacuous and \eqref{multiplicity} holds.

\begin{remark}
Prescribing \eqref{isolp} on the whole domain is significant.
If one prescribes the functor only on the proper Bates--Pask
out-splits, even all target-Cartesian, source-split covers of
Subsection~\ref{recomp-section} can be used, with arbitrary
surjective vertical maps. Take the Cartesian left class and
all split squares as the right class. Use Theorem~\ref{mainappl}
on the proper sink-preserving covers and the zero homomorphism
on the remaining covers. For surjections a composite has finite
fibers exactly when both factors do. Indeed, each upper fiber is
contained in a composite fiber and each lower fiber is the image
of a composite fiber. Sink preservation also holds for a composite
exactly when it holds for both factors, by the first paragraph
of the proof of Proposition~\ref{sinksystem}. Thus a recomposition
outside the indicated class has a factor acting by zero, and a recomposition
inside it has both factors inside it. The identity covers belong
to the class. This proves the functor law and explains why we
fix the action on generators in the maximality statements.
\end{remark}

\par\ifdim\dimexpr\pagegoal-\pagetotal\relax<15\baselineskip\newpage\fi
\section[Proper Bates--Pask out-splits as formal weak equivalences]{\texorpdfstring{Proper Bates--Pask out-splits\\as formal weak equivalences}{Proper Bates--Pask out-splits as formal weak equivalences}}\label{formal-weak-section}
\subsection{Vertically invertible squares are Cartesian}
\begin{lemma}\label{invcart}
Every commutative square with invertible vertical arrows is Cartesian.
\end{lemma}
\begin{proof}
Let $\nu_E:E\to\widetilde E$ and $\nu_V:V\to\widetilde V$
be the inverse maps of $\pi_E$ and $\pi_V$, respectively.
The inverse of the comparison map \eqref{bij} sends
$(\widetilde v,e)$ to $\nu_E(e)$. Indeed, commutativity and
$\pi_V(\widetilde v)=t(e)$ give
$\widetilde t(\nu_E(e))=\nu_V(t(e))=\widetilde v$.
\end{proof}
\subsection{Stability of Cartesian squares under retracts}\label{cart-retract-section}

\begin{definition}
A commutative square of sets is a diagram of either of the following forms

\[
\begin{CD}
 \widetilde{V}@<\widetilde{t}<< \widetilde{E}\\
@V\pi_{V} VV @VV\pi_E V\\
V @<t<< E
\end{CD}
\]
or
\[
\begin{CD}
\widetilde{E} @>\widetilde{s}>> \widetilde{V}\\
@V\pi_E VV @VV\pi_{V} V\\
E @>s>> V
\end{CD}
\]
satisfying the corresponding equality
\[
\pi_{V}\circ \widetilde{t}=t\circ\pi_E .
\]
or
\[
\pi_{V}\circ \widetilde{s}=s\circ\pi_E .
\]
\end{definition}

In a second square, primes mark the corresponding sets and
maps. In particular, its vertical arrows are
$\pi'_E:\widetilde E'\to E'$ and $\pi'_V:\widetilde V'\to V'$.
\begin{definition}
A \emph{morphism of commutative squares}
\[
f=(f_{\widetilde{E}}, f_{\widetilde{V}}, f_E, f_V)
\]
from
\[
\begin{CD}
 \widetilde{V}@<\widetilde{t}<< \widetilde{E}\\
@V\pi_{V} VV @VV\pi_E V\\
V @<t<< E
\end{CD}
\]
to
\[
\begin{CD}
 \widetilde{V}'@<\widetilde{t}'<< \widetilde{E}'\\
@V\pi'_{V} VV @VV\pi'_{E} V\\
V' @<t'<< E'
\end{CD}
\]
is a collection of maps
\[
f_{\widetilde{E}}:\widetilde{E}\to \widetilde{E}',\quad
f_{\widetilde{V}}:\widetilde{V}\to \widetilde{V}',\quad
f_E:E\to E',\quad
f_V:V\to V'
\]
such that

\[
f_{\widetilde{V}}\circ\widetilde{t}=\widetilde{t}'\circ f_{\widetilde{E}},
\]
\[
f_E\circ \pi_E=\pi'_E\circ f_{\widetilde{E}},
\]
\[
f_V\circ \pi_{V}=\pi'_V\circ f_{\widetilde{V}},
\]
and
\[
f_V\circ t=t'\circ f_E .
\]
The same definition applies to source squares, replacing $t$ and
$\widetilde t$ by $s$ and $\widetilde s$ throughout. For a morphism
of diagrams \eqref{pi} we require the same four maps to give a
morphism of both squares. For a componentwise map $f$, the
subscript on $f$ records the corner of the diagram.
\end{definition}

\begin{definition}
A commutative square $D$ is a \emph{retract} of a commutative square $D'$ if
there exist morphisms
\[
i:D\longrightarrow D',
\qquad
p:D'\longrightarrow D
\]
such that
\[
p_{\widetilde{E}}\circ i_{\widetilde{E}}=\operatorname{id}_{\widetilde{E}},\qquad
p_{\widetilde{V}}\circ i_{\widetilde{V}}=\operatorname{id}_{\widetilde{V}},
\]
\[
p_E\circ i_E=\operatorname{id}_E,\qquad
p_V\circ i_V=\operatorname{id}_V .
\]
\end{definition}

The maps between diagrams in this definition are arbitrary
componentwise maps commuting with the indicated arrows. For a
diagram \eqref{pi} a retract uses the same $i,p$ on both squares.
A \emph{proper retract} means that the components of $p$
have finite fibers. Those of $i$ are already injective. Surjectivity
and finite fibers of a vertical map both pass to any retract of diagrams.
Indeed, for a vertical map $a:A\to B$ retracting from $a':A'\to B'$,
a lift of $i_B(b)$ along $a'$ projects under $p_A$ to a lift of $b$,
and $i_A$ embeds $a^{-1}(b)$ into $(a')^{-1}(i_B(b))$.

For the next lemma, let
\[
D=\hspace{2em}
\begin{CD}
 \widetilde{V}@<\widetilde{t}<< \widetilde{E}\\
@V\pi_{V} VV @VV\pi_E V\\
V @<t<< E
\end{CD}
\hspace{3em}\textnormal{and}\qquad
D'=\hspace{2em}
\begin{CD}
 \widetilde{V}'@<\widetilde{t}'<< \widetilde{E}'\\
@V\pi'_{V} VV @VV\pi'_{E} V\\
V' @<t'<< E'
\end{CD}
\]
be commutative squares of sets.

\begin{lemma}\label{cartretract}
The class of Cartesian squares is closed under
retracts.

\end{lemma}

\begin{proof}
Provided a Cartesian square $D'$ is given, to prove that its  retract $D$ is Cartesian as well we have to show that
for every set $X$ and every pair of maps
\[
u:X\to \widetilde{V},\qquad v:X\to E
\]
satisfying
\[
\pi_{V}\circ  u=t\circ v,
\]
there exists a unique map
\[
h:X\to \widetilde{E}
\]
such that
\[
\widetilde{t}\circ h=u,
\qquad
\pi_E\circ  h=v .
\]

Because $i$ is a morphism of commutative squares,
\[
\pi'_V\circ i_{\widetilde{V}}=i_V\circ \pi_{V}
\]
and
\[
t'\circ i_E=i_V\circ t .
\]

Hence
\[
\pi'_V\circ i_{\widetilde{V}}\circ u
=
i_V\circ \pi_{V}\circ  u
=
i_V\circ t\circ v
=
t'\circ i_E\circ v .
\]

Therefore the pair
\[
i_{\widetilde{V}}\circ u:X\to {\widetilde{V}}',
\qquad
i_E\circ v:X\to E'
\]
satisfies the pullback condition for $D'$.

Since $D'$ is Cartesian, there exists a unique map
\[
h':X\to \widetilde{E}'
\]
such that
\[
\widetilde{t}'\circ h'=i_{\widetilde{V}}\circ u
\]
and
\[
\pi'_E\circ h'=i_E\circ v .
\]

Define
\[
h=p_{\widetilde{E}}\circ h':X\to \widetilde{E} .
\]

We first prove
\[
\widetilde{t}\circ h=u.
\]

Indeed,
\[
\widetilde{t}\circ h=\widetilde{t}\circ p_{\widetilde{E}}\circ h'.
\]

Since $p$ is a morphism of commutative squares,
\[
\widetilde{t}\circ p_{\widetilde{E}}=p_{\widetilde{V}}\circ \widetilde{t}',
\]
so
\[
\widetilde{t}\circ h=p_{\widetilde{V}}\circ \widetilde{t}'\circ h'.
\]

Using
\[
\widetilde{t}'\circ h'=i_{\widetilde{V}}\circ u,
\]
we obtain
\[
\widetilde{t}\circ h=p_{\widetilde{V}}\circ i_{\widetilde{V}}\circ u.
\]

Since
\[
p_{\widetilde{V}}\circ i_{\widetilde{V}}=\operatorname{id}_{\widetilde{V}},
\]
we get
\[
\widetilde{t}\circ h=u.
\]

Similarly,
\[
\pi_E\circ  h=\pi_E\circ  p_{\widetilde{E}}\circ h'.
\]

Because
\[
\pi_E\circ  p_{\widetilde{E}}=p_E\circ \pi'_E,
\]
we have
\[
\pi_E\circ  h=p_E\circ \pi'_E\circ h'.
\]

Using
\[
\pi'_E\circ h'=i_E\circ v,
\]
we obtain
\[
\pi_E\circ  h=p_E\circ i_E\circ v=v.
\]

Thus a filler $h$ exists.

Now suppose that
\[
k:X\to {\widetilde{E}}
\]
is another such a filler, i.e. a map satisfying
\[
\widetilde{t}\circ k=u,
\qquad
\pi_E\circ  k=v .
\]

Then
\[
\widetilde{t}'\circ i_{\widetilde{E}}\circ k=i_{\widetilde{V}}\circ \widetilde{t}\circ k=i_{\widetilde{V}}\circ u
\]
and
\[
\pi'_E\circ i_{\widetilde{E}}\circ k=i_E\circ \pi_E\circ  k=i_E\circ v .
\]

Therefore $i_{\widetilde{E}}\circ k:X\to \widetilde{E}'$ is also a filler for the Cartesian square $D'$.

By uniqueness of the filler in $D'$,
\[
i_{\widetilde{E}}\circ k=h'.
\]

Applying $p_{\widetilde{E}}$ gives
\[
k=p_{\widetilde{E}}\circ i_{\widetilde{E}}\circ k=p_{\widetilde{E}}\circ h'=h,
\]
because
\[
p_{\widetilde{E}}\circ i_{\widetilde{E}}=\operatorname{id}_{\widetilde{E}} .
\]

Therefore the filler $h$ is unique, and hence $D$ is Cartesian.
\end{proof}

\subsection{Vertically invertible squares are uniquely split}
\begin{lemma}\label{invsplit}
Every commutative square with invertible vertical arrows is split in a unique way.
\end{lemma}
\begin{proof}
Consider a square
\[
\begin{CD}
\widetilde{E} @>\widetilde{s}>> \widetilde{V}\\
@V\pi_E VV @VV\pi_{V} V\\
E @>s>> V
\end{CD}
\]
such that
\[
\pi_{V}\circ \widetilde{s}=s\circ\pi_E .
\]
Let $\nu_E:E\to\widetilde E$ and $\nu_V:V\to\widetilde V$
denote the inverse maps of $\pi_E$ and $\pi_V$ as in
Lemma~\ref{invcart}. Commutativity gives
\[
\lambda:=\widetilde s\circ\nu_E=\nu_V\circ s:
 E\longrightarrow\widetilde V.
\]
It follows that
\[
\lambda\circ \pi_E= \widetilde{s},\qquad \pi_V\circ\lambda = s
\]
so $\lambda$ is a diagonal filler. Composing the first
identity on the right with $\nu_E$ proves uniqueness.
\end{proof}
\subsection{Stability of split squares under retracts}
\begin{definition}
As in Subsection~\ref{split}, a commutative source square is
\emph{split} if it admits a diagonal filler $\lambda:E\to\widetilde V$
as shown below.
\[
\begin{tikzcd}[column sep=large,row sep=large]
\widetilde E \arrow[r,"\widetilde s"] \arrow[d,"\pi_E"']
 & \widetilde V \arrow[d,"\pi_V"]\\
E \arrow[r,"s"'] \arrow[ur,dashed,"{\lambda}"] & V
\end{tikzcd}
\]
The two triangle identities are
\[
\lambda\circ\pi_E=\widetilde s,\qquad \pi_V\circ\lambda=s.
\]

\end{definition}
Let
\[
D=\hspace{2em}
\begin{CD}
\widetilde{E}  @>\widetilde{s}>> \widetilde{V}\\
@V\pi_E  VV @VV\pi_{V}  V\\
E @>s>> V
\end{CD}
\hspace{3em}\textnormal{and}\qquad
D'=\hspace{2em}
\begin{CD}
\widetilde{E} ' @>\widetilde{s}'>> \widetilde{V}'\\
@V\pi'_{E} VV @VV\pi'_{V}  V\\
E' @>s'>> V'
\end{CD}
\]
be commutative squares of sets.

Assume that $D$ is a retract of $D'$.

\begin{lemma}\label{splitretract}
 The class of split commutative squares of sets is closed
under retracts.
\end{lemma}

\begin{proof}
Assume that $D'$ is split. Hence there exists a map
\[
\lambda':E'\longrightarrow \widetilde{V}'
\]
such that
\[
\lambda'\circ \pi'_E=\widetilde{s}'
\]
and
\[
{\pi'_V}\circ\lambda'=s'.
\]

Define
\[
\lambda:E\longrightarrow \widetilde{V}
\]
by
\[
\lambda=p_{\widetilde{V}}\circ \lambda'\circ i_E .
\]

We show that $\lambda$ is a diagonal filler for $D$.

First,
\[
\lambda\circ \pi_E
=
p_{\widetilde{V}}\circ \lambda'\circ i_E\circ \pi_E  .
\]

Since $i$ is a morphism of commutative squares,
\[
i_E\circ \pi_E =\pi'_E\circ i_{\widetilde{E}}.
\]

Therefore
\[
\lambda\circ\pi_E
=
p_{\widetilde{V}}\circ \lambda'\circ \pi'_E \circ i_{\widetilde{E}} .
\]

Using
\[
\lambda'\circ \pi'_E=\widetilde{s}',
\]
we get
\[
\lambda\circ\pi_E
=
p_{\widetilde{V}}\circ \widetilde{s}'\circ i_{\widetilde{E}} .
\]

Because $p$ is a morphism of commutative squares,
\[
p_{\widetilde{V}}\circ \widetilde{s}'=\widetilde{s}\circ p_{\widetilde{E}} .
\]

Hence
\[
\lambda\circ \pi_E
=
\widetilde{s}\circ p_{\widetilde E}\circ i_{\widetilde E} .
\]

Using
\[
p_{\widetilde{E}}\circ i_{\widetilde{E}}=\operatorname{id}_{\widetilde{E}},
\]
we obtain
\[
\lambda\circ \pi_E =\widetilde{s}.
\]

Now we verify the other identity:
\[
\pi_{V}\circ   \lambda
=
\pi_{V}\circ   p_{\widetilde{V}}\circ \lambda'\circ i_E .
\]

Since $p$ is a morphism of commutative squares,
\[
\pi_{V}\circ   p_{\widetilde{V}}=p_V\circ \pi'_V.
\]

Hence
\[
\pi_{V}\circ  \lambda
=
p_V\circ \pi'_V \circ \lambda'\circ i_E .
\]

Using
\[
\pi'_V\circ  \lambda'=s',
\]
we obtain
\[
\pi_{V}\circ  \lambda
=
p_V\circ s'\circ i_E .
\]

Again, because $p$ is a morphism,
\[
p_V\circ s'=s\circ p_E .
\]

Therefore
\[
\pi_{V}\circ  \lambda
=
s\circ p_E\circ i_E .
\]

Finally,
\[
p_E\circ i_E=\operatorname{id}_E,
\]
so
\[
\pi_{V}\circ   \lambda=s.
\]

Thus
\[
\lambda:E\longrightarrow \widetilde{V}
\]
satisfies
\[
\lambda\circ \pi_E =\widetilde{s},
\qquad
\pi_{V}\circ  \lambda=s,
\]
and hence is a diagonal filler for $D$.

Therefore $D$ is split.
When the vertical edge maps are surjective, the chosen
fillers are automatically respected by every morphism $f:D\to D'$ of such
squares. Indeed,
\[
 f_{\widetilde V}\lambda\pi_E
 = f_{\widetilde V}\widetilde s
 = \widetilde s'f_{\widetilde E}
 = \lambda'\pi'_E f_{\widetilde E}
 = \lambda' f_E\pi_E,
\]
so $f_{\widetilde V}\lambda=\lambda' f_E$.
\end{proof}

\subsection{Stability of sink-bijectivity under retracts}
Consider diagrams of sets
\[
\begin{CD}
\widetilde{E} @>\widetilde{s} >> \widetilde{V}\\
@V\pi_E VV @VV\pi_{V} V\\
E @>s >> V
\end{CD}
\]
such that
\[
\pi_{V}\circ \widetilde{s} =s \circ\pi_E,
\]
whose vertical maps
\[
\pi_E :\widetilde{E}\to E,\qquad \pi_{V}:\widetilde{V}\to V
\]
are surjective.

We use the preceding definitions of a morphism and a retract of
source squares. The sinks of $s:E\to V$ are $V\setminus s(E)$,
and those of $\widetilde s$ are
$\widetilde V\setminus\widetilde s(\widetilde E)$.
\begin{lemma}\label{contain}
For every commutative square,
\[
\widetilde{s} (\widetilde{E})\subseteq\pi_{V}^{-1}(s (E)).
\]
\end{lemma}

\begin{proof}
Let $\widetilde{v}\in \widetilde{s}(\widetilde{E})$. Then $\widetilde{v}=\widetilde{s} (\widetilde{e})$ for some $\widetilde{e}\in \widetilde{E}$. By
commutativity,
\[
\pi_{V}(\widetilde{v})=\pi_{V}(\widetilde{s} (\widetilde{e}))=s (\pi_E (\widetilde{e})).
\]
Since $\pi_E (\widetilde{e})\in E$, we have
\[
\pi_{V}(\widetilde{v})\in s (E),
\]
and therefore
\[
\widetilde{v}\in\pi_{V}^{-1}(s (E)).
\]
\end{proof}

\begin{lemma}\label{equival}
Assume that $\pi_V$ is surjective. Then
\[
\pi_{V}^{-1}(s (E))\subseteq \widetilde{s} (\widetilde{E})
\]
if and only if
\[
\pi_{V}(\widetilde{V}\setminus \widetilde{s} (\widetilde{E}))=V\setminus s (E).
\]
\end{lemma}

\begin{proof}
Assume first that
\[
\pi_V^{-1}(s (E))\subseteq \widetilde{s} (\widetilde{E}).
\]
If $\widetilde{v}\in \widetilde{V}\setminus \widetilde{s} (\widetilde{E})$ and $\pi_{V}(\widetilde{v})\in s (E)$, then
\[
\widetilde{v}\in\pi_{V}^{-1}(s (E))\subseteq \widetilde{s} (\widetilde{E}),
\]
a contradiction. Hence
\[
\pi_{V}(\widetilde{V}\setminus \widetilde{s} (\widetilde{E}))\subseteq V\setminus s (E).
\]

Now let $v\in V\setminus s (E)$. Since $\pi_{V}$ is surjective,
$v=\pi_{V}(\widetilde{v})$ for some $\widetilde{v}\in \widetilde{V}$. If $\widetilde{v}\in \widetilde{s} (\widetilde{E})$, then by the previous
lemma
\[
v=\pi_{V}(\widetilde{v})\in s (E),
\]
a contradiction. Thus
\[
\widetilde{v}\in \widetilde{V}\setminus\widetilde{s} (\widetilde{E}),
\]
and therefore
\[
v\in\pi_{V}(\widetilde{V}\setminus \widetilde{s}(\widetilde{E})).
\]
Hence
\[
V\setminus s(E)\subseteq\pi_{V}(\widetilde{V}\setminus \widetilde{s} (\widetilde{E})).
\]

Therefore
\[
\pi_{V}(\widetilde{V}\setminus \widetilde{s} (\widetilde{E}))=V\setminus s(E).
\]

Conversely, assume
\[
\pi_{V}(\widetilde{V}\setminus \widetilde{s} (\widetilde{E}))=V\setminus s(E).
\]
Let
\[
\widetilde{v}\in\pi_{V}^{-1}(s(E)).
\]
If $\widetilde{v}\notin \widetilde{s} (\widetilde{E})$, then
\[
\widetilde{v}\in \widetilde{V}\setminus \widetilde{s} (\widetilde{E}),
\]
so
\[
\pi_{V}(\widetilde{v})\in V\setminus s(E),
\]
contrary to $\pi_{V}(\widetilde{v})\in s(E)$. Hence
\[
\widetilde{v}\in \widetilde{s} (\widetilde{E}).
\]
Thus
\[
\pi_{V}^{-1}(s(E))\subseteq \widetilde{s} (\widetilde{E}).
\]
\end{proof}

\begin{lemma}\label{preim}
Let
\[
D\overset{i}{\longrightarrow}D'
\overset{p}{\longrightarrow}D
\]
be a retract of commutative squares. Then
\[
i_{\widetilde{V}}^{-1}(\widetilde{s}'(\widetilde{E}'))=\widetilde{s} (\widetilde{E}),
\]
and
\[
i_V^{-1}(s'(E'))=s(E).
\]
\end{lemma}

\begin{proof}
We prove the first equality. Since $p$ is a morphism of squares,
\[
p_{\widetilde{V}}\circ \widetilde{s}'=\widetilde{s}\circ  p_{\widetilde{E}}.
\]

Hence
\[
p_{\widetilde{V}}(\widetilde{s}'(\widetilde{E}'))=\widetilde{s} (p_{\widetilde{E}}(\widetilde{E}'))\subseteq \widetilde{s} (\widetilde{E}).
\]

If
\[
i_{\widetilde{V}}(\widetilde{v})\in \widetilde{s}'(\widetilde{E}'),
\]
then
\[
\widetilde{v}=p_{\widetilde{V}}(i_{\widetilde{V}}(\widetilde{v}))\in p_{\widetilde{V}}(\widetilde{s}'(\widetilde{E}'))\subseteq \widetilde{s} (\widetilde{E}).
\]
Therefore
\[
i_{\widetilde{V}}^{-1}(\widetilde{s}'(\widetilde{E}'))\subseteq \widetilde{s} (\widetilde{E}).
\]

Conversely,
\[
i_{\widetilde{V}}(\widetilde{s} (\widetilde{E}))=\widetilde{s}'(i_{\widetilde{E}}(\widetilde{E}))\subseteq \widetilde{s}'(\widetilde{E}'),
\]
so
\[
\widetilde{s} (\widetilde{E})\subseteq i_{\widetilde{V}}^{-1}(\widetilde{s} '(\widetilde{E}')).
\]

Thus
\[
i_{\widetilde{V}}^{-1}(\widetilde{s}'(\widetilde{E}'))=\widetilde{s} (\widetilde{E}).
\]

The proof of
\[
i_V^{-1}(s'(E'))=s(E)
\]
is identical.
\end{proof}

\begin{lemma}\label{prequal}
If
\[
\pi'_V|_{\widetilde{V}'\setminus \widetilde{s}'(\widetilde{E}')}
:
\widetilde{V}'\setminus \widetilde{s}'(\widetilde{E}')
\longrightarrow
V'\setminus s'(E')
\]
is a bijection, then
\[
(\pi'_V)^{-1}(s'(E'))=\widetilde{s}'(\widetilde{E}').
\]
\end{lemma}

\begin{proof}
Since the restriction is a bijection,
\[
\pi'_V(\widetilde{V}'\setminus \widetilde{s}'(\widetilde{E}'))=V'\setminus s'(E').
\]
This gives the forward inclusion below. The reverse inclusion
follows from Lemma~\ref{contain}, since every vertex over a sink
must be a sink. Thus
\[
\widetilde{V}'\setminus \widetilde{s}'(\widetilde{E}')
=
(\pi'_V)^{-1}(V'\setminus s'(E')).
\]
Taking complements in $\widetilde{V}'$ gives
\[
\widetilde{s}'(\widetilde{E}')=(\pi'_V)^{-1}(s'(E')).
\]
\end{proof}

\begin{lemma}\label{sinkretract}
Suppose that $D$ is a retract of $D'$ and both diagrams have surjective vertical arrows.

If
\[
\pi'_V|_{\widetilde{V}'\setminus \widetilde{s}'(\widetilde{E}')}
:
\widetilde{V}'\setminus \widetilde{s}'(\widetilde{E}')
\longrightarrow
V'\setminus s'(E')
\]
is a bijection, then
\[
\pi_{V}|_{\widetilde{V}\setminus \widetilde{s} (\widetilde{E})}
:
\widetilde{V}\setminus \widetilde{s} (\widetilde{E})
\longrightarrow
V\setminus s(E)
\]
is a bijection as well.
\end{lemma}

\begin{proof}
By Lemma \ref{equival} it is enough to prove
\[
\pi_{V}^{-1}(s(E))\subseteq \widetilde{s} (\widetilde{E})
\]
and injectivity of
\[
\pi_{V}|_{\widetilde{V}\setminus \widetilde{s} (\widetilde{E})}.
\]

By Lemma \ref{prequal},
\[
(\pi'_V)^{-1}(s'(E'))=\widetilde{s}'(\widetilde{E}').
\]

Let
\[
\widetilde{v}\in\pi_{V}^{-1}(s(E)).
\]
Then
\[
\pi'_V(i_{\widetilde{V}}(\widetilde{v}))
=
i_V(\pi_{V}(\widetilde{v}))
\in i_V(s(E))
=
s'(i_E(E))
\subseteq s'(E').
\]
Therefore
\[
i_{\widetilde{V}}(\widetilde{v})\in (\pi'_V)^{-1}(s'(E'))
=\widetilde{s}'(\widetilde{E}').
\]
By Lemma \ref{preim},
\[
\widetilde{v}\in i_{\widetilde{V}}^{-1}(\widetilde{s}'(\widetilde{E}'))=\widetilde{s} (\widetilde{E}).
\]
Thus
\[
\pi_{V}^{-1}(s(E))\subseteq \widetilde{s} (\widetilde{E}).
\]

Now let
\[
\widetilde{v}_1, \widetilde{v}_2\in \widetilde{V}\setminus \widetilde{s} (\widetilde{E})
\]
and suppose
\[
\pi_{V}(\widetilde{v}_1)=\pi_{V}(\widetilde{v}_2).
\]
Then
\[
\pi'_V(i_{\widetilde{V}}(\widetilde{v}_1))=\pi'_V(i_{\widetilde{V}}(\widetilde{v}_2)).
\]

By Lemma \ref{preim},
\[
i_{\widetilde{V}}(\widetilde{v}_1),i_{\widetilde{V}}(\widetilde{v}_2)\notin \widetilde{s}'(\widetilde{E}'),
\]
so both elements belong to
\[
\widetilde{V}'\setminus \widetilde{s}'(\widetilde{E}').
\]

The restriction of $\pi'_V$ to this set is injective, hence
\[
i_{\widetilde{V}}(\widetilde{v}_1)=i_{\widetilde{V}}(\widetilde{v}_2).
\]
Applying $p_{\widetilde{V}}$ gives
\[
\widetilde{v}_1=\widetilde{v}_2.
\]

Thus the restriction of $\pi_{V}$ is injective. Lemma \ref{equival} gives
\[
\pi_{V}(\widetilde{V}\setminus \widetilde{s} (\widetilde{E}))=V\setminus s(E),
\]
so the restriction is bijective.
\end{proof}
\subsection{Stability of infinite-emitter-bijectivity under proper retracts}
We first consider proper retracts. In Lemma~\ref{infretract}
we prove stability under arbitrary retracts of commutative squares
with proper surjective vertical maps.
\begin{definition}
For a map of sets
\[
f:X\longrightarrow Y
\]
define its \emph{properness locus} by
\[
\Pro(f)=
\big\{y\in Y\mid f^{-1}(y)\text{ is finite}\big\}.
\]
\end{definition}

\begin{lemma}\label{propcontain}
For a commutative source square with $\pi_E$ finite-to-one,
\[
\pi_V (\widetilde{V}\setminus\Pro(\widetilde{s}) )\subseteq V\setminus\Pro(s) .
\]
\end{lemma}

\begin{proof}
Let
\[
\widetilde{v}\in\widetilde{V}\setminus\Pro(\widetilde{s}) .
\]
Then $\widetilde{s}^{-1}(\widetilde{v})$ is infinite.

For every $\widetilde{e}\in \widetilde{s}^{-1}(\widetilde{v})$,
\[
s(\pi_{E} (\widetilde{e}))
=
\pi_V (\widetilde{s}(\widetilde{e}))
=
\pi_V (\widetilde{v}),
\]
hence
\[
\pi_{E} (\widetilde{s}^{-1}(\widetilde{v}))
\subseteq
s^{-1}(\pi_V (\widetilde{v})).
\]

Suppose that $s^{-1}(\pi_V (\widetilde{v}))$ were finite. Since every fiber of
$\pi_{E} $ is finite,
\[
\pi_{E} ^{-1}(s^{-1}(\pi_V (\widetilde{v})))
\]
would be finite. But
\[
\widetilde{s}^{-1}(\widetilde{v})\subseteq
\pi_{E} ^{-1}(s^{-1}(\pi_V (\widetilde{v}))),
\]
a contradiction.

Therefore
\[
s^{-1}(\pi_V (\widetilde{v}))
\]
is infinite, and hence
\[
\pi_V (\widetilde{v})\in V\setminus\Pro(s) .
\]
\end{proof}

\begin{lemma}\label{proppreim}
For a proper retract of source squares $D\xrightarrow{i}D'\xrightarrow{p}D$,
\[
i_{\widetilde{V}}^{-1}(\widetilde{V}'\setminus\Pro(\widetilde{s}') )=\widetilde{V}\setminus\Pro(\widetilde{s}) ,
\]
and
\[
i_V^{-1}(V'\setminus\Pro(s') )=V\setminus\Pro(s) .
\]
\end{lemma}

\begin{proof}
We prove the statement for $\widetilde{V}$.

Suppose
\[
i_{\widetilde{V}}(\widetilde{v})\in\widetilde{V}'\setminus\Pro(\widetilde{s}') .
\]
Then
\[
(\widetilde{s}')^{-1}(i_{\widetilde{V}}(\widetilde{v}))
\]
is infinite.

For every
\[
\widetilde{e}'\in (\widetilde{s}')^{-1}(i_{\widetilde{V}}(\widetilde{v})),
\]
we have
\[
\widetilde{s}(p_{\widetilde{E}}(\widetilde{e}'))
=
p_{\widetilde{V}}(\widetilde{s}'(\widetilde{e}'))
=
p_{\widetilde{V}}(i_{\widetilde{V}}(\widetilde{v}))
=
\widetilde{v}.
\]
Hence
\[
p_{\widetilde{E}}((\widetilde{s}')^{-1}(i_{\widetilde{V}}(\widetilde{v})))
\subseteq \widetilde{s}^{-1}(\widetilde{v}).
\]

Because $p_{\widetilde{E}}$ has finite fibers, the image under $p_{\widetilde{E}}$ of an infinite
set must be infinite.  Therefore
\[
\widetilde{s}^{-1}(\widetilde{v})
\]
is infinite, so
\[
\widetilde{v}\in\widetilde{V}\setminus\Pro(\widetilde{s}) .
\]

Conversely, assume
\[
\widetilde{v}\in\widetilde{V}\setminus\Pro(\widetilde{s}) .
\]
Since
\[
p_{\widetilde{E}}i_{\widetilde{E}}=\operatorname{id}_{\widetilde{E}},
\]
the map $i_{\widetilde{E}}$ is injective. For every
$\widetilde{e}\in \widetilde{s}^{-1}(\widetilde{v})$,
\[
\widetilde{s}'(i_{\widetilde{E}}(\widetilde{e}))
=
i_{\widetilde{V}}(\widetilde{s}(\widetilde{e}))
=
i_{\widetilde{V}}(\widetilde{v}).
\]
Hence
\[
i_{\widetilde{E}}(\widetilde{s}^{-1}(\widetilde{v}))
\subseteq
(\widetilde{s}')^{-1}(i_{\widetilde{V}}(\widetilde{v})).
\]
The left hand side is infinite, so
\[
i_{\widetilde{V}}(\widetilde{v})\in\widetilde{V}'\setminus\Pro(\widetilde{s}') .
\]

Thus
\[
i_{\widetilde{V}}^{-1}(\widetilde{V}'\setminus\Pro(\widetilde{s}') )=\widetilde{V}\setminus\Pro(\widetilde{s}) .
\]

The proof for $V$ is identical.
\end{proof}

\begin{lemma}\label{propequal}
Let
\[
\begin{CD}
\widetilde E @>\widetilde s>> \widetilde V\\
@V\pi_E VV @VV\pi_{V} V\\
E @>s>> V
\end{CD}
\]
be commutative with both vertical maps proper and $\pi_E$
surjective. Then
\[
\pi_V (\widetilde{V}\setminus\Pro(\widetilde{s}) )=V\setminus\Pro(s) .
\]
\end{lemma}

\begin{proof}
The inclusion
\[
\pi_V (\widetilde{V}\setminus\Pro(\widetilde{s}) )\subseteq V\setminus\Pro(s)
\]
is Lemma \ref{propcontain}.

Let
\[
v\in V\setminus\Pro(s) .
\]
Then
\[
s^{-1}(v)
\]
is infinite.

Since $\pi_{E} $ is surjective,
\[
\pi_{E} ^{-1}(s^{-1}(v))
\]
is infinite. Indeed, if it were finite, then its image $s^{-1}(v)$ under $\pi_{E} $ would be finite.

Now
\[
\pi_{E} ^{-1}(s^{-1}(v))
=
\bigcup_{\widetilde{v}\in\pi_V ^{-1}(v)} \widetilde{s}^{-1}(\widetilde{v}).
\]

Because $\pi_V $ has finite fibers, the set
\[
\pi_V ^{-1}(v)
\]
is finite.

If every
\[
\widetilde{s}^{-1}(\widetilde{v}),\qquad \widetilde{v}\in\pi_V ^{-1}(v),
\]
were finite, then the right hand side would be a finite union of finite
sets and therefore finite, a contradiction.

Hence there exists
\[
\widetilde{v}\in\pi_V ^{-1}(v)
\]
such that
\[
\widetilde{s}^{-1}(\widetilde{v})
\]
is infinite. Therefore
\[
\widetilde{v}\in\widetilde{V}\setminus\Pro(\widetilde{s})
\]
and
\[
\pi_V (\widetilde{v})=v.
\]

Thus
\[
V\setminus\Pro(s) \subseteq\pi_V (\widetilde{V}\setminus\Pro(\widetilde{s}) ).
\]
\end{proof}

\begin{lemma}\label{infretract}
Let
\[
D=\hspace{2em}
\begin{CD}
\widetilde{E} @>\widetilde{s} >> \widetilde{V}\\
@V\pi_E VV @VV\pi_{V} V\\
E @>s >> V
\end{CD}
\hspace{3em}\textnormal{and}\qquad
D'=\hspace{2em}
\begin{CD}
\widetilde{E}' @>\widetilde{s}'>> \widetilde{V}'\\
@V\pi'_{E} VV @VV\pi'_{V} V\\
E' @>s'>> V'
\end{CD}
\]
be commutative squares with proper surjective vertical maps.

Assume that
\[
D\overset{i}{\longrightarrow}D'
\overset{p}{\longrightarrow}D
\]
is a retract of commutative squares, with no finiteness assumption on the components of $p$.

If
\[
\pi'_V|_{\widetilde{V}'\setminus\Pro(\widetilde{s}') }:
\widetilde{V}'\setminus\Pro(\widetilde{s}') \longrightarrow V'\setminus\Pro(s')
\]
is a bijection, then
\[
\pi_V |_{\widetilde{V}\setminus\Pro(\widetilde{s}) }:
\widetilde{V}\setminus\Pro(\widetilde{s}) \longrightarrow V\setminus\Pro(s)
\]
is a bijection as well.
\end{lemma}

\begin{proof}
Only one inclusion from Lemma~\ref{proppreim} is needed here.
For every $\widetilde v$, the injection $i_{\widetilde E}$ embeds
$\widetilde s^{-1}(\widetilde v)$ into
$(\widetilde s')^{-1}(i_{\widetilde V}(\widetilde v))$.
Consequently, for an arbitrary retract of source squares,
\[
 \widetilde V\setminus\Pro(\widetilde s)
 \subseteq i_{\widetilde V}^{-1}
 \bigl(\widetilde V'\setminus\Pro(\widetilde s')\bigr).
\]
The restricted vertical maps are well defined by
Lemma~\ref{propcontain}.
Let
\[
\widetilde{v}_1,\widetilde{v}_2\in\widetilde{V}\setminus\Pro(\widetilde{s})
\]
and suppose
\[
\pi_V (\widetilde{v}_1)=\pi_V (\widetilde{v}_2).
\]
Then
\[
i_{\widetilde{V}}(\widetilde{v}_1),i_{\widetilde{V}}(\widetilde{v}_2)\in\widetilde{V}'\setminus\Pro(\widetilde{s}')
\]
and
\[
\pi'_V(i_{\widetilde{V}}(\widetilde{v}_1))
=
i_V(\pi_V (\widetilde{v}_1))
=
i_V(\pi_V (\widetilde{v}_2))
=
\pi'_V(i_{\widetilde{V}}(\widetilde{v}_2)).
\]

Since $\pi'_V$ is injective on $\widetilde{V}'\setminus\Pro(\widetilde{s}') $,
\[
i_{\widetilde{V}}(\widetilde{v}_1)=i_{\widetilde{V}}(\widetilde{v}_2).
\]
Applying $p_{\widetilde{V}}$ gives
\[
\widetilde{v}_1=\widetilde{v}_2.
\]
Hence the restriction of $\pi_V $ to $\widetilde{V}\setminus\Pro(\widetilde{s}) $ is injective.

Now let
\[
v\in V\setminus\Pro(s) .
\]
By Lemma \ref{propequal},
\[
V\setminus\Pro(s) =\pi_V (\widetilde{V}\setminus\Pro(\widetilde{s}) ),
\]
so there exists
\[
\widetilde{v}\in\widetilde{V}\setminus\Pro(\widetilde{s})
\]
with
\[
\pi_V (\widetilde{v})=v.
\]

Therefore
\[
\pi_V |_{\widetilde{V}\setminus\Pro(\widetilde{s}) }:
\widetilde{V}\setminus\Pro(\widetilde{s}) \longrightarrow V\setminus\Pro(s)
\]
is surjective. Combined with injectivity, it is a bijection.
\end{proof}
\subsection{2-out-of-3 property}\label{stack-section}
For two stacked squares, write $E_j,V_j$ for the sets in row
$j=0,1,2$ from bottom to top. Write $t_j:E_j\to V_j$ for a
target map and $s_j:E_j\to V_j$ for a source map. For $X=E,V$
the upper and lower vertical maps in \eqref{dec} will be denoted by
\[
 a_X=\pi_{\widetilde X}:X_2\to X_1,\qquad
 b_X=\pi_X:X_1\to X_0,
 \qquad b_Xa_X=\widetilde{\pi_X}.
\]
We use the same notation on the target side. Labels on arrows
between fibers or subsets denote the corresponding restrictions.
A square is vertically surjective if both vertical maps are
surjective.
\begin{lemma}\label{cart2-3}
Among vertically surjective squares, the class of vertically surjective Cartesian squares has the 2-out-of-3 property.
\end{lemma}
\begin{proof}
By the fiber description of \eqref{bij}, a square is Cartesian
precisely when it induces a bijection on the horizontal fibers
over each vertex of the upper row. For $x\in V_2$ the induced maps are
\[
 t_2^{-1}(x)\xrightarrow{a_E}t_1^{-1}(a_V x)
                  \xrightarrow{b_E}t_0^{-1}(b_Va_V x).
\]
Apply the $2$-out-of-$3$ property of bijections. To deduce that
the bottom square is Cartesian, choose $x$ over any prescribed
vertex of $V_1$, using surjectivity of the upper vertex map $a_V$.
This is the case of \emph{the other pullback lemma} \cite{p14}
needed here.
\end{proof}

\begin{lemma}\label{split2-3}
For a stack of two vertically surjective commutative squares the
outer rectangle is split if and only if both squares are split and
admit a composite with respect to \eqref{dec}. If the rectangle
is split, its filler induces the unique fillers of both factors.
\end{lemma}
\begin{proof}
Use the row notation above. Write $\lambda_1=\lambda$ for the
lower filler, $\lambda_2=\widetilde\lambda$ for the upper filler
and $\Lambda=\lambda^L$ for the outer filler in \eqref{dec}
whenever they exist. Suppose $\Lambda:E_0\to V_2$ satisfies
\[
 \Lambda b_Ea_E=s_2,\qquad b_Va_V\Lambda=s_0.
\]
Then $a_V\Lambda b_Ea_E=a_Vs_2=s_1a_E$. Surjectivity of $a_E$
gives $a_V\Lambda b_E=s_1$. Consequently
\begin{equation}\label{lowerlambda}
 \lambda_1=a_V\Lambda:E_0\to V_1,\qquad
 \lambda_2=\Lambda b_E:E_1\to V_2
\end{equation}
satisfy all four triangle identities
\[
 \lambda_1 b_E=s_1,\quad b_V\lambda_1=s_0,\quad
 \lambda_2 a_E=s_2,\quad a_V\lambda_2=s_1.
\]
The fillers are unique by surjectivity of $b_E$ and $a_E$, and these
are exactly the formulas of \eqref{twosplit}. Conversely, a composite
in \eqref{dec} supplies the outer filler.
\end{proof}

For the two remaining properties we can prove the stronger
assertion that each is equivalent to its validity for both factors.
\begin{lemma}\label{sink23}
In a stack of two vertically surjective commutative squares, the outer
vertex map is bijective on sinks if and only if both factors are.
In particular, sink-bijectivity has the $2$-out-of-$3$ property
with respect to $\tripod$.
\end{lemma}
\begin{proof}
Write $S_j=V_j\setminus s_j(E_j)$ and use $a_V,b_V$ as in
the preceding proof. Every preimage of a sink is a sink, since
a vertex emitting an edge maps to a vertex emitting an edge.
Suppose $b_Va_V$ is bijective on sinks. For $x\in S_2$,
$b_Va_Vx\in S_0$, hence $a_Vx\in S_1$. Every $y\in S_1$
has a preimage under $a_V$, necessarily in $S_2$. Thus
$a_V(S_2)=S_1$ and $b_V(S_1)=S_0$. Both restrictions are now
surjective, and injectivity of their composite makes each injective.
The converse follows by composing bijections.
\end{proof}

\begin{lemma}\label{2-3infemit}
For two stacked squares with proper surjective vertical maps,
the outer vertex map is bijective on infinite emitters if and only
if both factors are. Hence infinite-emitter-bijectivity has the
$2$-out-of-$3$ property with respect to $\tripod$ in this class.
\end{lemma}
\begin{proof}
By Lemmas~\ref{propcontain} and~\ref{propequal}, the restrictions
\[
 V_2\setminus\Pro(s_2)\xrightarrow{a_V}
 V_1\setminus\Pro(s_1)\xrightarrow{b_V} V_0\setminus\Pro(s_0)
\]
are well-defined surjections. Their composite is bijective precisely
when both are bijective.
\end{proof}

\par\ifdim\dimexpr\pagegoal-\pagetotal\relax<9\baselineskip\newpage\fi
\section[Dugger's universal model category and Bousfield localization]{Dugger's universal model category\texorpdfstring{\\}{ }and Bousfield localization}\label{model-section}

Throughout this section, $\mathcal C$ is an arbitrary small
category. In this section alone, $\ell$ and $J$ refer to the
localization at $W$ and its comparison functor. When we return to
quivers in Section~\ref{homotopization-section}, we write
$\ell_W,J_W$ for this pair and reserve $\ell,J$ for $W_0$.
Write $\mathcal C(A,B)$ for the set of morphisms from $A$ to $B$,
$\Mor(\mathcal C)$ for all morphisms, and $\Iso(\mathcal C)$ for
the class of isomorphisms. Write $\mathcal C^{\mathrm{op}}$ for
the opposite category. For categories $\mathcal A,\mathcal B$,
$\mathcal B^{\mathcal A}$ is the category of functors
$\mathcal A\to\mathcal B$, with natural transformations as arrows.
For parallel functors $F,G$, write $\Nat(F,G)$ for the collection
of natural transformations $F\Rightarrow G$. For
$\eta:F\Rightarrow G$, the component at $A$ is
$\eta_A:F(A)\to G(A)$. We write
$F\overset{\sim}{\Longrightarrow}G$ for a natural isomorphism.
For a functor $F$,
$F(S)$ and $F^{-1}(T)$ denote the image and inverse image of
classes of arrows in its domain and codomain, respectively.

For $n\ge 0$, let $[n]$ denote the ordered set $\{0,\ldots,n\}$, viewed as a
category with one arrow $i\to j$ if $i\le j$ and none otherwise.
The arrow category $\mathcal C^{[1]}$ has arrows of $\mathcal C$
as objects and commutative squares as morphisms. A retract of
$g$ in this category is an arrow $f$ with morphisms
$f\xrightarrow{i}g\xrightarrow{p}f$ satisfying $p\circ i=1_f$.
A functor $F:\mathcal C\to\mathcal D$ induces
$F^{[1]}:\mathcal C^{[1]}\to\mathcal D^{[1]}$ by applying $F$
to arrows and commutative squares.

\begin{definition}\label{formalordinary}
Let $\mathcal C$ be a category. A class
\[
W\subseteq\Mor(\mathcal C)
\]
will be called a \emph{formal weak-equivalence class} if it satisfies:
\begin{enumerate}
    \item     $\Iso(\mathcal C)\subseteq W$;
    \item $W$ satisfies the \emph{$2$-out-of-$3$ property}: whenever
    \[
    X\xrightarrow{f}Y\xrightarrow{g}Z
    \]
    are composable and two of $f$, $g$, and $gf$ belong to $W$, then so does the third;
    \item $W$ is closed under retracts in the arrow category $\mathcal C^{[1]}$.
\end{enumerate}
We shall call the pair $(\mathcal C,W)$ a \emph{relative category with formal weak equivalences}.
\end{definition}

\begin{remark}
For the weak equivalences of a model category $\mathcal M$, all three properties above hold by the model-category axioms: the weak equivalences contain all isomorphisms, satisfy $2$-out-of-$3$, and are closed under retracts.
\end{remark}

For a model category $\mathcal M$, let $\mathcal W_{\mathcal M}$
denote its weak equivalences and $\Ho(\mathcal M)$ its homotopy
category, obtained by formally inverting $\mathcal W_{\mathcal M}$.
We use the localization with the same objects as $\mathcal M$
and its strict universal property. Thus when writing a hom-set
in $\Ho(\mathcal M)$ we may use the names of the original objects.
If $\mathcal M$ is large, the formal construction may be carried
out in a further universe. Its morphisms between fixed objects
form a set in the original universe up to canonical bijection,
by taking cofibrant-fibrant replacements and homotopy classes
\cite[Theorems~8.3.8--8.3.9]{Hirschhorn}.
We use functorial factorizations. A map that is both a weak
equivalence and a (co)fibration is called a trivial (co)fibration.
The symbol $*$ as an object denotes the terminal object.

Write $\Delta$ for the category of the $[n]$, $n\ge 0$, and
order-preserving maps. The category $\sSet$ consists of functors
$\Delta^{\mathrm{op}}\to\mathbf{Set}$ into the category of sets,
with the Kan--Quillen model structure. Write $\Delta^n=\Delta(-,[n])$
for the standard $n$-simplex and $X_n=X([n])$ for the set of
$n$-simplices of $X$. The set $\pi_0 X$ of connected components is
the quotient of $X_0$ by the equivalence relation generated by
the endpoints of each $1$-simplex. A set is regarded as a discrete
simplicial set by using the constant functor with that value.

A simplicial presheaf on $\mathcal C$ is a functor
$\mathcal C^{\mathrm{op}}\to\sSet$. For such presheaves $X,Y$,
products and $\pi_0$ are computed
objectwise. In particular, if $X$ is a simplicial presheaf and
$T$ a simplicial set, then $(X\times T)(A)=X(A)\times T$.
The simplicial mapping space is defined by
\[
 \operatorname{Map}(X,Y)_n=\Nat(X\times\Delta^n,Y),
\]
with simplicial operators given by precomposition.

We now recall Dugger's universal model category. Put
\[
U(\mathcal C):=\sSet^{\mathcal C^{\mathrm{op}}}
\]
and equip it with the projective (Bousfield--Kan) model structure. Thus the weak equivalences and fibrations are the objectwise weak equivalences and objectwise Kan fibrations, respectively. The Yoneda embedding
\[
y:\mathcal C\longrightarrow U(\mathcal C)
\]
sends $C$ to the representable presheaf
\[
yC=\mathcal C(-,C),
\]
regarded as a discrete simplicial presheaf. For $w:A\to B$,
the map $y(w)$ sends $f:C\to A$ to $wf:C\to B$.
Each $yC$ is cofibrant. Indeed, evaluation at $C$ preserves
fibrations and trivial fibrations by definition. Its left adjoint
$T\mapsto yC\times T$ is therefore left Quillen and takes the
cofibrant simplicial set $\Delta^0$ to $yC$ up to canonical
isomorphism.

The notation $F:\mathcal M\rightleftarrows\mathcal D:G$ for
a Quillen adjunction places the left adjoint $F$ on the left.
It preserves cofibrations and trivial cofibrations. A natural
weak equivalence is a natural transformation whose components
are weak equivalences.
\begin{theorem}[Dugger]\label{dugger}
For small $\mathcal C$, the model category $U(\mathcal C)$ is
proper, cofibrantly generated, simplicial and cellular
\cite[Sections~2 and~5]{Dugger}.

Moreover, for every model category $\mathcal D$ and every functor
\[
L:\mathcal C\longrightarrow\mathcal D
\]
there exist a Quillen adjunction \cite[Proposition~2.3]{Dugger}
\[
F:U(\mathcal C)\rightleftarrows\mathcal D:G
\]
and a natural weak equivalence
\[
\eta:Fy\Longrightarrow L.
\]
\end{theorem}

\begin{remark}
Left properness and cellularity also follow by applying
\cite[Propositions~4.1.4 and~4.1.5]{Hirschhorn} to the category
of simplicial sets and the small indexing category $\mathcal C^{\mathrm{op}}$.
We use these properties to localize, and use the simplicial structure
to compute maps out of representables.
\end{remark}

\subsection{Localization at the representable weak equivalences}

Fix a class $W$ as in Definition~\ref{formalordinary}.
Since $\mathcal C$ is small, the class $W$ is a set and therefore
\[
y(W):=\{y(w)\mid w\in W\}
\]
is a set of morphisms in $U(\mathcal C)$.

For objects $A,Z$ of a model category $\mathcal M$, write
$\operatorname{Map}^{h}(A,Z)$ for their homotopy function complex,
that is, the derived mapping space considered up to weak
equivalence. We use its homotopy invariance in both variables
\cite[Chapter~17]{Hirschhorn}. In a simplicial model category
it is computed by
$\operatorname{Map}(A^{\mathrm c},Z^{\mathrm f})$, where
the cofibrant replacement $A^{\mathrm c}\to A$ is a trivial
fibration with cofibrant domain and the fibrant replacement
$Z\to Z^{\mathrm f}$ is a trivial cofibration with fibrant codomain.
For a set $S$ of maps in $\mathcal M$, a fibrant object $Z$
is $S$-local if every $u:A\to B$ in $S$ induces by precomposition
a weak equivalence
\[
  \operatorname{Map}^{h}(B,Z)\longrightarrow
  \operatorname{Map}^{h}(A,Z).
\]
An $S$-local equivalence is a map inducing such a weak equivalence
for every $S$-local $Z$. In the simplicial case the replacements
can be omitted for cofibrant sources and fibrant targets.
\begin{theorem}[Hirschhorn]\label{hirschhorn}
Let $\mathcal M$ be a left proper cellular model category and let $S$ be a set of morphisms in $\mathcal M$. Then the left Bousfield localization $L_S\mathcal M$ exists.
The cofibrations are unchanged, the weak equivalences are the
$S$-local equivalences, and the fibrant objects are the $S$-local
fibrant objects of $\mathcal M$. If $\mathcal M$ is simplicial,
the localization is simplicial with the same enrichment
\cite[Theorem~4.1.1]{Hirschhorn}.
\end{theorem}

\begin{definition}
We write
\[
U(\mathcal C)_{y(W)}:=L_{y(W)}U(\mathcal C)
\]
for the left Bousfield localization of $U(\mathcal C)$ at the set $y(W)$.
\end{definition}

\begin{proposition}
The model category $U(\mathcal C)_{y(W)}$ exists.
\end{proposition}

\begin{proof}
Since $y(W)$ is a set and $U(\mathcal C)$ is left proper
and cellular by Theorem~\ref{dugger}, Theorem~\ref{hirschhorn}
applies.
\end{proof}
For a simplicial presheaf $Z$, simplicial Yoneda gives
$\operatorname{Map}(yA,Z)\cong Z(A)$, naturally in $A$ and $Z$.
Indeed, an $n$-simplex on the left is a map
$yA\times\Delta^n\to Z$, determined by its value at $A$ on
$(1_A,\id_{[n]})\in\mathcal C(A,A)\times(\Delta^n)_n$.
Conversely, an $n$-simplex $z$ of $Z(A)$ gives at $C$ the map
sending $(f:C\to A,\theta:[m]\to[n])$ to the $m$-simplex
obtained by applying the simplicial operator of $\theta$ to
$Z(f)(z)$. Naturality in $C$ and compatibility with simplicial
operators follow from functoriality. Since representables are cofibrant,
the fibrant objects of $U(\mathcal C)_{y(W)}$ are precisely the
objectwise Kan presheaves $Z$ for which $Z(w):Z(B)\to Z(A)$ is a
weak equivalence for each $w:A\to B$ in $W$.

Let
\[
\gamma_W:\mathcal C\longrightarrow \Ho\bigl(U(\mathcal C)_{y(W)}\bigr)
\]
be the composite
\[
\mathcal C\xrightarrow{\,y\,}U(\mathcal C)\longrightarrow \Ho\bigl(U(\mathcal C)\bigr)\longrightarrow \Ho\bigl(U(\mathcal C)_{y(W)}\bigr).
\]

The second arrow is the canonical functor to the homotopy category.
The last arrow is induced by the identity on simplicial presheaves.
Indeed, a weak equivalence in the original model structure induces
a weak equivalence of derived mapping spaces into every local
object. Hence the localization functor to
$\Ho(U(\mathcal C)_{y(W)})$ factors uniquely through
$\Ho(U(\mathcal C))$. In particular, $\gamma_W$ is also the
composite of $y$ with the canonical functor from the localized
model category to its homotopy category.
\begin{proposition}\label{gamma-inverts}
The functor $\gamma_W$ sends every morphism in $W$ to an isomorphism.
\end{proposition}

\begin{proof}
For $w\in W$, the morphism $y(w)$ belongs to the set of maps at which the Bousfield localization is taken. It is therefore a weak equivalence in $U(\mathcal C)_{y(W)}$, and hence its image in the homotopy category is an isomorphism.
\end{proof}

\begin{definition}[Homotopization of $W$]
The \emph{homotopization of $W$} is the class
\[
W_\gamma
:={}
\gamma_W^{-1}\!\left(\Iso\!\left(\Ho\bigl(U(\mathcal C)_{y(W)}\bigr)\right)\right).
\]
Equivalently,
\[
f\in W_\gamma
\quad\Longleftrightarrow\quad
\gamma_W(f)\text{ is an isomorphism in }
\Ho\bigl(U(\mathcal C)_{y(W)}\bigr).
\]
\end{definition}

\begin{proposition}
The homotopization $W_\gamma$ is a formal weak-equivalence class on $\mathcal C$.
Moreover,
\[
W\subseteq W_\gamma.
\]
\end{proposition}

\begin{proof}
We first prove the inclusion. If $w\in W$, then $\gamma_W(w)$ is an
isomorphism by the preceding proposition. Hence $w\in W_\gamma$.

It remains to verify the three defining properties. Since a functor
sends isomorphisms to isomorphisms,
\[
\Iso(\mathcal C)\subseteq W_\gamma.
\]

Suppose that
\[
X\xrightarrow{f}Y\xrightarrow{g}Z
\]
are composable morphisms in $\mathcal C$. Since
\[
\gamma_W(gf)=\gamma_W(g)\gamma_W(f),
\]
and isomorphisms satisfy $2$-out-of-$3$ in every category, the class
$W_\gamma$ satisfies $2$-out-of-$3$.

Finally, suppose that $f$ is a retract of $g$ in the arrow category
$\mathcal C^{[1]}$ and that $g\in W_\gamma$. Applying
$\gamma_W^{[1]}$ shows that $\gamma_W(f)$ is a retract of
$\gamma_W(g)$ in the arrow category of
$\Ho(U(\mathcal C)_{y(W)})$. In any category, if an arrow
$a:X\to Y$ is a retract of an isomorphism $b:X'\to Y'$ via
$i=(i_X,i_Y)$ and $p=(p_X,p_Y)$, its inverse is $p_X b^{-1}i_Y$.
Indeed, $i_Ya=bi_X$ and $ap_X=p_Yb$ reduce the two composites
to $p_Xi_X=1_X$ and $p_Yi_Y=1_Y$. Applying this to the retract
of $\gamma_W(g)$ shows that $\gamma_W(f)$ is invertible. Thus
$f\in W_\gamma$.
\end{proof}

For a left Quillen functor $F:\mathcal M\to\mathcal D$,
$\mathbf L F:\Ho(\mathcal M)\to\Ho(\mathcal D)$ denotes its
total left derived functor. It is computed by applying $F$ to a
functorial cofibrant replacement and passing to $\Ho(\mathcal D)$.
Indeed, a left Quillen functor preserves weak equivalences between
cofibrant objects \cite[Proposition~8.5.7]{Hirschhorn}.
If $f:A\to B$ is a weak equivalence, naturality of the replacement
maps and $2$-out-of-$3$ show that $f^{\mathrm c}:A^{\mathrm c}
\to B^{\mathrm c}$ is a weak equivalence. Hence applying $F$
after replacement and then passing to $\Ho(\mathcal D)$
inverts all weak equivalences and descends to $\Ho(\mathcal M)$.
In particular, if $A$ is cofibrant, $F(A^{\mathrm c})\to F(A)$ is a weak
equivalence. These maps give a natural identification of the
derived functor on cofibrant objects and maps between them with
the image of $F$ in $\Ho(\mathcal D)$.
\begin{theorem}\label{loc-univ}
Let $S$ be a set of maps in a model category $\mathcal M$
for which the left Bousfield localization $L_S\mathcal M$ exists.
The identity functor
\[
\mathcal M\longrightarrow L_S\mathcal M
\]
induces a functor
\[
\Ho(\mathcal M)\longrightarrow\Ho(L_S\mathcal M)
\]
which exhibits $\Ho(L_S\mathcal M)$ as the ordinary localization
of $\Ho(\mathcal M)$ at the images of \emph{all $S$-local
equivalences}. Moreover a left Quillen functor $F:\mathcal M\to
\mathcal D$ for which $\mathbf L F$ inverts the images of $S$
is left Quillen on $L_S\mathcal M$ with the same right adjoint.
\end{theorem}

\begin{proof}
Write $q:\mathcal M\to\Ho(\mathcal M)$ for the localization
at the original weak equivalences and $E_S$ for the class of
$S$-local equivalences. The original weak equivalences lie in
$E_S$ by homotopy invariance of derived mapping spaces.
Write $q_S:\mathcal M\to\Ho(L_S\mathcal M)$ for the localization
at $E_S$. Thus $q_S=j q$ for a unique functor
$j:\Ho(\mathcal M)\to\Ho(L_S\mathcal M)$, and $j$ inverts $q(E_S)$.
If $T:\Ho(\mathcal M)\to\mathcal E$ inverts $q(E_S)$, then
$Tq$ inverts $E_S$. There is a unique functor
$T':\Ho(L_S\mathcal M)\to\mathcal E$ with $T'q_S=Tq$.
It follows that $T'j q=Tq$, so $T'j=T$ by uniqueness for $q$.
Any other such factorization of $T$ would also factor $Tq$
through $q_S$ and therefore coincide with $T'$. This proves
the first assertion. In particular, for a map $f$ of $\mathcal M$,
\[
 j(q(f))\text{ is invertible}
 \ \Longleftrightarrow\ q_S(f)\text{ is invertible}
 \ \Longleftrightarrow\ f\in E_S ,
\]
where the last equivalence is
\cite[Theorem~8.3.10]{Hirschhorn} in $L_S\mathcal M$.
The universal property just proved tests arbitrary functors
on $q(E_S)$. The next assertion tests a total left derived
functor on $q(S)$.

For the second assertion, let $u:A\to B$ belong to $S$ and
take \emph{any} cofibrant approximation $u':A'\to B'$ to $u$
\cite[Definition~8.1.22]{Hirschhorn}. Thus $A',B'$ are cofibrant
and there are weak equivalences $i_A:A'\to A$, $i_B:B'\to B$
such that $i_Bu'=u i_A$. In $\Ho(\mathcal M)$ we have
\[
 q(u')=q(i_B)^{-1}q(u)q(i_A).
\]
It follows from the hypothesis that $\mathbf L F(q(u'))$ is
invertible. By the natural identification on cofibrant objects,
the image of $F(u')$ in $\Ho(\mathcal D)$ is invertible as well.
Hence $F(u')$ is a weak equivalence by
\cite[Theorem~8.3.10]{Hirschhorn}. This holds for every such $u'$
and every $u\in S$, so \cite[Proposition~3.3.18(1)]{Hirschhorn}
applies. The adjoint functors are unchanged because the underlying
categories are unchanged.
\end{proof}

\subsection{Comparison with the ordinary categorical localization}

Let
\[
\ell:\mathcal C\longrightarrow\mathcal C[W^{-1}]
\]
denote the ordinary categorical localization of $\mathcal C$ at $W$.
We use its presentation with the same objects as $\mathcal C$ and
with formal inverses adjoined to the arrows of $W$. This choice
makes the following factorization strict.

\begin{definition}
The localization $\mathcal C[W^{-1}]$ is characterized by the following universal property: $\ell$ sends every $w\in W$ to an isomorphism, and for every category $\mathcal E$ and every functor
\[
L:\mathcal C\longrightarrow\mathcal E
\]
that sends $W$ to isomorphisms, there exists a unique functor
\[
\widetilde L:\mathcal C[W^{-1}]\longrightarrow\mathcal E
\]
such that
\[
L=\widetilde L\,\ell.
\]
Precomposition with $\ell$ is fully faithful on functor categories,
with essential image the full subcategory of $W$-inverting functors.
Indeed, if $F,G$ are functors out of $\mathcal C[W^{-1}]$
and $\tau:F\ell\Rightarrow G\ell$, the components of any lift
are forced since $\ell$ is the identity on objects. For
$w:A\to B$ in $W$, naturality gives
\[
 G(\ell(w))\tau_A=\tau_B F(\ell(w)),\qquad
 G(\ell(w))^{-1}\tau_B=\tau_A F(\ell(w))^{-1}.
\]
Thus these components are natural for every generator, hence
for every word. Applying the same argument to the opposite
categories gives the assertion for presheaves.
\end{definition}

\begin{proposition}[Canonical comparison]\label{canonical-comparison}
There exists a unique functor
\[
J:\mathcal C[W^{-1}]\longrightarrow\Ho\bigl(U(\mathcal C)_{y(W)}\bigr)
\]
satisfying
\[
J\ell=\gamma_W.
\]
\end{proposition}

\begin{proof}
By Proposition~\ref{gamma-inverts}, $\gamma_W$ sends $W$ to isomorphisms. The universal property of $\ell$ therefore gives a unique functor $J$ satisfying $J\ell=\gamma_W$.
\end{proof}

\begin{proposition}\label{ffcomparison}
The functor $J$ is fully faithful. In particular,
\[
 W_\gamma=\ell^{-1}\bigl(\Iso(\mathcal C[W^{-1}])\bigr).
\]
\end{proposition}
\begin{proof}
Write $\mathcal B=\mathcal C[W^{-1}]$ and
$\mathcal T=\Ho(U(\mathcal C)_{y(W)})$. Fix $B\in\mathcal C$
and take a fibrant replacement $j_B:yB\to R_B$ by a trivial
cofibration in the localized model structure. Both objects are
cofibrant, since $yB$ is cofibrant and $j_B$ is a cofibration.
For a cofibrant presheaf $X$, sending a map to its image in
$\mathcal T$ gives a natural map
\[
 \pi_0\operatorname{Map}(X,R_B)\longrightarrow\mathcal T(X,R_B).
\]
Indeed, write $\partial\Delta^1$ for the union of the two
endpoints of $\Delta^1$. Since $X$ is cofibrant, the simplicial
model axiom makes $X\times\partial\Delta^1\to X\times\Delta^1$
a cofibration and each endpoint inclusion
$X\to X\times\Delta^1$ a trivial cofibration.
Thus the projection $X\times\Delta^1\to X$ is a weak equivalence
by $2$-out-of-$3$. The two endpoint inclusions become the same
inverse of the projection in $\mathcal T$. Consequently every
$1$-simplex of the mapping space has endpoints with the same
image in $\mathcal T$.

Take a localized fibrant replacement $j_A:yA\to R_A$ by a
trivial cofibration. Both $R_A$ and $R_B$ are cofibrant and
fibrant. For $X=R_A$ the preceding map is bijective.
Indeed, morphisms between cofibrant-fibrant objects in $\mathcal T$
are homotopy classes, and a homotopy can be realized using the
cylinder $R_A\times\Delta^1$
\cite[Proposition~7.4.10 and Theorem~8.3.8]{Hirschhorn}.
Such a homotopy is exactly a $1$-simplex of the mapping space
with the prescribed endpoints. The induced map
$\mathcal T(R_A,R_B)\to\mathcal T(yA,R_B)$ is bijective since
$j_A$ is invertible in $\mathcal T$. On mapping spaces
precomposition gives a trivial Kan fibration
\[
 \operatorname{Map}(R_A,R_B)\longrightarrow
 \operatorname{Map}(yA,R_B)
\]
by the simplicial model axiom applied to $j_A$ and $R_B\to *$.
It induces a bijection on components. By naturality with respect
to $j_A$, the displayed comparison with $\mathcal T(X,R_B)$
is therefore bijective for $X=yA$. The comparison itself is
natural in $A$, independently of the choice of $j_A$.
Postcomposition with the image of $j_B$ and simplicial Yoneda give
\[
 P_B(A):=\mathcal T(\gamma_W A,\gamma_W B)
    \cong\pi_0\operatorname{Map}(yA,R_B)
    \cong\pi_0 R_B(A).
\]
On a map $f:A'\to A$, the presheaf $P_B$ acts by precomposition
with $\gamma_W(f)$. Hence $P_B$ sends $W$ to bijections.
The natural identification with $\pi_0 R_B$ lets us regard
$P_B$ as a presheaf of sets in the same universe as $\mathcal C$.
Write $yB$ also for the set-valued representable, and let
$\eta_B:yB\to P_B$ send $f:A\to B$ to $\gamma_W(f)$.
Under $P_B\cong\pi_0 R_B$ this is precisely $\pi_0 j_B$.
Indeed, the composite $j_B\circ y(f)$ corresponds by Yoneda
to $j_B(A)(f)$, whose component represents the image of $f$.

Let $T$ be a set-valued presheaf taking $W$ to bijections.
Regarded as a discrete simplicial presheaf, $T$ is fibrant in the
localization. The map
\[
 \operatorname{Map}(R_B,T)\longrightarrow\operatorname{Map}(yB,T)
\]
is therefore a trivial Kan fibration by the simplicial model
axiom applied to $j_B$ and $T\to *$. Both spaces are discrete.
Indeed, a map from a simplicial set to a discrete one is uniquely
determined by a function on connected components. For any
simplicial presheaf $X$, projection gives
$\pi_0(X\times\Delta^n)\cong\pi_0 X$ objectwise. Every vertex
of $\Delta^n$ is connected to its vertex $0$, and the inclusion
at $0$ lifts paths in $X$. Consequently all simplicial operators
on $\operatorname{Map}(X,T)$ identify with the identity on
$\Nat(\pi_0 X,T)$. A weak equivalence of discrete simplicial
sets is a bijection on vertices. Under the identification
$P_B\cong\pi_0 R_B$, precomposition with $j_B$ therefore gives
\[
 \Nat(P_B,T)\xrightarrow{\ -\circ\eta_B\ }\Nat(yB,T)
 \ \cong\ T(B),
\]
where the first map is bijective for every $W$-inverting
set-valued presheaf $T$ and the second is the Yoneda bijection.

Put $Y_B=\mathcal B(\ell(-),\ell B)$, the presheaf sending $A$
to $\mathcal B(\ell A,\ell B)$ and acting by precomposition with
$\ell(f)$ on $f:A'\to A$. By the universal property
of $\ell$, $T$ is the restriction of a presheaf $\widehat T$ on
$\mathcal B$, and restriction is fully faithful. Hence
\[
 \Nat(Y_B,T)\cong
 \Nat\bigl(\mathcal B(-,\ell B),\widehat T\bigr)
 \cong \widehat T(\ell B)=T(B).
\]
This bijection is induced by precomposition with the map
$\xi_B:yB\to Y_B$ sending $f:A\to B$ to $\ell(f)$. Indeed,
evaluation at $1_B$ after that precomposition is evaluation at
$1_{\ell B}$ in the Yoneda bijection on $\mathcal B$.

Both $P_B$ and $Y_B$ invert $W$. The transformation
$\theta_B:Y_B\to P_B$ with components
\[
 \mathcal B(\ell A,\ell B)\longrightarrow
 \mathcal T(\gamma_W A,\gamma_W B),\qquad u\longmapsto J(u)
\]
is natural in $A$. Indeed, for $f:A'\to A$ we have
$J(u\ell(f))=J(u)\gamma_W(f)$. Also
$\theta_B\xi_B=\eta_B$ by Proposition~\ref{canonical-comparison}.
Applying the bijection induced by $\eta_B$ with $T=Y_B$ gives a
unique $\psi_B:P_B\to Y_B$ with $\psi_B\eta_B=\xi_B$. Hence
\[
 (\theta_B\psi_B)\eta_B=\eta_B,\qquad
 (\psi_B\theta_B)\xi_B=\xi_B .
\]
Injectivity of precomposition with $\eta_B$ for $T=P_B$ and
with $\xi_B$ for $T=Y_B$ gives $\theta_B\psi_B=1_{P_B}$ and
$\psi_B\theta_B=1_{Y_B}$, respectively. Thus the map on hom-sets induced by $J$ is bijective.
Every object of $\mathcal B$ is of the form $\ell A$, which
proves full faithfulness. In particular, an inverse of
$J(\ell(f))$ lifts by fullness and the inverse identities follow
by faithfulness. Since $J\ell=\gamma_W$, this proves the formula
for $W_\gamma$.
\end{proof}
\begin{corollary}\label{representable-image}
The comparison functor $J$ identifies $\mathcal C[W^{-1}]$ up
to equivalence with the full subcategory of
$\Ho(U(\mathcal C)_{y(W)})$ on the objects $\gamma_W A$,
$A\in\mathcal C$.
\end{corollary}
\begin{proof}
Apply Proposition~\ref{ffcomparison} and use $J(\ell A)=\gamma_W A$.
\end{proof}

\subsection[Factorization through the localized universal model category]{Factorization through the localized\texorpdfstring{\\}{ }universal model category}

We now consider a target model category $\mathcal D$ whose weak equivalences are precisely its isomorphisms.

\begin{lemma}
Let $\mathcal D$ be a model category such that
\[
\mathcal W_{\mathcal D}=\Iso(\mathcal D).
\]
Then the canonical functor
\[
\mathcal D\longrightarrow\Ho(\mathcal D)
\]
is an equivalence.
\end{lemma}

\begin{proof}
With the chosen presentation the canonical functor
$q:\mathcal D\to\Ho(\mathcal D)$ even has a strict inverse.
Since $1_{\mathcal D}$ inverts the weak equivalences, it
factors uniquely as $Pq$ for some
$P:\Ho(\mathcal D)\to\mathcal D$. Then $(qP)q=q$, so
uniqueness for $q$ gives $qP=1_{\Ho(\mathcal D)}$.
\end{proof}

\begin{theorem}[Factorization]\label{factorization}
Let $(\mathcal C,W)$ be as above. Let $\mathcal D$ be a model category satisfying
\[
\mathcal W_{\mathcal D}=\Iso(\mathcal D),
\]
and let
\[
L:\mathcal C\longrightarrow\mathcal D
\]
be a functor such that
\[
L(W)\subseteq\Iso(\mathcal D).
\]
Then there exist a functor
\[
\overline L:\Ho\bigl(U(\mathcal C)_{y(W)}\bigr)\longrightarrow\mathcal D
\]
and a natural isomorphism
\begin{align}\label{natiso}
\alpha:\overline L\,\gamma_W\overset{\sim}{\Longrightarrow} L.
\end{align}
\end{theorem}

\begin{proof}
Theorem~\ref{dugger} gives a Quillen adjunction
\[
F:U(\mathcal C)\rightleftarrows\mathcal D:G
\]
and a natural weak equivalence
\[
\eta:Fy\Longrightarrow L.
\]
Since the weak equivalences in $\mathcal D$ are precisely the isomorphisms, $\eta$ is a natural isomorphism.

Let $w:C\to C'$ belong to $W$. Naturality of $\eta$ gives
\[
L(w)\eta_C=\eta_{C'}F(y(w)),
\]
and hence
\[
F(y(w))=\eta_{C'}^{-1}L(w)\eta_C.
\]
Because $L(w)$ is an isomorphism, so is $F(y(w))$. Since both representables are cofibrant, the total left derived functor
\[
\mathbf L F:\Ho\bigl(U(\mathcal C)\bigr)\longrightarrow\Ho(\mathcal D)
\]
sends every image of a morphism in $y(W)$ to an isomorphism.

Theorem~\ref{loc-univ} therefore gives a Quillen adjunction
\[
 F_W: U(\mathcal C)_{y(W)}\rightleftarrows\mathcal D:G
\]
with the same underlying left adjoint $F_W=F$. Let
$P:\Ho(\mathcal D)\to\mathcal D$ be the inverse of
$q:\mathcal D\to\Ho(\mathcal D)$ constructed in the preceding
lemma. Put $\overline L=P\,\mathbf L F_W$, using the functorial
cofibrant replacement $c_X:X^{\mathrm c}\to X$ in the localized
model structure to compute $\mathbf L F_W$.
Since $Pq=1_{\mathcal D}$, we have
$\overline L(\gamma_W A)=F_W((yA)^{\mathrm c})$.
The representable $yA$ remains cofibrant because localization
leaves cofibrations unchanged. Thus $c_{yA}$ is a weak
equivalence between cofibrant objects. Its image under $F_W$
is a weak equivalence, hence an isomorphism in $\mathcal D$.
As $F_W(yA)=F(yA)$, the component of \eqref{natiso} is
\begin{align}\label{left-triangle}
\alpha_A=\eta_A\circ F_W(c_{yA}):
 \overline L(\gamma_W A)\xrightarrow{\ \cong\ }L(A).
\end{align}
For $f:A\to B$, naturality of $c$ and $\eta$ gives
\[
 \begin{aligned}
 \alpha_B\,\overline L(\gamma_W f)
 &=\eta_B F_W(c_{yB})F_W((y(f))^{\mathrm c})\\
 &=\eta_B F(y(f))F_W(c_{yA})
 =L(f)\alpha_A .
 \end{aligned}
\]
This proves naturality of the isomorphisms \eqref{left-triangle}.
\end{proof}

\begin{proposition}
Under the hypotheses of the factorization theorem,
\[
L(W_\gamma)\subseteq\Iso(\mathcal D).
\]
In other words, $L$ sends every morphism in the homotopization $W_\gamma$
to an isomorphism.
\end{proposition}

\begin{proof}
Let $f:X\to Y$ belong to $W_\gamma$. By definition,
\[
\gamma_W(f):\gamma_W(X)\longrightarrow\gamma_W(Y)
\]
is an isomorphism in
\[
\Ho\bigl(U(\mathcal C)_{y(W)}\bigr).
\]
Applying $\overline L$ gives an isomorphism
\[
(\overline L\gamma_W)(f):(\overline L\gamma_W)(X)
\longrightarrow(\overline L\gamma_W)(Y).
\]
Let
\[
\alpha:\overline L\,\gamma_W\overset{\sim}{\Longrightarrow} L
\]
be the natural isomorphism supplied by the factorization theorem. Its
naturality gives the commutative square
\[
\begin{tikzcd}[column sep=6em,row sep=3.1em]
(\overline L\gamma_W)(X)
  \arrow[r,"{(\overline L\gamma_W)(f)}"]
  \arrow[d,"\alpha_X"']
& (\overline L\gamma_W)(Y)
  \arrow[d,"\alpha_Y"]\\
L(X) \arrow[r,"{L(f)}"'] & L(Y).
\end{tikzcd}
\]
Consequently,
\[
L(f)=\alpha_Y\circ(\overline L\gamma_W)(f)\circ\alpha_X^{-1}.
\]
The right-hand side is a composition of isomorphisms, and hence
$L(f)$ is an isomorphism. Therefore
\[
L(W_\gamma)\subseteq\Iso(\mathcal D).
\]
\end{proof}

\begin{corollary}\label{comparison-triangles}
Under the hypotheses of the factorization theorem, the functor $L: \mathcal C\rightarrow \mathcal D$ admits an ordinary categorical factorization
\[
\mathcal C\xrightarrow{\,\ell\,}\mathcal C[W^{-1}]
\xrightarrow{\,\widetilde L\,}\mathcal D,
\qquad
\widetilde L\ell=L,
\]
and a homotopical factorization
\[
\mathcal C\xrightarrow{\,\gamma_W\,}
\Ho\bigl(U(\mathcal C)_{y(W)}\bigr)
\xrightarrow{\,\overline L\,}\mathcal D,
\qquad
\overline L\gamma_W\cong L.
\]
The comparison functor $J$ relates the two factorizations
in the following diagram.
\[
\begin{tikzcd}[column sep=3.6em, row sep=3em]
& \mathcal C[W^{-1}]
  \arrow[dr,"\widetilde L"]
  \arrow[dd,near end,"{J}"] & \\
\mathcal C
  \arrow[ur,"\ell"]
  \arrow[rr,crossing over,pos=.72,"{L}"]
  \arrow[dr,"\gamma_W"']
& & \mathcal D\\
& \Ho\bigl(U(\mathcal C)_{y(W)}\bigr) \arrow[ur,"\overline L"'] &
\end{tikzcd}
\]
We have $J\ell=\gamma_W$ and $\widetilde L\ell=L$.
The natural isomorphism $\alpha:\overline L\gamma_W\overset{\sim}{\Longrightarrow}L$
of \eqref{natiso} determines a unique natural isomorphism
$\widehat\alpha:\overline L J\overset{\sim}{\Longrightarrow}\widetilde L$
with $\widehat\alpha_{\ell A}=\alpha_A$ for every $A\in\mathcal C$.
\end{corollary}

\begin{proof}
Since $L(W)\subseteq\Iso(\mathcal D)$, the universal
property of the ordinary localization gives a functor
\[
\widetilde L:\mathcal C[W^{-1}]\longrightarrow\mathcal D
\]
with
\[
\widetilde L\ell=L.
\]
The factorization theorem gives a functor
\[
\overline L:
\Ho\bigl(U(\mathcal C)_{y(W)}\bigr)\longrightarrow\mathcal D
\]
and a natural isomorphism
\[
\alpha:\overline L\,\gamma_W\overset{\sim}{\Longrightarrow}L.
\]

By the defining property of $J$,
\[
J\ell=\gamma_W.
\]
Hence
\[
(\overline L J)\ell
=
\overline L(J\ell)
=
\overline L\gamma_W
\overset{\alpha}{\Longrightarrow}
L
=
\widetilde L\ell.
\]
Precomposition with $\ell$ is fully faithful. Hence $\alpha$,
viewed as a transformation from $(\overline L J)\ell$ to
$\widetilde L\ell$, lifts uniquely to a natural transformation
\[
  \widehat\alpha:\overline L J\overset{\sim}{\Longrightarrow}\widetilde L,
  \qquad \widehat\alpha_{\ell A}=\alpha_A .
\]
Each object of $\mathcal C[W^{-1}]$ is $\ell A$ for some $A$,
so every component of $\widehat\alpha$ is invertible.
This proves the asserted compatibility.
\end{proof}

\par\ifdim\dimexpr\pagegoal-\pagetotal\relax<14\baselineskip\newpage\fi
\section{Homotopization}\label{homotopization-section}
\subsection{Homotopization of proper Bates--Pask out-splits}\label{homotopization-out-splits}
Return to the ambient convolution hypercategory of
Proposition~\ref{sinksystem}. Let $\mathcal C$ be its associated
category. We take as $W$ the morphisms in the image of the
associated category of the convolution sub-hypercategory of
proper Bates--Pask out-splits. By Theorem~\ref{imageofproper}
this image already contains all isomorphisms, satisfies
$2$-out-of-$3$ and is closed under retracts in the arrow
category. Thus $(\mathcal C,W)$ is a relative category with
formal weak equivalences in the sense of
Definition~\ref{formalordinary}.

In the larger universe of Subsection~\ref{hypsec}, quivers form a set,
and the covers between two quivers form a set. Thus the finite
paths and their congruence classes form sets. We take simplicial
presheaves and graded algebras in this larger universe.
Corollary~\ref{mainappl-cor} gives $L_K:\mathcal C\to\AlgK$.

As in Definition~\ref{convcategory}, let $W_0$ consist of the
images $\iota(m)$ of the proper Bates--Pask out-splits in
$\mathcal C$. We use the ordinary localization
\[
 \ell:\mathcal C\longrightarrow\mathcal C[W_0^{-1}].
\]
In particular, for a path of proper Bates--Pask out-splits
$m_1,\ldots,m_r$ the inverse of its image is
\[
 \bigl(\ell(\iota(m_r))\cdots\ell(\iota(m_1))\bigr)^{-1}
 =\ell(\iota(m_1))^{-1}\cdots\ell(\iota(m_r))^{-1}.
\]
This holds even when the path has no recomposition to a single
move.

By Subsection~\ref{image-section}, $W$ consists of all finite
composites of arrows of $W_0$, including identities. Thus a
functor out of $\mathcal C$ inverts $W_0$ if and only if it
inverts $W$.

For clarity, denote the localization at $W$ from
Section~\ref{model-section} by $\ell_W$, reserving $\ell$ for
the localization at $W_0$. Since $\ell$ inverts $W$ and
$\ell_W$ inverts $W_0$, there are unique functors
\[
 \mathcal C[W_0^{-1}]
 \ \underset{b}{\overset{a}{\rightleftarrows}}\
 \mathcal C[W^{-1}],
 \qquad a\ell=\ell_W,\quad b\ell_W=\ell .
\]
Then $ba\ell=\ell$ and $ab\ell_W=\ell_W$. Uniqueness for
$\ell$ and $\ell_W$ gives $ba=\id_{\mathcal C[W_0^{-1}]}$
and $ab=\id_{\mathcal C[W^{-1}]}$. This is a canonical
isomorphism over $\mathcal C$.

Since $y(W_0)$ is a set, Theorem~\ref{hirschhorn} gives the
left Bousfield localization $U(\mathcal C)_{y(W_0)}$.
For an objectwise Kan simplicial presheaf $Z$, simplicial
Yoneda and cofibrancy of the representables identify
$y(W_0)$-locality with the condition that each $Z(w)$ for
$w\in W_0$ be a weak equivalence. If $f=w_r\cdots w_1$ with
$w_i\in W_0$, then
\[
 Z(f)=Z(w_1)\cdots Z(w_r).
\]
Weak equivalences of simplicial sets contain the identities and
are closed under composition. Thus this condition is equivalent
to $y(W)$-locality, the reverse implication following from
$W_0\subseteq W$.

The two localizations thus have the same local objects.
Testing derived mapping spaces into these objects in the
original model structure gives the same local equivalences.
The cofibrations agree by Theorem~\ref{hirschhorn}, and then
the fibrations agree by the right lifting property against
the common trivial cofibrations. Consequently
\[
 U(\mathcal C)_{y(W_0)}=U(\mathcal C)_{y(W)}
\]
as model categories.

Write $\gamma_W$ for the functor of Section~\ref{model-section}
with this common target homotopy category. Denote the comparison
functor of Proposition~\ref{canonical-comparison} for $\ell_W$
by $J_W$. By Proposition~\ref{ffcomparison} and the isomorphism
$a$, we obtain the fully faithful functor
\[
 J=J_W a:\mathcal C[W_0^{-1}]\longrightarrow
 \Ho\bigl(U(\mathcal C)_{y(W_0)}\bigr),
 \qquad J\ell=J_W\ell_W=\gamma_W .
\]
Its essential image consists of the objects isomorphic to
images of representables by Corollary~\ref{representable-image}.
In particular, $J$ reflects isomorphisms, so an arrow $f$ of
$\mathcal C$ belongs to $W_\gamma$ exactly when $\ell(f)$ is
invertible.

\begin{proposition}\label{pathsinverted}
In the associated category of the ambient convolution
hypercategory of quivers,
\[
 W=W_\gamma=\ell^{-1}\bigl(\Iso(\mathcal C[W_0^{-1}])\bigr).
\]
Thus a morphism becomes invertible precisely when every move
in a representative path is a proper Bates--Pask out-split.
For $K\ne 0$ we also have
\[
 W=L_K^{-1}\bigl(\Iso(\AlgK)\bigr).
\]
\end{proposition}

\begin{proof}
Full faithfulness of $J$ gives the second equality. The
functor $\ell$ inverts $W$. For the reverse inclusion,
consider the category with one object and endomorphism monoid
$\{0,1\}$ under multiplication. Send an arrow of $\mathcal C$
to $1$ if it belongs to $W$ and to $0$ otherwise. This defines
a functor since identities belong to $W$ and
Theorem~\ref{imageofproper} gives
$gf\in W$ if and only if $f,g\in W$. It sends $W_0$ to $1$
and hence factors through $\ell$. Since $1$ is the only
invertible endomorphism of the chosen object, invertibility
of $\ell(f)$ forces $f\in W$. The assertion about paths now
follows from the proof of Theorem~\ref{imageofproper}.

Let $K\ne 0$. The functor $L_K$ inverts $W$ by
Corollary~\ref{mainappl-cor}. Conversely suppose $L_K(f)$ is
invertible. Every ambient move satisfies \eqref{regcondition}
by the proof of Theorem~\ref{mainappl}, so
Proposition~\ref{isoexact} applies to it.

Take any representative $m_1,\ldots,m_r$ and induct on $r$.
There is nothing to prove for $r=0$. Otherwise write
$f=\iota(m_r)g$, where $g$ is the class of the initial path
of length $r-1$. The equality
\[
 L_K(\iota(m_r))L_K(g)=L_K(f)
\]
makes $L_K(\iota(m_r))$ surjective, since the composite is
surjective on the underlying sets. The move $m_r$ is represented
by a cover. By Proposition~\ref{isoexact}, $m_r$ is a proper
Bates--Pask out-split and its algebra map is an isomorphism.
Consequently
$L_K(g)=L_K(\iota(m_r))^{-1}L_K(f)$ is an isomorphism. Induction
applies to the initial path, proving $f\in W$. This argument
requires no recomposition of the path in the hypercategory.
\end{proof}

\begin{remark}\label{wider-comparison}
For the larger domains of Theorem~\ref{largest} and, over a
fixed nonzero ring, Theorem~\ref{fixedring}, the comparison of
localizations also holds. In this remark let $\mathcal C$ denote
the corresponding associated category, with $W_0$ as in
Definition~\ref{convcategory}. Take $W$ to be the intersection
of all formal weak-equivalence classes containing $W_0$.
This family contains the class of all arrows, and its
intersection satisfies Definition~\ref{formalordinary}.

For any functor $T:\mathcal C\to\mathcal E$ the class
$T^{-1}(\Iso(\mathcal E))$ is a formal weak-equivalence class
by the argument for $W_\gamma$ in Section~\ref{model-section}.
Consequently a functor inverts $W_0$ if and only if it
inverts $W$. For an objectwise Kan presheaf $Z$ the class of
arrows $f$ for which $Z(f)$ is a weak equivalence also satisfies
Definition~\ref{formalordinary}. Indeed, $Z$ reverses composition
and sends identities to identities, so it preserves
isomorphisms and the $2$-out-of-$3$ test applies in reverse
order. A retraction $f\xrightarrow{i}g\xrightarrow{p}f$ in the
arrow category gives a retraction of $Z(f)$ from $Z(g)$, with
inclusion induced by $p$ and retraction induced by $i$, exchanging
the source and target components. Weak equivalences of simplicial
sets are closed under retracts. This proves that $y(W_0)$ and
$y(W)$ have the same local objects. Thus the proofs above of
the isomorphism of ordinary localizations, the equality of
localized model structures and full faithfulness of $J$ apply
unchanged.

For either larger domain the functor on the hypercategory
induces $L_K$ on its associated category by Definition~\ref{univ}.
Indeed, all outer fillers of a given pair give the same vertical
maps, so \eqref{doublesums} and \eqref{doubleedges} verify the
path relation for each of them. Since $L_K$ inverts $W_0$,
we have
\[
 W_0\subseteq W\subseteq W_\gamma
 =\ell^{-1}\bigl(\Iso(\mathcal C[W_0^{-1}])\bigr)
 \subseteq L_K^{-1}\bigl(\Iso(\AlgK)\bigr).
\]
For $K\ne 0$ the last inclusion shows that a single move
which becomes invertible must induce an algebra isomorphism.
Conversely, the image of each proper Bates--Pask out-split
belongs to $W_0$. Hence a single move becomes invertible exactly
when it is a proper Bates--Pask out-split, by
Proposition~\ref{isoexact} or Theorem~\ref{fixedring}.
If either larger domain is restricted to covers, the induction
in Proposition~\ref{pathsinverted} applies as well. In the case
of Theorem~\ref{fixedring} use its surjectivity assertion in
the induction step. Thus every path representing an arrow
inverted by $L_K$ consists of proper Bates--Pask out-splits.
Its class lies in $W$ by closure under composition. This gives
both equalities of Proposition~\ref{pathsinverted} for these
restrictions to covers when $K\ne 0$. For the domain of
Theorem~\ref{largest} the equality $W=W_\gamma$ for covers is
independent of the coefficient ring, since we may test it using
$L_{\mathbb Z}$.
\end{remark}
\par\ifdim\dimexpr\pagegoal-\pagetotal\relax<9\baselineskip\newpage\fi
\subsection{Homotopization of Leavitt path algebras}\label{homotopization-lpa}
Let $(\mathcal C,W)$ be the relative category of
Subsection~\ref{image-section} for the ambient convolution
hypercategory. Use the category $\AlgK$ with weak equivalences
the isomorphisms and with all morphisms both fibrations and
cofibrations. We check the model category axioms in the larger
universe fixed above.

For a small diagram $i\mapsto A_i$, form the limit of the $K$-modules in each
degree and take their graded direct sum. Componentwise products
of elements of degrees $m,n$ give an element of degree $m+n$,
and the componentwise involution takes degree $n$ to degree $-n$.
Both operations preserve the compatibility equations and
extend to finite sums of homogeneous elements. Given a cone,
the induced maps in each degree assemble to a graded $K$-linear
map. The projections are jointly injective and preserve products
and involution, so this map is the unique graded
$*$-$K$-homomorphism inducing the cone.

For the colimit, take the free nonunital graded
$*$-$K$-algebra on symbols $(i,n,a)$ of degree $n$, one for
each object $i$ of the diagram and each $a\in (A_i)_n$, where
$A_i$ denotes its algebra. Its underlying module is free on
nonempty words in these symbols and their formal adjoints of
opposite degrees. Multiplication concatenates words, and the
involution reverses words, exchanges symbols with their adjoints
and conjugates coefficients. Impose the $K$-module relations in
each degree, the multiplication relations on homogeneous pairs
and the involution relations in each $A_i$. For every diagram
arrow $d:i\to j$ with map $A(d):A_i\to A_j$, identify $(i,n,a)$
with $(j,n,A(d)(a))$. All these relations are homogeneous
and their adjoints are homogeneous as well. The $*$-ideal they
generate is therefore graded. The maps from the $A_i$ to the
quotient, defined on homogeneous elements by the corresponding
symbols and extended additively, form a cocone. A cocone with
any other target determines a unique map on the free algebra
annihilating these relations, and hence a unique map out of
the quotient. For the empty diagram both constructions give
the zero algebra, since our homomorphisms have no unit condition.

Isomorphisms satisfy $2$-out-of-$3$ and are closed under
retracts. In a lifting square with left arrow $i$, right arrow
$p$, top arrow $u$ and bottom arrow $v$, we have $pu=vi$.
If $i$ is an isomorphism, $ui^{-1}$ is a lift, and if $p$ is
an isomorphism, $p^{-1}v$ is a lift. For $f:A\to B$ the
factorizations $f=1_B f$ and $f=f1_A$ are functorial and have
respectively a trivial fibration on the right and a trivial
cofibration on the left. This proves the claimed model structure.

By Subsection~\ref{homotopization-out-splits}, $L_K:\mathcal C\to\AlgK$ inverts
$W_0$ and hence $W$. Its factorization through the associated
category localized at the images of proper Bates--Pask out-splits
is
\[
 \widetilde L_K:\mathcal C[W_0^{-1}]\longrightarrow\AlgK,
 \qquad \widetilde L_K\ell=L_K .
\]
For the comparison, use $a,\ell_W,J_W$ from
Subsection~\ref{homotopization-out-splits}. Let $\widetilde L_{K,W}:\mathcal C[W^{-1}]\to\AlgK$
be determined by $\widetilde L_{K,W}\ell_W=L_K$. Then
\[
 (\widetilde L_{K,W}a)\ell=\widetilde L_{K,W}\ell_W=L_K,
 \qquad \widetilde L_{K,W}a=\widetilde L_K ,
\]
where the second equality follows from uniqueness for $\ell$.
Theorem~\ref{factorization} applies to $(\mathcal C,W)$ and
$\AlgK$ by the model structure just verified. Using the equality
of the two localized model structures gives
\[
 \overline L_K:\Ho\bigl(U(\mathcal C)_{y(W_0)}\bigr)\longrightarrow\AlgK,
 \qquad
 \alpha:\overline L_K\gamma_W\overset{\sim}{\Longrightarrow} L_K .
\]
Corollary~\ref{comparison-triangles} lifts $\alpha$ along
$\ell_W$ to a natural isomorphism
$\overline L_K J_W\overset{\sim}{\Longrightarrow}\widetilde L_{K,W}$.
Precomposing with $a$ yields
\[
 \overline L_K J=\overline L_K J_W a
 \ \overset{\sim}{\Longrightarrow}\ \widetilde L_{K,W}a
 =\widetilde L_K .
\]
Its restriction along $\ell$ is $\alpha$ because $a\ell=\ell_W$.
Full faithfulness of precomposition with $\ell$ gives uniqueness
for this specified $\alpha$. The comparison uses only the
inversion of $W_0$ by $L_K$ and the localization results of
Subsection~\ref{homotopization-out-splits}, so it also applies to the
larger domains with the choices of Remark~\ref{wider-comparison}.

\par\ifdim\dimexpr\pagegoal-\pagetotal\relax<12\baselineskip\newpage\fi
\section{Open problems}\label{open-problems}
In the convolution category $\mathcal C$ of the ambient
hypercategory of Proposition~\ref{sinksystem} each path of
moves represents a morphism. In $\mathcal C[W_0^{-1}]$ one
may also traverse the images of proper Bates--Pask out-splits
backwards. By Proposition~\ref{pathsinverted} the arrows of
$\mathcal C$ that become invertible are exactly those in the
image $W$ of Subsection~\ref{image-section}.

The category $\mathcal C$ itself cannot admit a Quillen model
structure. Indeed, each move $Q\to\widetilde Q$ has a surjective
edge map $\widetilde E\to E$, so $\widetilde E$ is empty if
and only if $E$ is empty. This remains true of the endpoints
of every path, hence of every arrow of $\mathcal C$. No object
can therefore map both to a quiver without edges and to one
with an edge. Thus $\mathcal C$ lacks the initial object required by
the model category axioms \cite[Definition~7.1.3]{Hirschhorn}.

Is there a suitable analogue of a Quillen model structure for
hypercategories that gives the formal weak equivalences $W$
in the associated category?

For the larger domains in Remark~\ref{wider-comparison} the
path characterization holds for covers. For arbitrary proper
vertical maps, which paths become invertible in the associated
category localized at the images of proper Bates--Pask out-splits?

Similar questions can be posed about other moves, e.g. in-splits and other moves inducing Morita equivalences or stable isomorphisms instead of isomorphisms. This would probably require combining our idea of recomposition systems and their hypercategories with higher category theory.

\par\ifdim\dimexpr\pagegoal-\pagetotal\relax<30\baselineskip\newpage\fi

\end{document}